\documentclass{amsart}

\newtheorem{tm}{Theorem}[section]
\newtheorem{ap}{Assumption}[section]

\newtheorem{prop}{Proposition}[section]
\newtheorem{lm}{Lemma}[section]
\newtheorem{cor}{Corollary}[section]

\theoremstyle{remark}
\newtheorem{rk}{Remark}[section]
\newtheorem{ex}{Example}[section] 

\numberwithin{equation}{section}

\usepackage{graphicx} 
\usepackage{extarrows}
\usepackage{latexsym}
\usepackage[final]{showkeys}
\usepackage{amsmath}
\usepackage{amssymb}
\usepackage{amsfonts}
\usepackage{verbatim}
\usepackage{mathrsfs}
\usepackage{color}
\usepackage{xcolor}
\usepackage[colorlinks,linkcolor=red,citecolor=blue,urlcolor=blue]{hyperref}
\usepackage{soul}

\newcommand{\ee}{\mathbb E}

\newcommand{\pp}{\mathbb P}
\newcommand{\nn}{\mathbb N}
\newcommand{\rr}{\mathbb R}

\newcommand{\CC}{\mathcal C}

\newcommand{\LL}{\mathcal L}
\newcommand{\TT}{\mathcal T}

\newcommand{\PP}{\mathcal P}

\newcommand{\KK}{\mathcal K}

\newcommand{\OOO}{\mathscr O}
\newcommand{\FFF}{\mathscr F}

\newcommand{\<}{\langle}
\renewcommand{\>}{\rangle}
\allowdisplaybreaks \allowdisplaybreaks[4]

\newcommand{\dd}{\mathrm{d}}

\begin{document}

\title[UIT Weak Error Estimates of GTEM for Superlinear SPDEs]
{Uniform-in-Time Weak Error Estimates of Galerkin Tamed Euler Method for Superlinear SPDEs Driven by Degenerate Multiplicative Noise}

\author{Jingjing CAI}
\address{Department of Mathematics, Southern University of Science and Technology, Shenzhen, 518055, P. R. China}
\email{12431001@mail.sustech.edu.cn}

\author{Zhihui LIU*}
\address{Department of Mathematics \& National Center for Applied Mathematics Shenzhen (NCAMS) \& Shenzhen International Center for Mathematics, Southern University of Science and Technology, Shenzhen, 518055, P. R. China}
\email{liuzh3@sustech.edu.cn (Corresponding author)}

\thanks{The authors are supported by the National Natural Science Foundation of China (NNSFC), No. 12671474, Basic and Applied Basic Research Foundation of Guangdong Province, No. 2024A1515012348, and Shenzhen Basic Research Special Project (Natural Science Foundation) Basic Research (General Project), No. JCYJ20240813094919026.}


\date{}


\begin{abstract}  
We establish optimal uniform-in-time (UIT) weak error estimates for a nonlinearity-explicit Galerkin tamed Euler method (GTEM) applied to a class of weakly dissipative superlinear SPDEs driven by degenerate multiplicative noise. The noise operator admits a $\mathcal{C}_b^2$ right inverse on a fixed low-mode subspace, while the higher modes satisfy a spectral dissipation condition. We first derive exponential ergodicity and two approximate Bismut--Elworthy--Li (BEL) formulas. With this, we deduce exponential decay of the first three derivatives of the solution to the Galerkin backward Kolmogorov equation (BKE), uniformly in the Galerkin dimension. We then apply It\^o formula to the first derivative and differentiate the resulting integral identity to establish the sharpest known smoothing and high-mode estimates for the first two derivatives. Combining these estimates, we get the weak error bound $\tau + \lambda_{N+1}^{-(1+\gamma/2)}$ for sufficiently small $\tau$, uniformly over grid times bounded away from zero, where $\gamma \in (\max\{1,d/2\},2)$ (with $d=1,2,3$) characterizes the spatial regularity of the initial datum and the diffusion coefficient. Consequently, the scheme admits an invariant measure that approximates the unique invariant measure of the underlying SPDE at the same rate. Numerical experiments illustrate the theoretical results.
\end{abstract}

\maketitle

\tableofcontents

\section{Introduction}\label{sec1}

In this paper, we consider the stochastic reaction--diffusion equation 
\begin{align}
\dd X(t)=[\Delta X(t)+f(X(t))]\dd t+G(X(t))\dd W(t),\qquad t>0, \label{spde}
\end{align}
on a bounded domain $\OOO\subset\rr^d$ ($d=1,2,3$) which is either convex or has a $\mathcal C^{1,1}$ boundary, subject to homogeneous Dirichlet boundary conditions and initial datum $X_0$. The function $f:\rr\to\rr$ satisfies polynomial coercivity, one-sided Lipschitz, and polynomial growth conditions; $G$ is a state-dependent diffusion operator that is globally Lipschitz; and $W$ is a $Q$-Wiener process. We allow $\sup_{\xi\in\rr}f'(\xi)\ge\lambda_1$, where $\lambda_1$ is the smallest eigenvalue of $-A$, with $A$ denoting the Dirichlet Laplacian on $H:=L^2(\OOO)$. For instance, the drift $f(\xi)=\varepsilon^{-2}(\xi-\xi^3)$ in the stochastic Allen--Cahn equation (SACE) remains dissipative at large amplitudes even when $\sup_{\xi\in\rr}f'(\xi)=\varepsilon^{-2}>\lambda_1$. We refer to this setting as \emph{weak dissipativity}, in which global contraction (also called \emph{strong dissipativity}) is not assumed.

\subsection{Background}

We discretize equation \eqref{spde} by the GTEM \eqref{gtem}, combining spectral projection onto the span \(V_N\) of the first \(N\) eigenfunctions of \(-A\) with the tamed drift \eqref{f-tau} from \cite{LS26, LW26}. The linear part is treated implicitly, while the tamed drift and diffusion are evaluated explicitly, thereby avoiding a nonlinear solve at each step. For Eq.~\eqref{spde}, the optimal strong error bound \(\tau^{1/2} + \lambda_{N+1}^{-\gamma/2}\) (and \(\tau^{1/2} + h^\gamma\) for the finite element method, where \(\gamma \in (\max\{1,d/2\},2)\) characterizes the spatial regularity and is called the spatial strong order) on finite time intervals has been derived in \cite{LS26}; see \cite{LQ21} for drift-implicit Galerkin methods. These strong error estimates were recently extended to be uniform-in-time (UIT) under a strong dissipativity condition \cite{CL26, Liu26b}. 

Unlike strong approximations, weak approximations target expectations of observables. A frequently used approach to weak error analysis for SPDEs is to combine regularity estimates for the associated BKE with Malliavin integration by parts; see, e.g., \cite{BD18, CHS21} and references therein. For the SACE, Breit and Prohl \cite{BP24} proved first-order temporal weak convergence for the drift-implicit Euler scheme under high regularity of the initial datum and diffusion coefficient, with an additional affine-noise condition when $d=3$. For the same equation with multiplicative trace-class noise, Zhang et al.\ \cite{ZZZC26} derived temporal and spatial weak orders arbitrarily close to $(1,\gamma+1)$ for $d=1,2$ and $(3/4,\gamma+1/2)$ for $d=3$ using the drift-implicit Euler--spectral Galerkin scheme; the spatial order was improved to $2 \gamma$, which is twice the strong order, in \cite{ZZLC26}.

It is well known that weak error bounds growing with the terminal time provide little information about the bias of stationary expectations in long-time simulations of SPDEs. This motivates the need for UIT weak error estimates, which in turn yield error bounds of the same order for approximating invariant measures. 
For additive noise, Br\'ehier \cite{Brehier14} established UIT weak error estimates for bounded and globally Lipschitz nonlinearities, which were subsequently extended to superlinear drift by Cui, Hong, and Sun \cite{CHS21} via a drift-implicit Euler--spectral Galerkin scheme. Turning to nonlinearity-explicit discretizations of superlinear SPDEs, Br\'ehier \cite{Brehier22} derived weak error bounds growing at most polynomially in time for a tamed exponential Euler scheme. In contrast, Jiang and Wang \cite{JW25} later proved UIT weak error bounds for explicit fully discrete schemes, including weakly dissipative cases. However, under weak dissipativity, both \cite{CHS21} and \cite{JW25} rely on the full-space non-degeneracy condition $\|Q^{-1/2}(-A)^{-1/2}\|_{\LL(H)}<\infty$, which excludes the important degenerate-noise case.

For superlinear SPDEs driven by multiplicative noise, Cai, Liu, and Wu \cite{CLW26} derived UIT weak error estimates for the GTEM; their analysis relied on a strong dissipativity condition similar to that in \cite{CL26}. In contrast, the weak dissipativity setting considered here is more delicate. Moreover, it remains a significant challenge to determine whether the aforementioned non-degeneracy condition can be weakened to allow degenerate noise. To our knowledge, the only work addressing this issue is that of Glatt-Holtz and Mondaini \cite{GM25}, who combined finite-time strong error bounds with uniform Wasserstein contraction to obtain UIT weak error estimates for the two-dimensional stochastic Navier--Stokes equations with degenerate additive noise, although these estimates are far from optimal.

\subsection{Main idea and results}

We assume that the noise operator \(G(\cdot)Q^{1/2}\) admits a \(\CC_b^2\) right inverse \(\KK\) on a fixed low-mode subspace \(V_{N_*}\), where \(N_*\) is independent of the Galerkin dimension \(N\), and that a spectral dissipation condition is imposed on the higher modes, where the noise may be degenerate (see Assumption~\ref{ap-non}).

Our long-time weak error analysis relies on the exponential mixing of the spectral Galerkin approximation and on refined regularity estimates for the BKE solution. Regarding exponential mixing, Odasso \cite{Oda08} proved this property for the complex Ginzburg--Landau and two-dimensional Navier--Stokes equations driven by bounded multiplicative noise that is non-degenerate on sufficiently many low modes. 
For stochastic reaction--diffusion equations with additive noise, Cui and Sun \cite{CS23} obtained time-uniform gradient and Hessian estimates in $H$-directions for the Kolmogorov semigroup acting on smooth test functions under low-mode forcing. However, obtaining UIT weak error bounds for the GTEM with state-dependent diffusion requires exponential decay estimates for the first three derivatives of the Galerkin BKE solution $U^M$, uniformly in the Galerkin dimension $M\ge N_*$. 

The main difficulty in proving such exponential decay is that standard estimates for the derivatives of the Galerkin flow may grow with time. Our analysis proceeds in three steps. First, we use polynomial coercivity and interpolation to obtain UIT Sobolev bounds for both the spectral Galerkin approximation and the GTEM (see Lemma \ref{lm-xnm}). Second, we combine moment bounds with low-mode control and high-mode dissipation, as in \cite{BKS20, HMS11}, to prove exponential mixing of the Galerkin approximations, uniformly in the dimension \(M\ge N_*\) (see Theorem \ref{tm-erg}). Third, following \cite{HM06}, we introduce auxiliary variational equations with low-mode damping. Using the right inverse \(\KK\) and a martingale argument, we derive two approximate BEL formulas with decaying remainders (see Proposition \ref{prop-BEL-M}). Combining these formulas with exponential mixing yields the desired exponential decay estimates uniformly in \(M\) (see Lemmas \ref{lm-DU}-\ref{lm-D3U}). 

Another main contribution of this work is the improved spatial regularity estimate for the Galerkin BKE solution established in Theorem~\ref{tm-BKE+}. In the multiplicative noise case, it is known that the usual variational estimates yield smoothing in $\dot H^{-2\alpha}$ only for $\alpha \in [0,1/2)$ (see Lemma~\ref{lm-DU-}). We extend this range to $\alpha \in [0,1)$ for both $DU^M$ and $D^2U^M$ in one direction, while retaining exponential decay in time, uniformly in the Galerkin dimension, as in \eqref{DU+}--\eqref{D2U+}. To achieve this, we apply It\^o's formula to $DU^M$ and differentiate the resulting integral identity with respect to the initial state, thereby avoiding fourth-order derivatives. In the second-derivative estimate, measuring the other direction in $\dot H^\chi$ for a suitable $\chi \in [0,1)$ allows us to control nonlinear products in three dimensions.

These improved smoothing estimates are crucial for achieving the optimal temporal weak order \(1\) without any loss in the exponent \cite[Corollary~10.8]{JK21}. We further refine these estimates for directions orthogonal to \(V_N\) by retaining the exponential damping of high modes in the integral identities, which introduces an additional factor \(\lambda_{N+1}^{-1}\) in the drift and diffusion projection errors (see \eqref{DU-high}--\eqref{D2U-high} in Theorem~\ref{tm-BKE+}). Combining this with the factor \(\lambda_{N+1}^{-\gamma/2}\) from spatial regularity yields the spatial weak order \(\gamma+2\); see Theorem~\ref{tm-weak}. Compared with the known optimal spatial strong convergence order \(\gamma\), the spatial weak order \(\gamma+2\) exceeds it by \(2\). This improves upon the order \(2\gamma\) obtained in \cite{ZZLC26} when \(\gamma \in (\max\{1,d/2\}, 2)\); in particular, it exceeds twice the spatial strong order known in the literature.

The rest of the paper is organized as follows. In Section~\ref{sec2}, we introduce the main assumptions and results. Section~\ref{sec3} develops moment estimates and exponential ergodicity, and Section~\ref{sec4} establishes finite-time BKE regularity and two approximate BEL formulas. These results are used in Section~\ref{sec5} to derive the UIT BKE regularity estimates. In Section~\ref{sec6}, we prove the UIT weak error estimates. Section~\ref{sec7} presents numerical experiments for the SACE in one and two spatial dimensions to validate the theoretical results. Appendix~\ref{app-A} provides moment estimates for the variational processes; Appendix~\ref{app-B} establishes the regularity of the Galerkin semigroup and derives the finite-dimensional BKE; and Appendix~\ref{app-C} justifies the differentiation of the integral identity in Theorem~\ref{tm-BKE+}.

\section{Preliminaries and Main Results}
\label{sec2}

\subsection{Notations}

In what follows, for $p \in [1, \infty]$, the usual real-valued Lebesgue spaces in $\OOO$, $\rr_+:=[0, \infty)$, and $\Omega$ will be denoted by $(L_\xi^p, \|\cdot\|_{L_\xi^p})$, $(L^p_t, \|\cdot\|_{L^p_t})$, and $(L_\omega^p, \|\cdot\|_{L_\omega^p})$, respectively. Mixed norms, such as $\|\cdot\|_{L^p_\omega L^{p_1}_t L_\xi^{p_2}}$, will also be used, with the order of the norms ordered according to the needs of the estimate.

Let $H:=L_\xi^2$, with norm $\|\cdot\|$ (or $\|\cdot\|_{L_\xi^2}$) and inner product $\<\cdot,\cdot\>$. 
Let $\LL:=\LL(H)$ denote bounded linear operators, with norm $\|\cdot\|_{\LL}$, and $A$ be the Dirichlet Laplacian on $H$. Then $-A$ has  eigenvalues $0<\lambda_1 \le \lambda_2 \le \cdots$ with eigenvectors $\{e_k\}_{k \in \nn_+}$ vanishing on $\partial \OOO$. Moreover,  $A$ is the infinitesimal generator of an analytic $\CC_0$-semigroup $S(t)=e^{A t}$.
For $\theta \in \mathbb R$, let $\dot H^\theta:=D((-A)^{\theta/2})$ equipped with the norm $\|u\|_\theta:=\|(-A)^{\theta/2}u\|$.
In particular, one has $\dot H^1=H_0^1 := \{u, \nabla u \in L_\xi^2 : u|_{\partial\OOO}=0\}$, and its dual is $\dot H^{-1}$ with pairing $\<\cdot, \cdot\>_* := {_{-1}}\<\cdot, \cdot\>_1$.
We will use the following well-known Poincar\'e inequalities:
\begin{align}
\|\nabla u\|^2 \ge \lambda_1 \|u\|^2, \quad u \in \dot H^1; \quad \|A v\|^2 \ge \lambda_1 \|\nabla v\|^2, \quad v \in \dot H^2. \label{poin}
\end{align}

For two Banach spaces $E_1, E_2$ and $k\in\nn_+$, denote by $\CC^k(E_1; E_2)$ the space of $k$ times continuously Fr\'echet differentiable mappings from $E_1$ to $E_2$, and by $\CC_b^k(E_1; E_2)$ the subspace of bounded mappings with bounded derivatives up to order $k$; we write $\CC_b^k(E_1):=\CC_b^k(E_1;\rr)$.
Denote by $\operatorname{Lip}_b(E_1)$ the space of Lipschitz mappings on $E_1$ with norm $\|\phi\|_{\rm Lip}:=\|\phi\|_0+\operatorname{Lip}(\phi)$, where $\|\phi\|_0$ and $\operatorname{Lip}(\phi)$ denote the supremum norm and the Lipschitz constant of $\phi$, respectively. 
For a probability measure $\mu$ on $E_1$ and an observation $\phi \in \operatorname{Lip}_b(E_1)$, we denote $\mu(\phi):=\int_{E_1} \phi(x) \mu(dx)$.

Let $U$ be another separable Hilbert space and $Q$ a self-adjoint and nonnegative definite trace-class operator on $U$. Denote by $U_0:=Q^{1/2} U$ and $(\LL_2^\theta:=HS(U_0; \dot H^\theta), \|\cdot\|_{\LL_2^\theta})$ the space of Hilbert--Schmidt operators from $U_0$ to $\dot H^\theta$ for $\theta \in \rr_+$. Let $W:=\{W(t):\ t \in \rr_+\}$ be a $U$-valued $Q$-Wiener process on $(\Omega, \FFF, \pp)$ with a  complete filtration $(\FFF_t)_{t \ge 0}$, i.e., there exists an orthonormal basis $\{g_k\}_{k=1}^ \infty$ of $U$ diagonalizing $Q$ with the eigenvalues $\{q_k\}_{k=1}^ \infty$: $Q g_k= q_k g_k$, $k \in \nn_+$, and a sequence of mutually independent one-dimensional Brownian motions $\{\beta_k\}_{k=1}^ \infty $ such that $W(t)=\sum_{k \in \nn_+} \sqrt{q_k} g_k \beta_k(t)$, $t \ge 0.$ 
For convenience, we set 
\begin{align}
\widetilde g_l:=Q^{1/2} g_l, \quad l\in\nn_+. \label{gl+}
\end{align}

Throughout, we use $C$, $c$, $c_1$, $\cdots$, to denote generic positive constants that are independent of various discrete parameters and may vary from line to line.

\subsection{Main assumptions}

In this part, we introduce the main assumptions on the coefficients in Eq. \eqref{spde}. Specifically, we impose the following coercivity, monotonicity, and polynomial growth conditions, as imposed in \cite{CL26, LS26}.

\begin{ap} \label{ap-f} 
$f \in \mathcal C^3(\mathbb R)$ satisfies $f(0)=0$ and there exist constants $q\ge2$, $K_1,K_3 \in \rr$, $K_2>0$, and $L_i>0$, $i=1,\ldots,4$ such that for all $\xi \in \rr$ and $\tau \in (0, 1)$,
\begin{align}  
\xi f(\xi) \le K_1 - & K_2 |\xi|^{q+2},  \label{f-coe} \\
[1+\tau |\xi|^{2q}]f'(\xi) - q \tau |\xi|^{2(q-1)} \xi f(\xi) \le&~K_3 (1+\tau|\xi|^{2q})^{3/2}, \label{f'} \\
|f(\xi)| \le L_1 + L_2 |\xi|^{q+1}, ~ & |f'''(\xi)| \le L_3 + L_4 |\xi|^{q-2}. \label{f-grow}
\end{align}
\end{ap}

Throughout the paper, we assume that $q\ge2$ when $d=1,2$ and $q=2$ when $d=3$, and fix $\gamma\in(\max\{1,d/2\},2)$.
We rely on the following Sobolev embeddings for $d=1,2,3$ (see \cite{LQ21} for the reason of these choices):
\begin{align}
\dot H^1 \hookrightarrow L^{2(q+1)}_\xi \hookrightarrow H  & \hookrightarrow L^{\frac{2(q+1)}{2q+1}}_\xi \hookrightarrow \dot H^{-1}, \label{embedding} \\
\dot H^\gamma  & \hookrightarrow L^\infty_\xi. \label{gamma}
\end{align}   
Then we can define the Nemytskii operator $F: \dot H^1  \to \dot H^{-1}$ associated with $f$ by
\begin{align}  
F(u)(\xi):=f(u(\xi)),  &\quad u \in \dot H^1, ~ \xi \in \OOO, \label{df-F}
\end{align} 
and Eq. \eqref{spde} can be written as the infinite-dimensional stochastic evolution equation
\begin{align}
{\rm d}X(t) = [A X(t) + F(X(t))] {\rm d}t + G(X(t)) {\rm d}W(t), \quad t \in \rr_+. \label{see}
\end{align} 

To handle the superlinear growth allowed by Assumption~\ref{ap-f}, we follow \cite{LS26} and define the easily-formulated tamed function
 \begin{align}
f_\tau (\xi):=\frac{f(\xi)}{(1+\tau|\xi|^{2q})^{1/2}}, \quad \xi \in \rr, \label{f-tau}
\end{align} 
where $\tau \in (0, 1)$ denotes the temporal step-size.

We will frequently use the following facts about $f_\tau$ defined in \eqref{f-tau}, $F$ defined in \eqref{df-F}, and the corresponding tamed Nemytskii operator $F_\tau$ of $f_\tau$; see \cite[Remark~2.2 and Lemma~3.2]{CL26} and \cite[Remark~2.2 and Appendix~A]{CLW26}.

\begin{lm}\label{lm-F}
Suppose that Assumption~\ref{ap-f} holds. Fix $\varrho\in(1/4,1/2)$ and $\mu_1,\mu_2,\allowbreak \nu_1,\nu_2,\nu_3\in[0,\min\{1,d/2\})$ with $\mu_1+\mu_2+2\varrho>d/2$ and $\nu_1+\nu_2+\nu_3+\min(2\varrho, d/2)>d$. Then there exist constants $C>0$ and $\tau_0\in(0,1)$ such that, for every $\tau\in(0,\tau_0]$, $\xi\in\rr$, $x\in L_\xi^{q+2}$, $y\in L_\xi^{2(3q+1)}$, $z\in\dot H^1\cap L_\xi^\infty$, $u\in H$, $v\in\dot H^\gamma$, $w\in\dot H^1$, $u_i \in \dot H^{\mu_i}$, $i=1,2$, and $v_j \in \dot H^{\nu_j}$, $j=1,2,3$, there holds that 
\begin{align}
|f_\tau'(\xi)| \le&~C\tau^{-1/2}, \label{ftau'} \\
\langle x, F(x)\rangle \le&~K_1|\OOO|-K_2\|x\|_{L_\xi^{q+2}}^{q+2}, \label{F-coe} \\
\|F(v)\|_\gamma \le&~C(1+\|v\|_\gamma^{q+1}), \quad  \label{F-Hs} \\ 
\tau\|F_\tau(w)\|_1^2 \le&~C(1+\|w\|_1^2), \label{tauFtau1}\\
\langle w,F_\tau(w)\rangle_1+\tau\|F_\tau(w)\|_1^2 \le&~C + (K_3+K_3^2\tau)\|w\|_1^2, \label{dis-mon} \\
\|F(y)-F_\tau(y)\| \le&~C\tau(1+\|y\|_{L_\xi^{2(3q+1)}}^{3q+1}), \label{f-ftau}\\
\|F(z)\|_1+\|F_\tau(z)\|_1 \le&~C(1+\|z\|_{L_\xi^\infty}^q)(1+\|z\|_1), \label{F0}\\
\|DF(z)u\| \le&~C(1+\|z\|_{L_\xi^\infty}^q)\|u\|, \label{F1} \\
\|D^2F(z)(u_1,u_2)\|_{-2\varrho} \le&~C(1+\|z\|_{L_\xi^\infty}^{q-1}) \|u_1\|_{\mu_1}\|u_2\|_{\mu_2}, \label{D2F-d}\\
\|D^3F(z)(v_1,v_2,v_3)\|_{-2\varrho} \le&~C(1+\|z\|_{L_\xi^\infty}^{q-2}) \|v_1\|_{\nu_1}\|v_2\|_{\nu_2}\|v_3\|_{\nu_3}. \label{D3F-d}
\end{align} 
\end{lm}

Our main conditions on the diffusion operator $G: H \to \LL_2^0$ are as follows.

\begin{ap}\label{ap-G}
$G\in\CC^3(H;\LL_2^0)$ has bounded derivatives of orders one through three. Moreover, $G$ maps $\dot H^s$ into $\LL_2^s$ for $s\in\{1,\gamma\}$, and there exist positive constants $K_4$ and $K_5$ such that
\begin{align} \label{G-gamma}
\|G(v)\|_{\LL_2^s}\le K_4+K_5\|v\|_s, \quad v\in\dot H^s, ~ s\in\{1,\gamma\}.
\end{align}
\end{ap}

Under Assumptions~\ref{ap-f}--\ref{ap-G}, for every $x\in H$ and $T>0$, Eq. \eqref{see} admits a unique variational solution $X(\cdot,x)\in L^2(\Omega;C([0,T];H)) \cap L^2(\Omega\times(0,T);\dot H^1) \cap L^{q+2}(\Omega\times(0,T)\times\OOO)$.
This follows from \cite[Section~2]{Neelima22} by taking $V_1=\dot H^1$, $V_2=L_\xi^{q+2}$,
$\alpha_1=2$, $\alpha_2=q+2$, $p_0=2$, and $\beta=0$,
with vanishing jump coefficient.

\begin{rk}
Set $K_6:=\sup_{u\in H}\|DG(u)\|_{\LL(H,\LL_2^0)}<\infty$. Then
\begin{align}
\|DG(u)h\|_{\LL_2^0}\le K_6\|h\|, \quad \|G(u)-G(v)\|_{\LL_2^0}\le K_6\|u-v\|, \quad u, v, h\in H, \label{DG}
\end{align}
and there exists a constant $L_5>0$ depending only on $K_6$ and $\|G(0)\|_{\LL_2^0}$ such that
\begin{align}
\|G(u)\|_{\LL_2^0}\le&~L_5(1+\|u\|),\quad u\in H. \label{G-growth}
\end{align} 
\end{rk}

To introduce the last degenerate condition, for an $N \in \nn_+$, we denote by $V_N:= \text{span}\{e_1, e_2, \dots, e_N\}$ the finite-dimensional space spanned by the first $N$ eigenfunctions of $-A$.

\begin{ap}\label{ap-non}
There exist an integer $N_*\in\nn_+$ with $\lambda_{N_*+1}>3(K_3+9K_6^2/2)$ and a mapping $\KK\in\CC_b^2(H;\LL(V_*,U))$ with $V_*:=V_{N_*}$ such that $G(u)Q^{1/2}\KK(u)=\PP_{N_*}=:\PP_*$ on $V_*$ for every $u\in H$.
\end{ap}

\begin{rk} \label{rk-noise}
In our proof of exponential mixing, the right inverse \(\KK\) on \(V_*\) is only required to be measurable and uniformly bounded, as in the low-mode conditions of \cite{Oda08}. Assumption~\ref{ap-non} ensures that we can differentiate the control twice with respect to the initial state in the second- and third-order long-time Kolmogorov estimates.
The same \(N_*\), chosen independently of the Galerkin dimension \(N\), must satisfy both the right-inverse condition and the spectral bound.
\end{rk}

Our framework covers both a finite-rank example and an affine Nemytskii-type multiplicative noise combined with independent low-mode additive noise.

\begin{ex}  
Let $U=H$, $Qe_j=(j+1)^{-2}e_j$, $j \in \mathbb N_+$.
Given a Hilbert space $E$, $B\in\LL(H,E)$, and $\sigma_0>0$, set
\begin{align*}
a(u)=(\sigma_0^2+\|Bu\|_E^2)^{1/2},\qquad G(u)=a(u)\PP_*.
\end{align*}
For $E=H$, $B=I_H$, and $\sigma_0=1$, the low-mode coefficients coincide with those in \cite[Example~2.5]{FZ24}.
For general $B$, the diagonal construction in \cite[Example~2.4]{FZ24} gives the right inverse $\KK(u)=a(u)^{-1}Q^{-1/2}|_{V_*}$.
Since $a^{-1}\in\CC_b^2(H)$ and $Q^{-1/2}|_{V_*}$ is bounded, $\KK\in\CC_b^2(H;\LL(V_*,H))$, as required by Assumption~\ref{ap-non}.

The first three derivatives of $a$ are globally bounded.
For $s\ge0$ and $u\in\dot H^s$,
\begin{align*}
\|G(u)\|_{\LL_2^s}^2 =a(u)^2\sum_{j=1}^{N_*} \lambda_j^s (j+1)^{-2} \le C_s(1+\|u\|_s^2).
\end{align*}
Thus Assumption~\ref{ap-G} holds. Since $\|Da(\cdot)\|\le\|B\|_{\LL(H,E)}$,
\begin{align*}
K_6^2 \le \|B\|_{\LL(H,E)}^2\sum_{j=1}^{N_*}(j+1)^{-2} \le \|B\|_{\LL(H,E)}^2.
\end{align*}
The spectral condition therefore holds if
$\lambda_{N_*+1}>3(K_3+\tfrac92\|B\|_{\LL(H,E)}^2)$.
\end{ex}

\begin{ex}  
Let $U=H\oplus V_*$ and $Q=\operatorname{diag}(Q_1,\mathrm{Id}_{V_*})$, where $Q_1$ is a nonzero, nonnegative self-adjoint operator on $H$ satisfying $R_Q:=\|(-A)^{\gamma/2}Q_1^{1/2}\|_{HS(H;H)}<\infty$.
For $a,b\in\rr$ with $a\ne0$ and $\sigma_0>0$, define
\begin{align*}
G(u)(v_1,v_2):=(au+b)v_1+\sigma_0v_2, \qquad (v_1,v_2)\in U_0.
\end{align*}
By \eqref{gamma} and the Sobolev multiplication estimate $\|uw\|_s\le C\|u\|_s\|w\|_\gamma$ for $u\in\dot H^s$, $w\in\dot H^\gamma$, and $s\in\{0,1,\gamma\}$, we have
\begin{align*}
\|G(u)\|_{\LL_2^s}^2 \le CR_Q^2(1+\|u\|_s^2) +\sigma_0^2\sum_{j=1}^{N_*}\lambda_j^s, \qquad s\in\{1,\gamma\}.
\end{align*}
Since $G$ is affine, we have $G\in\CC^3(H;\LL_2^0)$, $D^2G=D^3G=0$, and $K_6\le C|a|R_Q$ independently of $N_*$.
Thus Assumption~\ref{ap-G} holds, and taking $\KK(u)y=(0,\sigma_0^{-1}y)$ for $y\in V_*$ yields Assumption~\ref{ap-non} for sufficiently large $N_*$.

More generally, if $au+b$ is replaced by $g(u)$ with $g\in\CC^1(\rr)$, the Fr\'echet differentiability of $G$ at zero required by Assumption~\ref{ap-G} already forces $g$ to be affine.
Indeed, for any fixed $0\ne w\in Q_1^{1/2}H$, the map $T:H\to H$ defined by $T(u):=G(u)(w,0)=g(u)w$ is then Fr\'echet differentiable at zero.
Choose $\delta>0$ such that $\{|w|\ge\delta\}$ has positive measure.
For $h=r\mathbf{1}_E$ with $r\ne0$ and $E\subset\{|w|\ge\delta\}$ of positive measure, directional differentiation gives $DT(0)h=g'(0)hw$, and hence
\begin{align*}
\frac{\|T(h)-T(0)-DT(0)h\|}{\|h\|} \ge\delta\frac{|g(r)-g(0)-g'(0)r|}{|r|}.
\end{align*}
Since $\|h\|=|r||E|^{1/2}$, letting $|E|\to0$ yields $g(r)=g(0)+g'(0)r$ for all $r\in\rr$. 
\end{ex}


To introduce the fully discrete scheme, for an $N \in \mathbb N_+$, define the generalized spectral projection $\PP_N:\dot H^{-1}\to V_N$ and the spectral Galerkin approximate Laplacian $A_N: V_N \to V_N$ by
\begin{align*}  
\<\PP_N u, v^N\> = \<u, v^N\>_*, \quad \<A_N u^N, v^N\> =-\<\nabla u^N, \nabla v^N\>, \quad u \in \dot H^{-1}, ~ u^N, v^N \in V_N.
\end{align*}
The spectral Galerkin approximation of Eq. \eqref{see} is the following finite-dimensional stochastic differential equation on $V_N$, with $X^N(0)=\PP_N X_0$:
\begin{align}
\dd X^N(t)=&~(A_N X^N(t)+\PP_N F(X^N(t)))\dd t+\PP_N G(X^N(t))\dd W(t),\quad t>0. \label{spe}
\end{align}
For convenience, set
\begin{align}
B_j^M(x):=\PP_MG(x)\widetilde g_j,\quad x\in H, ~ j,M\in\nn_+. \label{BjM}
\end{align}

Following \cite{LS26}, we replace $F$ in \eqref{spe} with the tamed drift $F_\tau$ to obtain a fully discrete scheme that is explicit in the nonlinearity. The resulting fully discrete method, referred to as the GTEM, seeks an $\{\FFF_{t_j}: ~j \in \nn\}$-adapted, $V_N$-valued discrete process $\{X^N_j: ~j \in \nn\}$ such that
\begin{align}
X^N_{j+1} =X^N_j+\tau A_N X^N_{j+1} +\tau \PP_N F_\tau(X^N_j) +\PP_N G(X^N_j) \delta_j W, \label{gtem}
\end{align}
where $\delta_j W:=W(t_{j+1})-W(t_j),~ t_j=j \tau,~ j \in \nn$, with initial datum $X^N_0:=\PP_N X_0$. For $s\ge0$, define $ \ell(s):=\max\{j \in \mathbb N: t_j\le s\}$ and $[s]_\tau:=t_{\ell(s)}$.

The scheme \eqref{gtem} has a unique pathwise solution and defines an $(\FFF_{t_j})$-adapted, time-homogeneous Markov chain.
Iteration yields
\begin{align}
X_j^N=&~S_{N,\tau}^jX_0^N+\tau\sum_{i=0}^{j-1}S_{N,\tau}^{j-i}\PP_NF_\tau(X_i^N) +\sum_{i=0}^{j-1}S_{N,\tau}^{j-i}\PP_NG(X_i^N)\delta_iW, \label{full-sum}
\end{align}
$j \in \nn_+$, where $S_{N,\tau}:=(\mathrm{Id}_{V_N}-\tau A_N)^{-1}$. 
We construct a continuous interpolation of the equivalent representation \eqref{full-sum}: for $j \in \nn$, $\hat X^N(t_j)=X^N_j$, and $t \in [t_j, t_{j+1}]$,
\begin{align}
\dd \hat X^N(t)=[A_N S_{N,\tau} X^N_j+S_{N,\tau} \PP_N F_\tau(X^N_j)] \dd t+S_{N,\tau}\PP_NG(X^N_j)\dd W(t). \label{xhat}
\end{align} 

\subsection{Main results}

Our main result is the following UIT weak error estimate for the GTEM \eqref{gtem} applied to Eq. \eqref{see}. Throughout, without loss of generality, we assume that the initial datum $X_0$ is a deterministic element; all results remain valid provided $X_0 \sim \FFF_0$ possesses finite $p$-moments for sufficiently large $p \ge 2$.

\begin{tm}\label{tm-weak}
Let $X_0\in\dot H^\gamma$ and suppose that Assumptions~\ref{ap-f}--\ref{ap-non} hold.
For any $\varphi\in\CC_b^3(H)$, there exist constants $C>0$ and $\tau_{\max}\in(0,1)$ such that for any $\tau\in(0,\tau_{\max}]$, $N\in\nn_+$, and $m\ge2$,
\begin{align}
&~|\ee[\varphi(X(t_m))-\varphi(X_m^N)]|\notag\\
\le&~C(1+\|X_0\|_\gamma^{8q(q+1)+1}) [(1+t_m^{-(1-\gamma/2)})\tau+(1+t_m^{-1})\lambda_{N+1}^{-(1+\gamma/2)}]. \label{weak}
\end{align}
\end{tm}

Under the assumptions of Theorem~\ref{tm-weak}, existence of an invariant measure $\mu$ follows by the Lyapunov and compactness argument as in \cite{Liu26}, while uniqueness and exponential mixing follow from Corollary~\ref{cor-mix}.
The Feller property and Lemma~\ref{lm-xnm} also yield a numerical invariant measure $\mu_\tau^N$ for sufficiently small $\tau$.
Together with \eqref{weak}, we obtain the following ergodic error estimate.

\begin{cor}\label{cor-erg} 
Suppose that Assumptions~\ref{ap-f}--\ref{ap-non} hold.
For any $\varphi\in\CC_b^3(H)$, there exist constants $C$ and $\tau_{\max}\in(0,1)$ such that, for every $\tau\in(0,\tau_{\max}]$ and $N\in\nn_+$, the GTEM \eqref{gtem} admits an invariant measure $\mu_\tau^N$ on $V_N$ satisfying
\begin{align*}
\Big| \int_H\varphi(x)\,\mu(\dd x)-\int_{V_N}\varphi(x)\,\mu_\tau^N(\dd x) \Big| \le C(\tau+\lambda_{N+1}^{-(1+\gamma/2)}).
\end{align*}
\end{cor}

\section{Uniform Moment Estimates and Exponential Ergodicity}
\label{sec3}

In this section, we develop uniform moment bounds for the GTEM \eqref{gtem} and its interpolation and prove exponential ergodicity of the Galerkin approximation \eqref{spe} and Eq. \eqref{spde}.

\subsection{Moment estimates}

Let us begin with the following UIT moment bounds of the spectral Galerkin approximation \eqref{spe} and the GTEM \eqref{gtem}.

\begin{lm} \label{lm-xnm}  
Let $p\ge 2$ and $X_0\in\dot H^\gamma$, and suppose that Assumptions~\ref{ap-f}--\ref{ap-G} hold. There exist constants $C$ and $\tau_{\max} \in (0,1)$ such that for any $N \in \nn_+$, $\tau \in (0,\tau_{\max}]$, and $s \in \{1,\gamma\}$,
\begin{align}
\sup_{t\ge0}\|X^N(t)\|_{L_\omega^p\dot H^s} + \sup_{m\in\nn}\|X_m^N\|_{L_\omega^p \dot H^s} \le C(1+\|X_0\|_s +\mathbf{1}_{\{s=\gamma\}}\|X_0\|_1^{q+1}). \label{xnm}
\end{align}
\end{lm}

\begin{proof}
The UIT moment estimates for the spectral Galerkin approximation \eqref{spe} in \eqref{xnm} can be obtained by adapting the arguments of \cite[Proposition~2.1]{Liu26} and \cite[Proposition~3.1]{LQ21} to the Galerkin setting.

To estimate \eqref{xnm} for the GTEM \eqref{gtem}, we fix $r\ge1$. Set $\kappa:=2(2r-1)L_5^2+1$ and choose $\tau_r\in(0,\tau_0]$ such that
$2K_2\tau_r^{-1/2}>\kappa+2L_2^2$, where $\tau_0$ is the step-size bound in \eqref{dis-mon}.
For $0<\tau\le\tau_r$, the coercivity argument in \cite[Lemma~1]{LS26} and \cite[Lemma~1]{LW26} yields
\begin{align}
2\<v,F_\tau(v)\>+\tau\|F_\tau(v)\|^2\le C_\kappa-\kappa\|v\|^2,\qquad v\in\dot H^1. \label{Ftau-coe}
\end{align} 
Write $\ee_j[\cdot]:=\ee[\cdot\mid\FFF_{t_j}]$.
For $\FFF_{t_j}$-measurable $a\in\dot H^s$ and $B\in\LL_2^s$, It\^o formula and H\"older inequality yield the conditional Gaussian moment bound
\begin{align}
\ee_j\|a+B\delta_jW\|_s^{2r} \le(\|a\|_s^2+(2r-1)\tau\|B\|_{\LL_2^s}^2)^r, \qquad s\in\{0,1\}. \label{cond-mom}
\end{align}
To see this, apply It\^o formula and H\"older inequality to
$z(t):=\ee_j\|a+B(W(t_j+t)-W(t_j))\|_s^{2r}$:
$z'(t)\le r(2r-1)\|B\|_{\LL_2^s}^2z(t)^{(r-1)/r}$.
Integration proves \eqref{cond-mom}.

Set
$R_j:=X_j^N+\tau\PP_NF_\tau(X_j^N)+\PP_NG(X_j^N)\delta_jW$, then we get $X_{j+1}^N=S_{N,\tau}R_j$. For $0<\tau\le\tau_r$, using $\|S_{N,\tau}\|_{\LL(V_N)}\le1$, \eqref{Ftau-coe}, \eqref{cond-mom}, and \eqref{G-growth}, we obtain
\begin{align*}
\ee_j\|X_{j+1}^N\|^{2r} \le&~(\|X_j^N+\tau\PP_NF_\tau(X_j^N)\|^2 +(2r-1)\tau\|G(X_j^N)\|_{\LL_2^0}^2)^r\\
\le&~((1-\tau)\|X_j^N\|^2+C\tau)^r.
\end{align*}
Since $r\ge1$ and $0<\tau<1$, convexity gives
\begin{align*}
((1-\tau)x+C\tau)^r \le(1-\tau)x^r+C_r\tau, \qquad x\ge0,\quad 0<\tau\le\tau_r.
\end{align*}
Taking expectations and iterating yields 
\begin{align}
\sup_{N\in\nn_+}\sup_{j\in\nn}\ee\|X_j^N\|^{2r}\le C(1+\|X_0\|^{2r}). \label{xnm-0}
\end{align}
For the $\dot H^1$ estimate, the resolvent identity $R_j=({\rm Id}-\tau A_N)X_{j+1}^N$ gives
$\|R_j\|_1^2\ge\|X_{j+1}^N\|_1^2+2\tau\|X_{j+1}^N\|_2^2$.
Using $(a+b)^r\ge a^r+ra^{r-1}b$ for $a,b\ge0$, we obtain
\begin{align*}
\|R_j\|_1^{2r} \ge\|X_{j+1}^N\|_1^{2r} +2r\tau\|X_{j+1}^N\|_1^{2r-2}\|X_{j+1}^N\|_2^2.
\end{align*}
On the other hand, \eqref{cond-mom}, \eqref{dis-mon}, and \eqref{G-gamma} imply for $0<\tau\le\tau_r$
\begin{align*}
\ee_j\|R_j\|_1^{2r} \le&~(\|X_j^N+\tau\PP_NF_\tau(X_j^N)\|_1^2 +(2r-1)\tau\|G(X_j^N)\|_{\LL_2^1}^2)^r\\
\le&~((1+C\tau)\|X_j^N\|_1^2+C\tau)^r \le(1+C_r\tau)\|X_j^N\|_1^{2r}+C_r\tau.
\end{align*}
Hence
\begin{align}
\ee[\|X_{j+1}^N\|_1^{2r-2}(\|X_{j+1}^N\|_1^2+2r\tau\|X_{j+1}^N\|_2^2)] \le (1+C_r\tau)\ee\|X_j^N\|_1^{2r}+C_r\tau. \label{h1-rec}
\end{align}
The interpolation inequality $\|v\|_1^2\le\|v\|\|v\|_2$ and Young inequality give
\begin{align*}
\|v\|_1^{2r} \le (\|v\|_1^{2r-2}\|v\|_2^2)^{r/(r+1)}\|v\|^{2r/(r+1)} \le \varepsilon\|v\|_1^{2r-2}\|v\|_2^2+C_{\varepsilon,r}\|v\|^{2r}, \quad v\in\dot H^2.
\end{align*}
Using the preceding Young estimate and \eqref{xnm-0} to control the term $C_r\tau\ee\|X_j^N\|_1^{2r}$ in \eqref{h1-rec}, we obtain, for $j\ge1$,
\begin{align}
&~\ee[\|X_{j+1}^N\|_1^{2r-2}(\|X_{j+1}^N\|_1^2+2r\tau\|X_{j+1}^N\|_2^2)]\notag\\
\le&~\ee[\|X_j^N\|_1^{2r-2}(\|X_j^N\|_1^2+r\tau\|X_j^N\|_2^2)]+C\tau(1+\|X_0\|^{2r}). \label{h1-rec-abs}
\end{align}
Moreover, the Poincar\'e inequality \eqref{poin} and $\tau\le1$ give
\begin{align*}
&r\tau\ee[\|X_{j+1}^N\|_1^{2r-2}\|X_{j+1}^N\|_2^2] \ge \frac{r\tau}{\lambda_1^{-1}+r}\ee[\|X_{j+1}^N\|_1^{2r-2}(\|X_{j+1}^N\|_1^2+r\tau\|X_{j+1}^N\|_2^2)].
\end{align*}
Combining this estimate with \eqref{h1-rec-abs} yields
\begin{align*}
&~(1+c_r\tau)\ee[\|X_{j+1}^N\|_1^{2r-2} (\|X_{j+1}^N\|_1^2+r\tau\|X_{j+1}^N\|_2^2)]\\
\le&~\ee[\|X_j^N\|_1^{2r-2}(\|X_j^N\|_1^2+r\tau\|X_j^N\|_2^2)]+C\tau(1+\|X_0\|^{2r}),\qquad j\ge1,
\end{align*}
where $c_r:=r/(\lambda_1^{-1}+r)>0$.
The case $j=0$ in \eqref{h1-rec} gives
\begin{align*}
\ee[\|X_1^N\|_1^{2r-2}(\|X_1^N\|_1^2+r\tau\|X_1^N\|_2^2)]\le C(1+\|X_0\|_1^{2r}).
\end{align*}
Iteration and $\ee\|X_j^N\|_1^{2r}\le \ee\|X_j^N\|_1^{2r}+r\tau\ee[\|X_j^N\|_1^{2r-2}\|X_j^N\|_2^2]$ give
\begin{align}
\sup_{N\in\nn_+}\sup_{j\in\nn}\ee\|X_j^N\|_1^{2r} \le C(1+\|X_0\|_1^{2r}). \label{xnm-r}
\end{align}
We next estimate the $\dot H^\gamma$ norm for $0<\tau\le\tau_{\max}$, where $\tau_{\max}:=\min\{\tau_p,\tau_{p(q+1)}\}$.
We apply the discrete smoothing estimate \cite[(B.2)]{CLW26} to the drift and stochastic terms in \eqref{full-sum} with $\beta=\gamma/2$ and $\beta=(\gamma-1)/2$, respectively.
For the drift term, \eqref{f-tau}, \eqref{f-grow}, \eqref{embedding}, and \eqref{xnm-r} with $r=p(q+1)$ yield
\begin{align*}
\Big\|\tau\sum_{j=0}^{m-1}S_{N,\tau}^{m-j}\PP_NF_\tau(X_j^N) \Big\|_{L_\omega^{2p}\dot H^{\gamma}} 
\le&~C\tau\sum_{j=0}^{m-1}t_{m-j}^{-\gamma/2}e^{-ct_{m-j}}  \Big(1+\|X_j^N\|_{L_\omega^{2p(q+1)}\dot H^1}^{q+1} \Big)\\
\le&~C(1+\|X_0\|_1^{q+1}).
\end{align*}
For the stochastic term, the discrete BDG inequality, \eqref{G-gamma}, and \eqref{xnm-r} with $r=p$ give
\begin{align*}
\Big\|\sum_{j=0}^{m-1}S_{N,\tau}^{m-j}\PP_NG(X_j^N)\delta_jW \Big\|_{L_\omega^{2p}\dot H^{\gamma}}^2 \le&~C\tau\sum_{j=0}^{m-1}t_{m-j}^{1-\gamma}e^{-ct_{m-j}} \|G(X_j^N)\|_{L_\omega^{2p}\LL_2^1}^2\\
\le&~C(1+\|X_0\|_1^2).
\end{align*}
Together with $\|S_{N,\tau}^mX_0^N\|_\gamma \le\|X_0\|_\gamma$, these estimates yield \eqref{xnm} for $s=\gamma$. 
\end{proof}

Next, we have the following UIT moment bounds of the interpolation \eqref{xhat} of the GTEM \eqref{gtem}.

\begin{lm}\label{lm-xhat}
Let $p\ge 2$ and $X_0\in\dot H^\gamma$, and suppose that Assumptions~\ref{ap-f}--\ref{ap-G} hold. There exist constants $C>0$ and $\tau_{\max}\in(0,1)$
such that, for every $N\in\nn_+$, $\tau\in(0,\tau_{\max}]$,
and $r\in\{1,\gamma\}$,
\begin{align}
\sup_{m\in\nn}\ee\sup_{t\in[t_m,t_{m+1}]} \|\hat X^N(t)\|_r^p \le C(1+\|X_0\|_r +\mathbf{1}_{\{r=\gamma\}}\|X_0\|_1^{q+1})^p. \label{Xhat}
\end{align}
Moreover, for every $\nu\in[0,r-1]$, $m\in\nn$, and
$t_m\le s<t\le t_{m+1}$,
\begin{align}
\|\hat X^N(t)-\hat X^N(s)\|_{L_\omega^p\dot H^\nu} \le C(1+\|X_0\|_r +\mathbf{1}_{\{r=\gamma\}}\|X_0\|_1^{q+1}) (t-s)^{1/2}. \label{Xhat-hol}
\end{align}
\end{lm}

\begin{proof} 
By \eqref{gtem} and \eqref{xhat}, for $t\in[t_m,t_{m+1}]$, we have
\begin{align*}
\hat X^N(t) =&~\frac{t_{m+1}-t}{\tau}X_m^N+\frac{t-t_m}{\tau}X_{m+1}^N\\
&~+S_{N,\tau}\PP_NG(X_m^N) \Big[W(t)-W(t_m)-\frac{t-t_m}{\tau}\delta_mW \Big].
\end{align*}
Thus, triangle and BDG inequalities, \eqref{G-gamma}, and Lemma~\ref{lm-xnm} yield \eqref{Xhat}.

By \eqref{f-tau}, \eqref{f-grow}, and \eqref{embedding}, for $v\in V_N$,
\begin{align*}
\|F_\tau(v)\|\le C\min\{\tau^{-1/2}(1+\|v\|),1+\|v\|_1^{q+1}\}.
\end{align*}
We use the first bound for $r=1$ and the second for $r=\gamma$.
For $0\le\nu\le r-1$, the one-step case of the discrete smoothing estimate \cite[(B.2)]{CLW26} then gives
\begin{align*}
\|A_NS_{N,\tau}v\|_\nu \le&~C\tau^{-1/2}\|v\|_r,\\
\|S_{N,\tau}\PP_NF_\tau(v)\|_\nu \le&~C\tau^{-\nu/2}\|F_\tau(v)\| \le C\tau^{-1/2}(1+\|v\|_1^{1+q\mathbf{1}_{\{r=\gamma\}}}).
\end{align*}
Consequently, \eqref{xhat}, the BDG inequality, \eqref{G-gamma}, \eqref{xnm-r}, and \eqref{xnm} yield
\begin{align*}
&~\|\hat X^N(t)-\hat X^N(s)\|_{L_\omega^p\dot H^\nu}\\
\le&~C (1+\|X_0\|_r+\mathbf{1}_{\{r=\gamma\}}\|X_0\|_1^{q+1}) [(t-s)\tau^{-1/2}+(t-s)^{1/2}].
\end{align*}
The desired H\"older estimate \eqref{Xhat-hol} follows since $t-s \le \tau$.
\end{proof}

For long-time estimates of the associated BKE of the spectral Galerkin approximation in Section \ref{sec5}, we need a positive-time moment bound that is uniform in the initial state and the Galerkin dimension.

\begin{lm}\label{lm-mom}
Suppose that Assumptions~\ref{ap-f}--\ref{ap-G} hold.
For every $r\ge1$, there exists a constant $C_r>0$ such that
\begin{align}
\sup_{N\ge1}\sup_{x\in V_N}\ee\|X^N(t,x)\|^r\le C_r(t\wedge1)^{-r/q},\qquad t>0. \label{x-mom}
\end{align}
\end{lm}

\begin{proof} 
For $r\ge2$, applying It\^o formula to $\|X^N(t,x)\|^r$ and using \eqref{F-coe}, \eqref{G-growth}, together with H\"older, Young, and Jensen inequalities, we obtain
\begin{align*}
\partial_t \ee\|X^N(t,x)\|^r \le&~-c_r\ee\|X^N(t,x)\|^{r+q}+C_r(1+\ee\|X^N(t,x)\|^r)\\
\le&~-\frac{c_r}{2}(\ee\|X^N(t,x)\|^r)^{1+q/r}+\widetilde C_r.
\end{align*}
Set $R_r:=(4\widetilde C_r/c_r)^{r/(r+q)}$.
Whenever $\ee\|X^N(t,x)\|^r\ge R_r$, we have
\begin{align*}
\partial_t \ee\|X^N(t,x)\|^r \le&~-\frac{c_r}{4}(\ee\|X^N(t,x)\|^r)^{1+q/r}.
\end{align*}
Consequently,
\begin{align*}
\partial_t (\ee\|X^N(t,x)\|^r)^{-q/r} =&~-\frac qr(\ee\|X^N(t,x)\|^r)^{-1-q/r}\partial_t \ee\|X^N(t,x)\|^r\ge\frac{q c_r}{4r}.
\end{align*}
Since $-(c_r/2)R_r^{1+q/r}+\widetilde C_r=-\widetilde C_r<0$, the scalar comparison principle implies that $\ee\|X^N(t,x)\|^r\le R_r$ for all $t\ge s$ whenever $\ee\|X^N(s,x)\|^r\le R_r$.
If the moment stays above $R_r$ throughout $[0,t]$, integrating the differential inequality for $(\ee\|X^N(t,x)\|^r)^{-q/r}$ gives $\ee\|X^N(t,x)\|^r\le(qc_rt/(4r))^{-r/q}$.
Consequently, 
\begin{align*}
\ee\|X^N(t,x)\|^r\le\max\{R_r,(qc_rt/(4r))^{-r/q}\}\le C_r(t\wedge1)^{-r/q},\qquad t>0.
\end{align*}
For $1\le r<2$, H\"older inequality and the case $r=2$ yield
\begin{align*}
\ee\|X^N(t,x)\|^r\le(\ee\|X^N(t,x)\|^2)^{r/2}\le C_r(t\wedge1)^{-r/q}.
\end{align*}
This proves \eqref{x-mom}.
\end{proof}

\subsection{Exponential ergodicity}

Denote by $P_t$ and $P_t^N$ the Markov semigroups associated with Eq.~\eqref{spde} and the spectral approximation \eqref{spe}, respectively:  
\begin{align*}
P_t \phi(x):= \mathbb E \phi(X(t, x)), & \quad \phi \in \operatorname{Lip}_b(H), ~ t \ge 0, ~ x \in H, \\
P_t^N \phi(x^N):= \mathbb E \phi(X^N(t, x^N)), & \quad \phi \in \operatorname{Lip}_b(V_N), ~ t \ge 0, ~ x^N \in V_N.
\end{align*}
We have the following exponential ergodicity of $P_t^N$ on $V_N$.

\begin{tm}\label{tm-erg}
Suppose that Assumptions~\ref{ap-f}--\ref{ap-non} hold.
For every $N\ge N_*$, $P_t^N$ is exponentially ergodic on $V_N$ with respect to a unique invariant measure $\mu^N$: there exist constants $C$ and $c$ such that, for every $\phi \in \operatorname{Lip}_b(V_N)$ and $x \in V_N$,
\begin{align}
| P_t^N\phi(x)-\mu^N(\phi) | \le C\|\phi\|_{\rm Lip}e^{-ct}(1+\|x\|^2), \quad t \ge 0. \label{expon-inv}
\end{align}
Consequently, for all $x,y\in V_N$,
\begin{align}
|P_t^N\phi(x)-P_t^N\phi(y)| \le C\|\phi\|_{\rm Lip}e^{-ct}(1+\|x\|^2+\|y\|^2), \quad t \ge 0. \label{expon-est}
\end{align}
\end{tm}

\begin{proof}
Let $t \ge 0$ and $x,y\in V_N$.
Write $W=Q^{1/2}\widetilde W$, where $\widetilde W$ is a cylindrical Wiener process on $U$, and set $\Sigma(u):=G(u)Q^{1/2}$.

Applying It\^o formula to $\|X^N(t, \cdot)\|^2$ and using \eqref{F-coe}, \eqref{G-growth}, and Young  inequality, we obtain that for every $\kappa>0$ there exists a $C_\kappa>0$ independent of $N$ and $t$ such that 
\begin{align*}
\partial_t \ee\|X^N(t,x)\|^2 \le-\kappa\ee\|X^N(t,x)\|^2+C_\kappa.
\end{align*}
Gronwall inequality then yields
\begin{align}
\ee\|X^N(t,x)\|^2 \le e^{-\kappa t}\|x\|^2 + C_\kappa \kappa^{-1}(1-e^{-\kappa t}). \label{mix-Lyap}
\end{align} 
Moreover, applying It\^o formula to $\|X^N(t,x)-X^N(t,y)\|^2$ and using \eqref{f'}, \eqref{DG}, the Poincar\'e inequality \eqref{poin}, and Gronwall inequality, we obtain
\begin{align}
\ee\|X^N(t,x)-X^N(t,y)\|^2 \le e^{(2K_3+K_6^2-2\lambda_1)t}\|x-y\|^2, \label{mix-sync}
\end{align} 
which shows that $P_t^N$ is Feller.

For $T>0$, define $\nu_T^N:=\frac1T\int_0^TP_t^N(0,\cdot)\dd t$. 
By \eqref{mix-Lyap},
\begin{align*}
\nu_T^N(\|\cdot \|^2)=\frac1T\int_0^T\ee\|X^N(t,0)\|^2\dd t\le \frac{C_\kappa}{\kappa T}\int_0^T(1-e^{-\kappa t})\dd t \le C.
\end{align*}
Markov inequality therefore gives, for every $R>0$,
\begin{align*}
\sup_{T\ge1}\nu_T^N(\{z\in V_N:\|z\|>R\}) \le&~ \frac1{R^2}\sup_{T\ge1}\int_{V_N}\|z\|^2\nu_T^N(\dd z) \le \frac{C}{R^2}.
\end{align*}
For fixed $N$, closed bounded subsets of $V_N$ are compact, so $(\nu_T^N)_{T\ge1}$ is tight.
By Prokhorov theorem, there exist $T_j\to\infty$ and a probability measure $\mu^N$ such that $\nu_{T_j}^N\Rightarrow\mu^N$. 
Since $P_t^N$ is Feller, the Krylov--Bogoliubov theorem implies that $\mu^N$ is invariant.
The function $z\mapsto\|z\|^2$ is nonnegative and continuous, so the Portmanteau theorem yields
$\mu^N(\|\cdot \|^2) 
\le \liminf_{j\to\infty} \nu_{T_j}^N(\|\cdot \|^2)
\le C$.

Choose $\ell>0$ such that $\Lambda_*:=\min\{\lambda_1+\ell,\lambda_{N_*+1}\}-K_3 - K_6^2/2>0$. 
For $x,y\in V_N$, consider the controlled equation
\begin{align}
\dd Y^N(t) =&~[A_NY^N(t)+\PP_NF(Y^N(t))+\ell\PP_*(X^N(t)-Y^N(t))]\dd t\notag\\
&~+\PP_NG(Y^N(t))\dd W(t),\qquad Y^N(0)=y. \label{mix-aux}
\end{align}
For fixed $N\ge N_*$, \eqref{f'}-\eqref{f-grow} and \eqref{DG} ensure that the coupled system has a continuous, one-sided Lipschitz drift of polynomial growth and a globally Lipschitz diffusion.
Moreover,
\begin{align*}
2\ell\langle\PP_*(u-v),v\rangle \le\ell\|\PP_*u\|^2-\ell\|\PP_*v\|^2 \le\ell\|u\|^2,\qquad u,v\in V_N.
\end{align*}
Together with \eqref{f-coe} and \eqref{G-growth}, this verifies coercivity.
Thus \cite[Theorem~1.1]{LR10}, with $\alpha=2$ and $\beta=2q$, yields a unique global solution $(X^N,Y^N)$.

For $Z^N:=X^N-Y^N$, It\^o formula, \eqref{f'}, \eqref{DG}, and spectral decomposition give
\begin{align*}
&~\dd\|Z^N(t)\|^2-2\<Z^N(t),\PP_N(G(X^N(t))-G(Y^N(t)))\dd W(t)\>\\
\le&~ [-2\|\nabla Z^N(t)\|_{L_\xi^2}^2-2\ell\|\PP_*Z^N(t)\|^2 +(2K_3+K_6^2)\|Z^N(t)\|^2]\dd t\\
\le&~ -2\Lambda_*\|Z^N(t)\|^2\dd t.
\end{align*}
Applying the integrating factor $e^{2\Lambda_*t}$, localizing, and using Fatou lemma yield
\begin{align}
\ee\|X^N(t)-Y^N(t)\|^2 \le e^{-2\Lambda_*t}\|x-y\|^2. \label{mix-FP}
\end{align}

We next compare the law of $Y^N(t)$ with $P_t^N(y,\cdot)$. 
Define $v^N:=\ell\KK(Y^N)\PP_*Z^N$.
By the boundedness of $\KK$, the contractivity of $\PP_*$, and \eqref{mix-FP},
\begin{align}
\ee\int_0^t\|v^N(s)\|_U^2\dd s \le&~ \ell^2\sup_{u\in H}\|\KK(u)\|_{\LL(V_{N_*},U)}^2\int_0^t\ee\|Z^N(s)\|^2\dd s \le C_1\|x-y\|^2, \label{mix-energy}
\end{align}
for every $t \ge 0$, where $C_1:=\ell^2 (2\Lambda_*)^{-1} \sup_{u\in H}\|\KK(u)\|_{\LL(V_{N_*},U)}^2$.
We compare the law of $Y^N(t)$ with $P_t^N(y,\cdot)$ by a stopped Girsanov argument, following \cite[Proof of Theorem~A.2]{BKS20}.
Fix $t>0$.
For $L>0$, set
\begin{align*}
\sigma_L^N:=\inf  \Big\{s\ge0:\int_0^s\|v^N(r)\|_U^2\dd r\ge L \Big\}, \qquad v_L^N(s):=v^N(s)\mathbf{1}_{\{s<\sigma_L^N\}}.
\end{align*}
Let $Y_L^N$ agree with $Y^N$ up to $\sigma_L^N$ and solve the original equation thereafter, driven by the same Wiener process.
Assumption~\ref{ap-non} gives $\PP_N\Sigma(Y^N)v^N=\ell\PP_*Z^N$.
Then
\begin{align*}
\dd Y_L^N(s) =&~ [A_NY_L^N(s)+\PP_NF(Y_L^N(s))]\dd s +\PP_NG(Y_L^N(s))Q^{1/2}[\dd\widetilde W(s)+v_L^N(s)\dd s], 
\end{align*}
with $Y_L^N(0)=y$.
By the definition of $v_L^N$, $\ee\exp\{\frac12\int_0^t\|v_L^N(s)\|_U^2\dd s\} \le e^{L/2}<\infty$.
Novikov condition holds, and we can define an equivalent probability measure $\pp_{L,t}$ on $\FFF_t$ by
\begin{align*}
\frac{\dd\pp_{L,t}}{\dd\pp}=\exp \Big\{-\int_0^t\langle v_L^N(s),\dd\widetilde W(s)\rangle_U-\frac12\int_0^t\|v_L^N(s)\|_U^2\,\dd s \Big\}.
\end{align*}
Under $\pp_{L,t}$, the process $\widetilde W+\int_0^\cdot v_L^N(s)\dd s$ is a cylindrical Wiener process on $U$.
Uniqueness in law for the original equation therefore gives $\mathcal L_{\pp_{L,t}}(Y_L^N(t))=P_t^N(y,\cdot)$.
For probability measures $\nu$ and $\mu$, define their relative entropy by $D_{\rm KL}(\nu\mid\mu)
:=\int\log(\frac{\dd\nu}{\dd\mu})\dd\nu$ if $\nu\ll\mu$, and set $D_{\rm KL}(\nu\mid\mu):=+\infty$ otherwise.
Applying the data-processing inequality \cite[Theorem~9]{vEH14} with $\alpha=1$ to the map $\omega\mapsto Y_L^N(t,\omega)$ and \eqref{mix-energy}, we obtain
\begin{align}
& D_{\rm KL}(\mathcal L_\pp(Y_L^N(t))\mid P_t^N(y,\cdot)) \le~ D_{\rm KL}(\pp\mid\pp_{L,t}) \notag\\
=&~\ee \Big[ \int_0^t\<v_L^N,\dd\widetilde W\>_U+\frac12\int_0^t\|v_L^N\|_U^2\dd s \Big] \le \frac{C_1}{2}\|x-y\|^2. \label{mix-KL-L}
\end{align}
For probability measures $\nu$ and $\mu$ on $V_N$, set $d_{\rm TV}(\nu,\mu):=\sup_{A\in\mathcal B(V_N)}|\nu(A)-\mu(A)|$.
Since $Y_L^N$ and $Y^N$ agree up to $\sigma_L^N$, Markov inequality and \eqref{mix-energy} give
\begin{align*}
d_{\rm TV}(\mathcal L_\pp(Y_L^N(t)),\mathcal L_\pp(Y^N(t))) \le&~\pp(Y_L^N(t)\ne Y^N(t))\le\pp(\sigma_L^N\le t)\\
\le&~\frac1L\ee\int_0^t\|v^N(s)\|_U^2\,\dd s \le\frac{C_1}{L}\|x-y\|^2 \to 0, 
\end{align*}
as $L \to \infty$.
Thus $\mathcal L_\pp(Y_L^N(t))$ converges to $\mathcal L_\pp(Y^N(t))$ in total variation.
The lower semicontinuity of relative entropy \cite[Theorem~15]{vEH14}, with $\alpha=1$, and \eqref{mix-KL-L} imply
\begin{align}
D_{\rm KL}(\mathcal L_\pp(Y^N(t))\mid P_t^N(y,\cdot)) \le&~ \liminf_{L\to\infty}D_{\rm KL}(\mathcal L_\pp(Y_L^N(t))\mid P_t^N(y,\cdot)) 
\le C_1 \|x-y\|^2/2. \label{mix-KL}
\end{align}
Applying the bounds in \cite[Lemma~A.1, (A.1)--(A.2)]{BKS20} to \eqref{mix-KL}, we obtain
\begin{align}
d_{\rm TV}(\mathcal L_\pp(Y^N(t)),P_t^N(y,\cdot)) 
\le&~ \sqrt{C_1}\|x-y\|/2, \label{mix-TV}\\
d_{\rm TV}(\mathcal L_\pp(Y^N(t)),P_t^N(y,\cdot)) 
\le&~1- e^{-C_1\|x-y\|^2/2}/2. \label{mix-ovlp}
\end{align}
Set $\beta:=\max\{1,2\sqrt{C_1}\}$ and $d_\beta(x,y):=\min\{1,\beta\|x-y\|\}$.
For probability measures $\nu$ and $\mu$ on $V_N$, define
\begin{align*}
W_{d_\beta}(\nu,\mu):=\inf_{\pi\in\Pi(\nu,\mu)}\int_{V_N\times V_N}d_\beta(x,y)\,\pi(\dd x,\dd y),
\end{align*}
where $\Pi(\nu,\mu)$ denotes the set of couplings of $\nu$ and $\mu$.
Since $d_\beta(u,v)\le\mathbf{1}_{\{u\ne v\}}$, the maximal coupling characterization of total variation \cite[Chapter~3, Theorem~7.3 and Eq.~(8.19)]{Thorisson00} gives
\begin{align*}
W_{d_\beta}(\nu,\mu)\le\inf_{\pi\in\Pi(\nu,\mu)}\pi(\{(u,v)\in V_N\times V_N:u\ne v\})=d_{\rm TV}(\nu,\mu).
\end{align*}
The triangle inequality, the coupling $(X^N(t),Y^N(t))$, and \eqref{mix-FP} give
\begin{align}
W_{d_\beta}(P_t^N(x,\cdot),P_t^N(y,\cdot)) \le&~ \ee d_\beta(X^N(t),Y^N(t)) +d_{\rm TV}(\mathcal L_\pp(Y^N(t)),P_t^N(y,\cdot))\notag\\
\le&~ \beta e^{-\Lambda_*t}\|x-y\| +d_{\rm TV}(\mathcal L_\pp(Y^N(t)),P_t^N(y,\cdot)). \label{mix-dist}
\end{align}
We follow the weighted contraction argument of \cite[Proof of Theorem~4.8]{HMS11}.
Set $R:=8(1+C_\kappa/\kappa)$ and fix  $T\ge\max\{\frac{\log4}{\kappa}, \frac{C_1R+\log(4\beta\sqrt{2R})}{\Lambda_*}\}$.
This choice ensures
\begin{align*}
e^{-\kappa T}\le\frac14,\qquad e^{-\Lambda_*T}\le\frac14,\qquad \beta e^{-\Lambda_*T}\sqrt{2R}\le\frac14e^{-C_1R}.
\end{align*}
Define
\begin{align*}
\delta:=\frac{e^{-C_1R}}{16(1+C_\kappa/\kappa)},\qquad \widetilde d(x,y):=\sqrt{d_\beta(x,y)[1+\delta\|x\|^2+\delta\|y\|^2]}.
\end{align*}
Let $W_{\widetilde d}$ denote the optimal transport cost defined by the same coupling formula as $W_{d_\beta}$.
For fixed $x,y\in V_N$, let $\pi_0$ be an optimal coupling for $W_{d_\beta}(P_T^N(x,\cdot),P_T^N(y,\cdot))$, which exists since $d_\beta$ is bounded and continuous.
Cauchy--Schwarz inequality and \eqref{mix-Lyap} give
\begin{align}
&W_{\widetilde d}(P_T^N(x,\cdot),P_T^N(y,\cdot))^2 \le \Big(\int\widetilde d(u,v)\,\pi_0(\dd u,\dd v) \Big)^2 \notag\\
\le&~\Big(\int d_\beta(u,v)\,\pi_0(\dd u,\dd v) \Big) \Big(\int[1+\delta\|u\|^2+\delta\|v\|^2]\,\pi_0(\dd u,\dd v) \Big) \notag\\
\le&~W_{d_\beta}(P_T^N(x,\cdot),P_T^N(y,\cdot))[1+\delta e^{-\kappa T}(\|x\|^2+\|y\|^2)+2\delta C_\kappa/\kappa]. \label{mix-weight}
\end{align}
If $d_\beta(x,y)<1$, then \eqref{mix-dist}, \eqref{mix-TV}, and the choices of $\beta$ and $T$ imply
\begin{align*}
W_{d_\beta}(P_T^N(x,\cdot),P_T^N(y,\cdot)) 
\le&~ (e^{-\Lambda_*T}+ \sqrt{C_1}/[2\beta]) d_\beta(x,y)
\le d_\beta(x,y)/2.
\end{align*}
Since $2\delta C_\kappa/\kappa\le e^{-C_1R}/8 \le 1/8$, \eqref{mix-weight} yields
\begin{align*}
W_{\widetilde d}(P_T^N(x,\cdot),P_T^N(y,\cdot))^2 
\le&~ (1+2\delta C_\kappa/\kappa)\widetilde d(x,y)^2/2
\le 3\widetilde d(x,y)^2/4.
\end{align*}
If $d_\beta(x,y)=1$ and $\|x\|^2+\|y\|^2\le R$, then $\|x-y\|^2\le2R$.
By \eqref{mix-dist}, \eqref{mix-ovlp}, and the choice of $T$,
\begin{align*}
W_{d_\beta}(P_T^N(x,\cdot),P_T^N(y,\cdot)) \le&~\beta e^{-\Lambda_*T}\sqrt{2R}+1- e^{-C_1R}/2 
\le 1- e^{-C_1R}/4.
\end{align*}
Combining this with \eqref{mix-weight} gives
\begin{align*}
W_{\widetilde d}(P_T^N(x,\cdot),P_T^N(y,\cdot))^2 
\le&~ (1- e^{-C_1R}/4 ) (1+ 2 \delta C_\kappa/\kappa ) \widetilde d(x,y)^2 \\
\le&~ (1- e^{-C_1R}/4 ) (1+ e^{-C_1R}/8 ) \widetilde d(x,y)^2 \\
\le&~ (1- e^{-C_1R}/8) \widetilde d(x,y)^2.
\end{align*}
If $d_\beta(x,y)=1$ and $\|x\|^2+\|y\|^2>R$, we use $W_{d_\beta}\le1$, $e^{-\kappa T}\le 1/4$, and $2C_\kappa/\kappa\le R/4<(\|x\|^2+\|y\|^2)/4$ in \eqref{mix-weight} to obtain
\begin{align*}
W_{\widetilde d}(P_T^N(x,\cdot),P_T^N(y,\cdot))^2 \le&~1+\frac{\delta}{4}(\|x\|^2+\|y\|^2) + \frac{2 \delta C_\kappa}\kappa \le \frac{1+\delta R/2}{1+\delta R}\widetilde d(x,y)^2.
\end{align*}
The last inequality follows because $s\mapsto(1+\delta s/2)/(1+\delta s)$ is decreasing.
Since $\delta R=\frac12e^{-C_1R}$ and $0<e^{-C_1R}\le1$, the three cases yield
\begin{align}
W_{\widetilde d}(P_T^N(x,\cdot),P_T^N(y,\cdot)) 
\le (1- e^{-C_1R}/8)^{1/2} \,\widetilde d(x,y),\qquad x,y\in V_N. \label{mix-contr}
\end{align}
For $\phi\in\operatorname{Lip}_b(V_N)$, we prove by induction that
\begin{align}
|P_{nT}^N\phi(x)-P_{nT}^N\phi(y)| \le 2\|\phi\|_{\rm Lip} 
(1-e^{-C_1R}/8)^{n/2} \widetilde d(x,y),\qquad n\in\nn. \label{mix-iter}
\end{align}
For $n=0$, this follows from $P_0^N\phi=\phi$ and the bound 
\begin{align*}
|\phi(x)-\phi(y)|\le2\|\phi\|_{\rm Lip}d_\beta(x,y)\le2\|\phi\|_{\rm Lip}\widetilde d(x,y).
\end{align*}
Suppose that \eqref{mix-iter} holds for some $n\in\nn$.
The semigroup property, integration against couplings, and \eqref{mix-contr} then give
\begin{align*}
&~|P_{(n+1)T}^N\phi(x)-P_{(n+1)T}^N\phi(y)|\\
\le&~2\|\phi\|_{\rm Lip} (1-e^{-C_1R}/8)^{n/2} W_{\widetilde d}(P_T^N(x,\cdot),P_T^N(y,\cdot))\\
\le&~2\|\phi\|_{\rm Lip} (1-e^{-C_1R}/8)^{(n+1)/2} \widetilde d(x,y).
\end{align*}
This completes the induction.
Moreover, the supremum norm contraction and \eqref{mix-sync} yield
\begin{align*}
\|P_s^N\phi\|_{\rm Lip} \le&~\|\phi\|_0+e^{(K_3+K_6^2/2-\lambda_1)s}\operatorname{Lip}(\phi) \le C_T\|\phi\|_{\rm Lip},\quad 0\le s<T.
\end{align*}
For $t=nT+s$ with $0\le s<T$, applying \eqref{mix-iter} to $P_s^N\phi$ gives
\begin{align*}
|P_t^N\phi(x)-P_t^N\phi(y)| \le&~C\|\phi\|_{\rm Lip} (1-e^{-C_1R}/8)^{n/2}\widetilde d(x,y)\\
\le&~C e^{-ct}\|\phi\|_{\rm Lip}(1+\|x\|^2+\|y\|^2),
\end{align*}
where $c:=-(2T)^{-1}\log(1-e^{-C_1R}/8)>0$.
This proves \eqref{expon-est}.
By invariance of $\mu^N$, \eqref{expon-est}, and the uniform second-moment bound for $\mu^N$,
\begin{align*}
|P_t^N\phi(x)-\mu^N(\phi)| =&~\Big|\int_{V_N}[P_t^N\phi(x)-P_t^N\phi(y)]\,\mu^N(\dd y) \Big| \le Ce^{-ct}\|\phi\|_{\rm Lip}(1+\|x\|^2).
\end{align*}
This proves \eqref{expon-inv}. 
\end{proof}

As a consequence of the exponential ergodicity of $P_t^N$ in Theorem \ref{tm-erg}, we have the following exponential ergodicity of $P_t$ on $H$.

\begin{cor}\label{cor-mix}
Under Assumptions~\ref{ap-f}--\ref{ap-non}, $P_t$ is exponentially ergodic on $H$ with respect to a unique invariant measure $\mu$: there exist constants $C$ and $c$ such that, for every $\phi \in \operatorname{Lip}_b(H)$, $t \ge 0$, and $x \in H$, 
\begin{align}
|P_t\phi(x)-\mu(\phi)| \le Ce^{-ct}\|\phi\|_{\rm Lip}(1+\|x\|^2). \label{mix-spde}
\end{align}
\end{cor}

\begin{proof}
Fix $T>0$ and take $X_0=x\in\dot H^\gamma$.
For $v\in\dot H^\gamma$, the spectral expansion gives $\|(\mathrm{Id}-\PP_N)v\|\le\lambda_{N+1}^{-\gamma/2}\|v\|_\gamma$.
Combining this bound with the mean value theorem, \eqref{gamma}, \eqref{F1}, and \eqref{xnm} with $p=2(q+1)$ and $s=\gamma$, we obtain, for $M\ge N$,
\begin{align*}
&~\sup_{0\le t\le T}\ee[\|(\mathrm{Id}-\PP_N)X^M(t)\|^2+\|F(X^M(t))-F(\PP_NX^M(t))\|^2]\\
\le&~C(1+\|x\|_\gamma^{2(q+1)^2})\lambda_{N+1}^{-\gamma}.
\end{align*}
Applying It\^o formula to $\|\PP_NX^M-X^N\|^2$ and using \eqref{f'}, \eqref{DG}, and the preceding estimate, we obtain by Gronwall inequality and orthogonality that 
\begin{align*}
\sup_{0\le t\le T}\ee\|X^M(t)-X^N(t)\|^2\le C_T(1+\|x\|_\gamma^{2(q+1)^2})\lambda_{N+1}^{-\gamma}.
\end{align*}
Hence $X^N\to\bar X$ in $C([0,T];L^2(\Omega;H))$ for some $\bar X$.
By \eqref{gamma}, \eqref{F1}, and \eqref{xnm}, H\"older inequality and interpolation yield, uniformly for $t\in[0,T]$,
\begin{align*}
\|F(X^M(t))-F(X^N(t))\|_{L_\omega^2H} \le&~C(1+\|x\|_\gamma^{q(q+1)+3/4})\|X^M(t)-X^N(t)\|_{L_\omega^2H}^{1/4}.
\end{align*}
Thus $F(X^N)$ converges in $L^2(\Omega\times(0, T); H)$, and passage to an almost-everywhere convergent subsequence identifies its limit as $F(\bar X)$ by continuity of $f$. By \eqref{xnm} and weak compactness, $X^N\rightharpoonup\bar X$ in $L^2(\Omega\times(0,T);\dot H^1)$ along a subsequence. Testing \eqref{spe} against $\PP_Nv$ for $v\in\dot H^1$ and using the preceding convergence results, \eqref{DG}, and It\^o isometry, we obtain the variational formulation of Eq. \eqref{see} for $\bar X$ by passing to the limit. By the standard variational It\^o formula, $\bar X$ admits an $H$-valued continuous version. Uniqueness therefore yields $\bar X=X(\cdot,x)$.
%

Applying It\^o formula to $\|X(t,x)-X(t,y)\|^2$ and using \eqref{f'}, \eqref{DG}, and the Poincar\'e inequality \eqref{poin}, we obtain the same estimate as in \eqref{mix-sync} for the exact equation.
For fixed $t\ge0$ and $x\in H$, stability of the exact and Galerkin solutions, together with convergence for the initial datum $\PP_jx\in\dot H^\gamma$, gives
\begin{align*}
\limsup_{N\to\infty}\|X(t,x)-X^N(t,\PP_Nx)\|_{L_\omega^2H}\le2e^{(K_3+K_6^2/2-\lambda_1)t}\|x-\PP_jx\|.
\end{align*}
Letting $j\to\infty$ proves $X^N(t,\PP_Nx)\to X(t,x)$ in $L^2(\Omega;H)$, and hence
\begin{align*}
P_t^N\phi(\PP_Nx)\longrightarrow P_t\phi(x),\qquad t\ge0,\quad x\in H,\quad \phi\in\operatorname{Lip}_b(H).
\end{align*}
Since $\|\PP_Nv\|\le\|v\|$ and the constants in \eqref{expon-est} are independent of $N$, applying that estimate to $\PP_Nx,\PP_Ny$ and letting $N\to\infty$ yields
\begin{align*}
|P_t\phi(x)-P_t\phi(y)|\le Ce^{-ct}\|\phi\|_{\rm Lip}(1+\|x\|^2+\|y\|^2),\qquad x,y\in H.
\end{align*}
By the Lyapunov and compactness argument as in \cite{Liu26}, $P_t$ admits an invariant measure $\mu$ satisfying $\int_H\|y\|^2\mu(\dd y)<\infty$.
Integrating in $y$ against $\mu$ and using its invariance and finite second moment gives \eqref{mix-spde}.  
\end{proof}

\section{Finite-time Regularity of BKE and Approximate BEL Formulas}
\label{sec4}

In this section, we revisit finite-time regularity estimates for the BKE associated with the spectral Galerkin approximation \eqref{spe} and establish two approximate BEL formulas. 

We take $M\ge\max\{N,N_*\}$ throughout.
For $\varphi\in\CC_b^3(H)$, define
\begin{align*}
U^M(t,x):=P_t^M\varphi(x)=\ee\varphi(X^M(t,x)),\quad t\ge0, ~ x\in V_M.
\end{align*}
For notational convenience, sometimes we write $U_{t, \cdot}^M :=U_t^M(\cdot):=U^M(t,\cdot)$ for $t \in \rr_+$ whenever no confusion arises.
Then $U_0^M=\varphi$ and It\^o formula yields that
\begin{align}
\partial_t U_{t,x}^M =&~\langle A_M x+\PP_M F(x), DU_{t,x}^M \rangle + \frac12 \sum_{j \ge 1} D^2 U_{t,x}^M (B_j^M(x),B_j^M(x)), \label{kol}
\end{align} 
for $t>0$ and $x\in V_M$, where $B_j^M$ is given in \eqref{BjM}.

\subsection{Finite-time regularity of BKE}

Fix $r_0=10$ and a finite constant $R\ge10(4q-1)$, and define
\begin{align*}
\Psi_t^{(r)}(x):=1+\sup_{0\le s\le t}\|X^M(s,x)\|_{L_\omega^R L_\xi^\infty}^{r},\quad r>0, ~ t>0,~ x\in V_M.
\end{align*}
By \eqref{gamma} and \eqref{xnm}, for any $r,t>0$ and $x\in V_M$,
\begin{align}
\Psi_t^{(r)}(x)\le C_r(1+\|x\|_\gamma^r+\|x\|_1^{r(q+1)}). \label{psi-est}
\end{align}
For later use, set $\kappa_{d,\varrho}:=\max(d/4-\varrho,0)$, $\widetilde\kappa_{d,\chi}:=\max(d/2-1-\chi/2,0)$, and $\kappa_{d,\varrho,\chi}:=\max(\kappa_{d,\varrho},\widetilde\kappa_{d,\chi})$.

Write $\eta^h=DX^M h$, $\zeta^{h,k}=D^2X^M(h,k)$, and $\psi^{h,k,l}=D^3X^M(h,k,l)$.
For fixed $M$, Appendix~\ref{app-B} justifies differentiation under the expectation.
The chain rule therefore gives, for $x,h,k,l\in V_M$ and $t>0$, the following identities, with the arguments $(t,x)$ suppressed on the RHS:
\begin{align*}
DU_t^M h =&~\ee[D\varphi(X^M)\eta^h],\\
D^2U_t^M (h,k) =&~\ee[D\varphi(X^M)\zeta^{h,k}+D^2\varphi(X^M)(\eta^h,\eta^k)],\\
D^3U_t^M (h,k,l) =&~\ee[D\varphi(X^M)\psi^{h,k,l} + D^2\varphi(X^M)(\zeta^{h,k},\eta^l) + D^2\varphi(X^M)(\zeta^{h,l},\eta^k) \\
&\quad + D^2\varphi(X^M)(\zeta^{k,l},\eta^h) + D^3\varphi(X^M)(\eta^h,\eta^k,\eta^l)].
\end{align*}

The following finite-time estimates use only Assumptions~\ref{ap-f}--\ref{ap-G}; the parameters there will be frequently used in the rest of this section.
 
\begin{lm}\label{lm-DU-}
Suppose that Assumptions~\ref{ap-f}--\ref{ap-G} hold and let $\varrho\in(1/4,1/2)$ and $\chi\in[0,\gamma-1]$ satisfy $\chi+2\varrho>d/2$. For $\alpha,\vartheta,\vartheta_1,\vartheta_2,\varepsilon_1,\varepsilon_2 \in [0,1/2)$ with $\vartheta_1+\vartheta_2+\kappa_{d,\varrho}<1/2$ and $\varepsilon_1+\varepsilon_2 <\min(1/2-\kappa_{d,\varrho,\chi},\varrho-\widetilde\kappa_{d,\chi})$, and for any sufficiently small $\delta>0$, there exists $C$ such that for all $x,h,k,l \in V_M$, and $t\in(0,1]$,
\begin{align}
|DU_t^M h| \le&~C\|\varphi\|_{\CC_b^1}t^{-\alpha}\Psi_t^{(q)} \|h\|_{-2\alpha}, \label{Du-short}\\
|D^2U_t^M (h,k)| \le&~C\|\varphi\|_{\CC_b^2}t^{-\vartheta_1-\vartheta_2-\delta-\kappa_{d,\varrho}}\Psi_t^{(4q-1)} \|h\|_{-2\vartheta_1}\|k\|_{-2\vartheta_2}, \label{D2u-short}\\
|D^2U_t^M (h,k)| \le&~C\|\varphi\|_{\CC_b^2}t^{-\vartheta}\Psi_t^{(4q-1)} \|h\|_{-2\vartheta}\|k\|_\chi, \label{D2u-ms}\\
|D^3U_t^M (h,k,l)| \le&~C\|\varphi\|_{\CC_b^3}t^{-\varepsilon_1-\varepsilon_2-\delta-\kappa_{d,\varrho,\chi}}\Psi_t^{(8q-2)} \|h\|_{-2\varepsilon_1}\|k\|_{-2\varepsilon_2}\|l\|_\chi. \label{D3u-short}
\end{align}
\end{lm}

\begin{proof}  
The proof follows the argument of \cite[Lemma~3.3]{CLW26}.
Indeed, for every $r\ge2$, \eqref{f'} and \eqref{DG} give
\begin{align*}
{}_{-1}\langle[A+DF(y)]v,v\rangle_1+\frac{r-1}{2}\|DG(y)v\|_{\LL_2^0}^2\le-\|v\|_1^2+C_r\|v\|^2.
\end{align*}

We estimate the additional drift terms in the second- and third-order variational equations by Young inequality.
The resulting gradient terms are absorbed by $-\|v\|_1^2$.
The same argument as in the cited proof then gives inequalities of the form $z'(t)\le Cz(t)+H(t)$.
Since $t\in(0,1]$, Gronwall inequality gives $z(t)\le C(z(0)+\int_0^tH(s)\,\dd s)$. 
The remaining smoothing and convolution estimates in \cite[Lemma~3.3]{CLW26} apply without change and yield
\begin{align}
\|DX_t^M h\|_{L_\omega^{R/q}} \le&~Ct^{-\alpha}\Psi_t^{(q)} \|h\|_{-2\alpha}, \label{DX-est}\\
\|D^2X_t^M(h,k)\|_{L_\omega^{R/(4q-1)}} \le&~Ct^{-\vartheta_1-\vartheta_2-\delta-\kappa_{d,\varrho}}\Psi_t^{(4q-1)} \|h\|_{-2\vartheta_1}\|k\|_{-2\vartheta_2}, \label{D2X-est}\\
\|D^2X_t^M(h,k)\|_{L_\omega^{R/(4q-1)}} \le&~Ct^{-\vartheta}\Psi_t^{(4q-1)} \|h\|_{-2\vartheta}\|k\|_\chi, \label{D2X-mix}\\
\|D^3X_t^M (h,k,l)\|_{L_\omega^{R/(8q-2)}} \le&~Ct^{-\varepsilon_1-\varepsilon_2-\delta-\kappa_{d,\varrho,\chi}}\Psi_t^{(8q-2)} \|h\|_{-2\varepsilon_1}\|k\|_{-2\varepsilon_2}\|l\|_\chi. \label{D3X-mix}
\end{align}
Finally, combining \eqref{DX-est}--\eqref{D3X-mix} with the chain rule and H\"older inequality yields \eqref{Du-short}--\eqref{D3u-short}.
\end{proof}

\subsection{Approximate BEL formulas}

Next, to generalize the finite-time regularity estimates in Lemma \ref{lm-DU-} to an infinite time horizon, we derive two approximate BEL formulas for \eqref{spe} in the spirit of \cite[Eq.~(4.9)]{HM06}.
Our martingale argument is motivated by \cite[proof of Theorem~2.1]{EL94} and \cite[Theorem~4.1 and Corollary~5.1]{AT10}.

Fix $M\ge N_*$, $x\in V_M$, and a deterministic time $u\ge0$. Write $W=Q^{1/2}\widetilde W$, where $\widetilde W$ is a cylindrical Wiener process on $U$.
For $s\ge0$, set $Z_u(s):=Z(u+s)-Z(u)$ for $Z=W,\widetilde W$.
Let $X^{M,u}(s,z)$ solve \eqref{spe} with initial datum $z\in V_M$ and driving noise $W_u$.
By pathwise uniqueness,
\begin{align*}
X_u(s):=X^{M,u}(s,X^M(u,x))=X^M(u+s,x).
\end{align*}
All derivatives of the restarted processes are taken with respect to $z$ and evaluated at $z=X^M(u,x)$, with the directions held fixed even when they are $\FFF_u$-measurable.
We omit the subscript $u$ when $u=0$.

For fixed $M$ and $x\in V_M$, define the linearized drift operators
\begin{align*}
\LL_r y :=&~A_M y+\PP_MDF(X^M(r,x))y, \quad y\in V_M,\quad r\ge 0.
\end{align*}
Note that $\lambda_{N_*+1}>3 b $ with $b:=K_3 + 9 K_6^2/2$, so we can choose $\ell>0$, independently of $M$, such that
\begin{align*}
a_j:=\min\{\lambda_1+\ell,\lambda_{N_*+1}\}-j b>0, \quad j=1,2,3.
\end{align*}
The first variation $\eta_u^h$ and the controlled variation $\rho_u^h$ start from $\eta_u^h(0)=\rho_u^h(0)=h$ and satisfy
\begin{align}
\begin{split}
\dd\eta_u^h(s) =&~\LL_{u+s}\eta_u^h(s)\dd s +\PP_MDG(X_u(s))\eta_u^h(s)\dd W_u(s), \\ 
\dd\rho_u^h(s) =&~(\LL_{u+s}-\ell\PP_*)\rho_u^h(s)\dd s +\PP_MDG(X_u(s))\rho_u^h(s)\dd W_u(s). \label{rho-eq}
\end{split}
\end{align}
For fixed $M$, the coupled equations for the solution and the controlled variation have $\CC^2$ coefficients locally. Localization thus gives differentiability in probability with respect to the initial state.
Write $\zeta_u^{h,k}$ and $\rho_u^{h;k}$ for the derivatives of $\eta_u^h$ and $\rho_u^h$ in the direction $k$, respectively.
Both have zero initial value. For $B=F,G$, set
\begin{align*}
B_2(s):=\PP_MD^2B(X_u(s))(\eta_u^k(s),\rho_u^h(s)).
\end{align*}
Differentiating \eqref{rho-eq} gives, for $s>0$,
\begin{align*}
\dd\rho_u^{h;k}(s)=&~[(\LL_{u+s}-\ell\PP_*)\rho_u^{h;k}(s)+F_2(s)]\dd s\\
&~+[\PP_MDG(X_u(s))\rho_u^{h;k}(s)+G_2(s)]\dd W_u(s).
\end{align*}
Define the control and its derivative in the direction $k$ by
\begin{align}
\begin{split}
v_u^h(s):=&~\ell\KK(X_u(s))\PP_*\rho_u^h(s),\\
v_u^{h;k}(s):=&~\ell[D\KK(X_u(s))\eta_u^k(s)]\PP_*\rho_u^h(s) +\ell\KK(X_u(s))\PP_*\rho_u^{h;k}(s). \label{control-v}
\end{split}
\end{align}
Finally, define the corresponding stochastic integrals by
\begin{align*}
I_u^h(s):=\int_0^s\langle v_u^h(r), \dd\widetilde W_u(r)\rangle_U,\qquad I_u^{h;k}(s):=\int_0^s\langle v_u^{h;k}(r), \dd\widetilde W_u(r)\rangle_U.
\end{align*}

\begin{lm}
Suppose that Assumptions~\ref{ap-f}--\ref{ap-non} hold.
Fix $M\ge N_*$, $x\in V_M$, and a deterministic $u\ge0$.
For $2\le r\le r_0=10$ and any $\FFF_u$-measurable $h\in L_\omega^r(V_M)$, we have, for all $s\ge0$,
\begin{align}
\|\rho_u^h(s)\|_{L_\omega^r} \le e^{-a_1s}\|h\|_{L_\omega^r},\qquad \|\eta_u^h(s)\|_{L_\omega^r} \le e^{bs}\|h\|_{L_\omega^r}. \label{b2-random}
\end{align}
Let $m_1,m_2\in(2,r_0]$ satisfy $\frac1{\widehat r}:=\frac{q}{R}+\frac1{m_2},~\frac1{\bar r}:=\frac{2q-1}{R} +\frac1{m_1}+\frac1{m_2}<\frac12$. 
Then, for any $\FFF_u$-measurable $h\in L_\omega^{m_1}(V_M)$ and $k\in L_\omega^{m_2}(V_M)$, $\nu\in[0,1)$, $t>u$, $0<s\le\min\{2,t-u\}$, and $0\le v\le s$, we have
\begin{align}
\|\rho_u^k(s)\|_{L_\omega^{\widehat r}\dot H^\nu} +\|\eta_u^k(s)\|_{L_\omega^{\widehat r}\dot H^\nu} \le&~Cs^{-\nu/2}\Psi_t^{(q)}\|k\|_{L_\omega^{m_2}}, \label{b2-smo}\\
\|\rho_u^{h;k}(v)\|_{L_\omega^{\bar r}} +\|\zeta_u^{h,k}(v)\|_{L_\omega^{\bar r}} \le&~C\Psi_t^{(2q-1)}\|h\|_{L_\omega^{m_1}}\|k\|_{L_\omega^{m_2}}, \label{b2-flow-u}\\
\|I_u^h(v)\|_{L_\omega^{m_1}} \le&~C v^{1/2}\|h\|_{L_\omega^{m_1}}, \label{b2-Ih}\\
\|I_u^{h;k}(v)\|_{L_\omega^{\bar r}} \le&~C v^{1/2}\Psi_t^{(2q-1)} \|h\|_{L_\omega^{m_1}}\|k\|_{L_\omega^{m_2}}. \label{b2-I}
\end{align}
\end{lm}

\begin{proof}
From the spectral decomposition, we have 
\begin{align*}
\|v\|_1^2+\ell\|\PP_*v\|^2 \ge\min\{\lambda_1+\ell,\lambda_{N_*+1}\}\|v\|^2, \quad v\in V_M.
\end{align*}
Then, It\^o formula, \eqref{f'}, and \eqref{DG} give
\begin{align*}
\partial_s\ee\|\rho_u^h\|^r \le&~-r \ee \Big[\|\rho_u^h\|^{r-2} \Big(\|\rho_u^h\|_1^2+\ell\|\PP_*\rho_u^h\|^2 -  \Big[K_3+\frac{r-1}{2}K_6^2 \Big] \|\rho_u^h\|^2 \Big) \Big] \notag\\
\le&~-ra_1\ee\|\rho_u^h\|^r.
\end{align*}
Applying Gronwall inequality to the above estimate for $\rho_u^h$ and the analogous estimate for $\eta_u^h$, obtained by omitting the damping term, yields \eqref{b2-random}.

By semigroup smoothing, \eqref{F1}, \eqref{DG}, and \eqref{b2-random}, together with H\"older inequality with $1/\widehat r=q/R+1/m_2$ and the Minkowski and BDG inequalities, the mild equation for $\eta_u^k$ yields
\begin{align*}
\|\eta_u^k(s)\|_{L_\omega^{\widehat r}\dot H^\nu} \le&~C_\nu\Big(s^{-\nu/2} +s^{1-\nu/2}\Psi_t^{(q)} +s^{(1-\nu)/2}\Big)\|k\|_{L_\omega^{m_2}} \le C_\nu s^{-\nu/2}\Psi_t^{(q)} \|k\|_{L_\omega^{m_2}},
\end{align*}
where we used $\nu<1$ and $s\le\min\{2,t-u\}$. 
Since the additional drift $-\ell\PP_*$ is bounded uniformly in $M$, the same argument applies to $\rho_u^k$, which proves \eqref{b2-smo}.

Choose $\varrho\in(1/4,1/2)$ and $\mu\in[0,\min\{1,d/2\})$ such that $\mu+2\varrho>d/2$.
For $z\in V_M$, since $2\varrho<1$, Sobolev duality and Young inequality give
\begin{align*}
\langle A_Mz+F_2(s),z\rangle \le&~-\|z\|_1^2+\|F_2(s)\|_{-2\varrho}\|z\|_{2\varrho}\le-\frac12\|z\|_1^2+C\|F_2(s)\|_{-2\varrho}^2.
\end{align*}
Applying It\^o formula to $\|\rho_u^{h;k}\|^{\bar r}$ and taking expectations after localization, we use the preceding estimate, \eqref{f'}, \eqref{DG}, and H\"older inequality.
Gronwall inequality then gives, for $0<s\le\min\{2,t-u\}$, with the stopping time suppressed,
\begin{align*}
&\sup_{0\le v\le s}\|\rho_u^{h;k}(v)\|_{L_\omega^{\bar r}}^{\bar r} \le C\sup_{0\le v\le s}\|\rho_u^{h;k}(v)\|_{L_\omega^{\bar r}}^{\bar r-2} \int_0^s\big[\|F_2(r)\|_{L_\omega^{\bar r}\dot H^{-2\varrho}}^2 +\|G_2(r)\|_{L_\omega^{\bar r}\LL_2^0}^2\big]\dd r.
\end{align*}
Dividing by the supremum to the power $\bar r-2$ when it is positive and applying Fatou lemma as the stopping times tend to infinity, we obtain
\begin{align*}
\sup_{0\le v\le s}\|\rho_u^{h;k}(v)\|_{L_\omega^{\bar r}} \le&~C \Big(\int_0^s\big[\|F_2(r)\|_{L_\omega^{\bar r}\dot H^{-2\varrho}}^2+\|G_2(r)\|_{L_\omega^{\bar r}\LL_2^0}^2\big]\dd r \Big)^{1/2}.
\end{align*}
By \eqref{D2F-d}, \eqref{b2-random}, and \eqref{b2-smo} with $\nu=\mu$, H\"older inequality with $1/\bar r=(q-1)/R+1/\widehat r+1/m_1$ gives
\begin{align*}
\|F_2(r)\|_{L_\omega^{\bar r}\dot H^{-2\varrho}} \le&~C\Psi_t^{(q-1)} \|\eta_u^k (r)\|_{L_\omega^{\widehat r}\dot H^\mu}\|\rho_u^h(r)\|_{L_\omega^{m_1}}\\
\le&~Cr^{-\mu/2}\Psi_t^{(2q-1)}\|h\|_{L_\omega^{m_1}}\|k\|_{L_\omega^{m_2}}.
\end{align*}
Similarly, Assumption~\ref{ap-G} and \eqref{b2-random} yield $\|G_2(r)\|_{L_\omega^{\bar r}\LL_2^0} \le C\|h\|_{L_\omega^{m_1}}\|k\|_{L_\omega^{m_2}}$.
Substituting these bounds and using $\mu<1$ and $s\le2$, we obtain \eqref{b2-flow-u} for $\rho_u^{h;k}$.
Replacing $\rho_u^h$ by $\eta_u^h$ in the forcing terms and omitting the damping term gives the same bound for $\zeta_u^{h,k}$.

Finally, by \eqref{control-v}, Assumption~\ref{ap-non}, \eqref{b2-random}, \eqref{b2-flow-u}, and the BDG, Minkowski, and H\"older inequalities, we obtain \eqref{b2-Ih}--\eqref{b2-I}.
\end{proof}

\begin{prop}\label{prop-BEL-M}
Under Assumptions~\ref{ap-f}--\ref{ap-non}, for any $M\ge N_*$, $\Phi\in\CC_b^3(V_M)$, $t>0$, and $x,h,k\in V_M$, we have
\begin{align}  
DP_t^M\Phi(x)h =&~\ee[\Phi(X^M(t,x))I^h(t)]+\ee[D\Phi(X^M(t,x))\rho^h(t)], \label{BEL-M} \\ 
D^2P_{t}^M \Phi(x)(h,k) =&~\ee[\Phi(X^M)I^{h;k}]+\ee[D\Phi(X^M)\eta^k I^h]\notag\\
&~+\ee[D\Phi(X^M)\rho^{h;k}]+\ee[D^2\Phi(X^M)(\rho^h,\eta^k)]. \label{BEL-M2}
\end{align}
\end{prop}

\begin{proof}
Fix $M\ge N_*$, $t>0$, and $\Phi\in\CC_b^3(V_M)$.
By Appendix~\ref{app-B}, the map $(r,y)\mapsto P_r^M\Phi(y)$ solves \eqref{kol} with initial value $\Phi$, and the map $(r,y)\mapsto DP_r^M\Phi(y)$ belongs to $C^{1,2}((0,\infty)\times V_M;V_M^*)$.
Set
\begin{align}
Z_s:=&~DP_{t-s}^M\Phi(X^M(s,x))\rho^h(s)+P_{t-s}^M\Phi(X^M(s,x))I^h(s), \quad 0\le s\le t. \label{bel-mart}
\end{align}
For $s<t$, It\^o formula and \eqref{kol} give
\begin{align}
\dd[P_{t-s}^M\Phi(X^M(s,x))]=DP_{t-s}^M\Phi(X^M(s,x))\PP_MG(X^M(s,x))\dd W(s). \label{bel-u}
\end{align}
Differentiating \eqref{kol} in the direction $h$ and using the symmetry of $D^2P_t^M\Phi$, we obtain
\begin{align}
\partial_tDP_t^M\Phi(x)h =&D^2P_t^M\Phi(x)(h,A_Mx+\PP_MF(x))+ DP_t^M\Phi(x)[A_Mh+\PP_MDF(x)h]\notag\\
&+\frac12\sum_{j\ge1}D^3P_t^M\Phi(x) (h,B_j^M(x),B_j^M(x)) \notag \\
&+\sum_{j\ge1}D^2P_t^M\Phi(x) (B_j^M(x),DB_j^M(x)h).  \label{kol-D}
\end{align}
Then, for any $k\in V_M$, It\^o formula and \eqref{kol-D} give
\begin{align*}
&~\dd[DP_{t-s}^M\Phi(X^M(s,x))k]\\
=&~-DP_{t-s}^M\Phi(X^M(s,x))\LL_s k\dd s\\
&~-\sum_{j\ge1}D^2P_{t-s}^M\Phi(X^M(s,x)) (B_j^M(X^M(s,x)),DB_j^M(X^M(s,x))k)\dd s\\
&~+D^2P_{t-s}^M\Phi(X^M(s,x)) (k,\PP_MG(X^M(s,x))\dd W(s)).
\end{align*}
We now apply the It\^o product rule to $DP_{t-s}^M\Phi(X^M(s,x))\rho^h(s)$.
By \eqref{rho-eq}, the terms involving $\LL_s \rho^h$ cancel, and the cross-variation term cancels the drift term involving $DB_j^M$.
Consequently,
\begin{align}
&~\dd[DP_{t-s}^M\Phi(X^M(s,x))\rho^h(s)]\notag\\
=&~-\ell DP_{t-s}^M\Phi(X^M(s,x))\PP_*\rho^h(s)\dd s\notag\\
&~+D^2P_{t-s}^M\Phi(X^M(s,x))(\rho^h(s),\PP_MG(X^M(s,x))\dd W(s))\notag\\
&~+DP_{t-s}^M\Phi(X^M(s,x))\PP_MDG(X^M(s,x))[\rho^h(s)]\dd W(s). \label{bel-rho}
\end{align}
Since $W=Q^{1/2}\widetilde W$, the product rule and \eqref{bel-u} yield
\begin{align}
&~\dd[P_{t-s}^M\Phi(X^M(s,x))I^h(s)]\notag\\
=&~DP_{t-s}^M\Phi(X^M(s,x))\PP_MG(X^M(s,x))Q^{1/2}v^h(s)\dd s\notag\\
&~+I^h(s)DP_{t-s}^M\Phi(X^M(s,x))\PP_MG(X^M(s,x))\dd W(s)\notag\\
&~+P_{t-s}^M\Phi(X^M(s,x))\langle v^h(s),\dd\widetilde W(s)\rangle_U. \label{bel-product}
\end{align}
By Assumption~\ref{ap-non}, \eqref{control-v}, and the fact that $M\ge N_*$, we have
\begin{align*}
\PP_MG(X^M(s,x))Q^{1/2}v^h(s) =\ell\PP_*\rho^h(s).
\end{align*}
Hence, the drift terms in \eqref{bel-rho} and \eqref{bel-product} cancel.

For fixed $M$ and $t$, \eqref{xnm}, \eqref{b2-random}, \eqref{control-v}, the boundedness of $\KK$ in Assumption \ref{ap-non}, and BDG inequality give
\begin{align*}
\sup_{0\le s\le t}\ee[\|X^M(s,x)\|^4+\|\rho^h(s)\|^4+|I^h(s)|^4]<\infty.
\end{align*}
By Appendix~\ref{app-B}, $P_r^M\Phi$ and its first two spatial derivatives are uniformly bounded for $0\le r\le t$ and $y\in V_M$.
These bounds, in combination with \eqref{DG} and \eqref{G-growth}, imply that the stochastic integrals in \eqref{bel-rho} and \eqref{bel-product} are square integrable.
Thus $Z_s$ in \eqref{bel-mart} is an $L^2$-martingale on $[0,t)$ with $\sup_{0\le s<t}\ee|Z_s|^2<\infty$ and hence is uniformly integrable.
Letting $s\uparrow t$ in $\ee Z_s=Z_0$ and using continuity, we obtain \eqref{BEL-M}.

We next derive the second-order approximate BEL formula \eqref{BEL-M2}.
Set $s=t$, $m_1=m_2=r_0$, and $1/\bar r=(2q-1)/R+2/r_0<1/2$.
For $\varepsilon\ne0$, write $\Delta_\varepsilon Y:=(Y(\cdot,x+\varepsilon k)-Y(\cdot,x))/\varepsilon$.
Applying the same argument as in the proof of \eqref{mix-sync} to the $m_2$-th moment, we obtain $\sup_{0<|\varepsilon|\le1}\sup_{0\le r\le s}\|\Delta_\varepsilon X^M(r)\|_{L_\omega^{m_2}}\le C\|k\|$.
By \eqref{rho-eq}, $\Delta_\varepsilon\rho^h$ satisfies a linear equation with zero initial value and forcing terms $\PP_M\Delta_\varepsilon[DB(X^M)]\rho^h(\cdot,x)$ for $B=F, G$.
Since $D^2F$ has polynomial growth on $V_M$ and $D^2G$ is bounded, the mean-value formula, H\"older inequality, \eqref{xnm}, and \eqref{b2-random} give uniform $L_\omega^{\bar r}$ bounds for these terms.
The same energy argument as in the proof of \eqref{b2-flow-u}, together with \eqref{control-v} and Assumption~\ref{ap-non}, yields
\begin{align*}
\sup_{0<|\varepsilon|\le1}\sup_{0\le r\le s}(\|\Delta_\varepsilon\rho^h(r)\|_{L_\omega^{\bar r}}+\|\Delta_\varepsilon v^h(r)\|_{L_\omega^{\bar r}U})<\infty.
\end{align*}
Since $\bar r>2$ and both difference quotients converge in probability at each fixed time, the Vitali convergence theorem and dominated convergence give
\begin{align*}
\lim_{\varepsilon\to0}\ee\|\Delta_\varepsilon\rho^h(s)-\rho^{h;k}(s)\|^2 = \lim_{\varepsilon\to0}\ee\int_0^s\|\Delta_\varepsilon v^h(r)-v^{h;k}(r)\|_U^2\dd r=&~0.
\end{align*}
It\^o isometry then gives $D_xI^h(s,x)k=I^{h;k}(s,x)$ in $L_\omega^2$.
Similarly, since $m_2>2$, we have $\Delta_\varepsilon X^M(s)\to\eta^k(s,x)$ in $L_\omega^2H$.
For $\Phi\in\CC_b^3(V_M)$, these convergence results and Cauchy--Schwarz inequality justify differentiation under both expectations in \eqref{BEL-M}, yielding \eqref{BEL-M2}.
\end{proof}

\section{UIT Regularity of BKE}
\label{sec5}

In this section, we extend the finite-time estimates of the BKE \eqref{kol} in Lemma \ref{lm-DU-} to the infinite-time horizon, combining the approximate BEL formulas in Proposition \ref{prop-BEL-M} and the exponential ergodicity in Theorem \ref{tm-erg}.

\subsection{Long-time regularity of BKE}

In this part, we derive several bounds for the first, second, and third derivatives of the BKE solution on an infinite-time horizon away from the origin and then combine them with the finite-time estimates in Lemma \ref{lm-DU-}.

\begin{lm}\label{lm-DU}
Under Assumptions~\ref{ap-f}--\ref{ap-non}, for any $\alpha\in[0,1/2)$, there exist constants $C$ and $c_1$ such that for every $M\ge N_*$, $\varphi\in\CC_b^3(H)$, and $x,h\in V_M$,
\begin{align}
|DU^M(t,x)h| \le&~Ce^{-c_1t}\|\varphi\|_{\CC_b^1}\|h\|, \qquad t\ge0, \label{DU-H}\\
|DU^M(t,x)h| \le&~C\|\varphi\|_{\CC_b^1}(1+t^{-\alpha}) e^{-c_1t}\Psi_t^{(q)}(x)\|h\|_{-2\alpha}, \qquad t>0. \label{Du}
\end{align}
\end{lm}

\begin{proof}
By \eqref{control-v}, Assumption~\ref{ap-non}, and \eqref{b2-random} with $u=0$ and $r=2$, we have
\begin{align}
\ee\int_0^T\|v^h(s)\|_U^2\dd s\le C\|h\|^2\int_0^Te^{-2a_1s}\dd s\le C\|h\|^2,\qquad T>0. \label{v-energy}
\end{align}
For $t>0$ and $\Phi\in\CC_b^3(V_M)$, we apply the approximate BEL formula \eqref{BEL-M}.
The Cauchy--Schwarz inequality, the It\^o isometry, \eqref{v-energy}, and \eqref{b2-random} yield
\begin{align*}
|DP_t^M\Phi(x)h| \le&~\|\Phi(X^M(t,x))\|_{L_\omega^2}\|I^h(t)\|_{L_\omega^2} +\|D\Phi\|_0\|\rho^h(t)\|_{L_\omega^2}\\
\le&~(C\|\Phi\|_0+e^{-a_1t}\|D\Phi\|_0)\|h\|.
\end{align*}
Taking $\Phi=\varphi|_{V_M}$ and using $U^M(0,\cdot)=\varphi|_{V_M}$ for $t=0$, we obtain
\begin{align}
\sup_{x\in V_M}\sup_{\|h\|\le1}|DU^M(t,x)h|\le C\|\varphi\|_{\CC_b^1},\qquad t\ge0. \label{DU-local}
\end{align}
Notice that, for any $t\ge 1$, $U^M(t,x)=\ee U^M(t-1,X^M(1,x))$.
The exponential mixing estimate \eqref{expon-inv} yields, for some $c_0>0$,
\begin{align}
|U^M(t-1,y)-\mu^M(\varphi)| \le Ce^{-c_0(t-1)}\|\varphi\|_{\CC_b^1}(1+\|y\|^2), \qquad y\in V_M. \label{U-mixing}
\end{align}
Set $\Phi:=U^M(t-1,\cdot)-\mu^M(\varphi)\in\CC_b^3(V_M)$.
The semigroup property and \eqref{BEL-M} at time $1$ give, for $t\ge1$,
\begin{align*}
DU^M(t,x)h =\ee[\Phi(X^M(1,x))I^h(1)] +\ee[DU^M(t-1,X^M(1,x))\rho^h(1)].
\end{align*}
By the Cauchy--Schwarz inequality, the It\^o isometry, \eqref{v-energy}, \eqref{b2-random}, \eqref{U-mixing}, and \eqref{x-mom} with $r=4$, taking the supremum over $x\in V_M$ and $\|h\|\le1$ yields, for $t\ge1$,
\begin{align}
\sup_{x\in V_M}\sup_{\|h\|\le1}|DU_{t, x}^M h| \le&~Ce^{-c_0(t-1)}\|\varphi\|_{\CC_b^1} +e^{-a_1}\sup_{y\in V_M} \sup_{\|k\|\le1}|DU_{t-1, y}^M k|. \label{DU-rec}
\end{align}
Choose $0<c_1<\min\{c_0,a_1\}$ and write $t=n+r$, where $n=\lfloor t\rfloor$ and $r\in[0,1)$.
Iterating \eqref{DU-rec} and using \eqref{DU-local}, we obtain, for $t\ge1$,
\begin{align*}
\sup_{x\in V_M}\sup_{\|h\|\le1}|DU_{t, x}^M h| \le&~C\|\varphi\|_{\CC_b^1} \Big(\sum_{j=0}^{n-1}e^{-ja_1}e^{-c_0(t-j-1)}+e^{-na_1}\Big) \le Ce^{-c_1t}\|\varphi\|_{\CC_b^1}.
\end{align*}
Together with \eqref{DU-local} on $[0,1]$, this proves \eqref{DU-H}.

To prove \eqref{Du}, differentiate the semigroup identity at time $1/2$ to obtain, for $t\ge1$,
\begin{align*}
DU^M(t,x)h=\ee[DU^M(t-1/2,X^M(1/2,x))\eta^h(1/2,x)].
\end{align*}
By \eqref{DU-H}, H\"older inequality, \eqref{DX-est}, and $\Psi_{1/2}^{(q)}(x)\le\Psi_t^{(q)}(x)$,
\begin{align*}
|DU^M(t,x)h| \le&~Ce^{-c_1(t-1/2)}\|\varphi\|_{\CC_b^1}\|\eta^h(1/2,x)\|_{L_\omega^1} \le Ce^{-c_1t}\|\varphi\|_{\CC_b^1}\Psi_t^{(q)}(x)\|h\|_{-2\alpha}.
\end{align*}
Combining this estimate with \eqref{Du-short} on $(0,1]$ proves \eqref{Du}.
\end{proof}

\begin{lm}\label{lm-D2U}
Suppose that Assumptions~\ref{ap-f}--\ref{ap-non} hold and let $\varrho,\chi,\vartheta,\vartheta_1,\vartheta_2$, and $\delta$ be as in Lemma~\ref{lm-DU-}.
Then there exist constants $C,c_2>0$ such that for all $M\ge N_*$, $\varphi\in\CC_b^3(H)$, $x,h,k\in V_M$, and $t>0$,
\begin{align}
|D^2U_t^M (h,k)| \le&~C\|\varphi\|_{\CC_b^2}e^{-c_2t}\Psi_t^{(2q-1)} \|h\|\|k\|, \label{D2U-H}\\
|D^2U_t^M (h,k)| \le&~C\|\varphi\|_{\CC_b^2}(1+t^{-\vartheta_1-\vartheta_2-\delta-\kappa_{d,\varrho}})e^{-c_2t}\Psi_t^{(4q-1)} \|h\|_{-2\vartheta_1}\|k\|_{-2\vartheta_2}, \label{D2u}\\
|D^2U_t^M (h,k)| \le&~C\|\varphi\|_{\CC_b^2}(1+t^{-\vartheta})e^{-c_2t}\Psi_t^{(4q-1)} \|h\|_{-2\vartheta}\|k\|_\chi. \label{D2u-mix}
\end{align}
\end{lm}

\begin{proof}
We first establish a long-time bound for the second derivative of $P_{t-u}^M\varphi$ evaluated at $X^M(u,x)$ in random directions.
This bound will also be used in the proof of Lemma~\ref{lm-D3U}.
Choose $m_1,m_2\in(2,r_0]$ such that $\frac1{\widehat r}:=\frac{q}{R}+\frac1{m_2}$, $\frac1{\bar r}:=\frac{2q-1}{R}+\frac1{m_1}+\frac1{m_2}<\frac12$, so that $\widehat r>\bar r>2$.

Fix $t>0$, a deterministic $u\in[0,t]$, and $\FFF_u$-measurable directions $h_i\in L_\omega^{m_i}(V_M)$, $i=1,2$.
The increments $\widetilde W_u$ are independent of $\FFF_u$. Thus, conditionally on $\FFF_u$, we treat the initial state $X^M(u,x)$ and the directions $h_1,h_2$ as fixed.
For $\Phi\in\CC_b^3(V_M)$, applying the second-order chain rule conditionally on $\FFF_u$ and then taking expectations yields
\begin{align*}
\ee[D^2P_s^M\Phi(X^M(u,x))(h_1,h_2)] =&~\ee[D^2\Phi(X_u(s))(\eta_u^{h_1}(s),\eta_u^{h_2}(s))]\\
&~+\ee[D\Phi(X_u(s))\zeta_u^{h_1,h_2}(s)].
\end{align*}
By \eqref{b2-random}, \eqref{b2-flow-u}, and H\"older inequality, we obtain, for $0\le s\le\min\{2,t-u\}$,
\begin{align}
&|\ee[D^2P_s^M\Phi(X^M(u,x))(h_1,h_2)]|\le C\|\Phi\|_{\CC_b^2}\Psi_t^{(2q-1)}(x)\|h_1\|_{L_\omega^{m_1}}\|h_2\|_{L_\omega^{m_2}}. \label{b2-end}
\end{align}
For $u+1\le t$, we apply \eqref{BEL-M2} to $\Phi-\Phi(0)$ at $s=1$ conditionally on $\FFF_u$ and then take expectations.
Using $|\Phi(X_u(1))-\Phi(0)|\le\|D\Phi\|_0\|X_u(1)\|$, the Cauchy--Schwarz inequality, \eqref{x-mom}, \eqref{b2-random}, \eqref{b2-flow-u}, and \eqref{b2-Ih}--\eqref{b2-I}, we obtain
\begin{align}
&~\Big|\ee[D^2P_1^M\Phi(X^M(u,x))(h_1,h_2)] -\ee[D^2\Phi(X_u(1))(\rho_u^{h_1}(1),\eta_u^{h_2}(1))]\Big|\notag\\
\le&~\|D\Phi\|_0\Big(\|X_u(1)\|_{L_\omega^2}\|I_u^{h_1;h_2}(1)\|_{L_\omega^2}\notag\\
&\qquad\qquad +\|\eta_u^{h_2}(1)\|_{L_\omega^2}\|I_u^{h_1}(1)\|_{L_\omega^2} +\|\rho_u^{h_1;h_2}(1)\|_{L_\omega^1}\Big)\notag\\
\le&~C\|D\Phi\|_0\Psi_t^{(2q-1)}(x)\|h_1\|_{L_\omega^{m_1}}\|h_2\|_{L_\omega^{m_2}}. \label{b2-step}
\end{align}
Since $P_s^M\varphi\in\CC_b^3(V_M)$ for every $s\ge0$ by Appendix~\ref{app-B}, we can iterate \eqref{b2-step} over successive unit intervals.
Write $t-u=n+r$, with $n=\lfloor t-u\rfloor$ and $r\in[0,1)$, and set
\begin{align*}
J_j:=\ee[D^2P_{t-u-j}^M\varphi(X_u(j))(\rho_u^{h_1}(j),\eta_u^{h_2}(j))],\qquad j=0,\ldots,n.
\end{align*}
For $0\le j<n$, uniqueness of the restarted variational equations gives
\begin{align*}
\rho_{u+j}^{\rho_u^{h_1}(j)}(1)=\rho_u^{h_1}(j+1),\qquad \eta_{u+j}^{\eta_u^{h_2}(j)}(1)=\eta_u^{h_2}(j+1).
\end{align*}
Applying \eqref{b2-step} at time $u+j$ with the $\FFF_{u+j}$-measurable directions $\rho_u^{h_1}(j),\eta_u^{h_2}(j)$ and $\Phi=P_{t-u-j-1}^M\varphi$, and using the semigroup property, \eqref{DU-H}, \eqref{b2-random}, and $a_2=a_1-b$, we obtain
\begin{align*}
|J_j-J_{j+1}|\le Ce^{-c_1(t-u-j-1)}e^{-a_2j}\|\varphi\|_{\CC_b^1}\Psi_t^{(2q-1)}(x)\|h_1\|_{L_\omega^{m_1}}\|h_2\|_{L_\omega^{m_2}}.
\end{align*}
For the remaining interval of length $r$, \eqref{b2-end} and \eqref{b2-random} yield
\begin{align*}
|J_n|\le Ce^{-a_2n}\|\varphi\|_{\CC_b^2}\Psi_t^{(2q-1)}(x)\|h_1\|_{L_\omega^{m_1}}\|h_2\|_{L_\omega^{m_2}}.
\end{align*}
For any $0<c_2<\min\{c_1,a_2\}$, we have
$\sum_{j=0}^{n-1}e^{-c_1(t-u-j-1)}e^{-a_2j}+e^{-a_2n}
\le Ce^{-c_2(t-u)}.$
Combining the above three estimates with $J_0=\sum_{j=0}^{n-1}(J_j-J_{j+1})+J_n$, with the empty sum understood as zero, gives
\begin{align}
&|\ee[D^2P_{t-u}^M\varphi(X^M(u,x))(h_1,h_2)]| \le Ce^{-c_2(t-u)}\|\varphi\|_{\CC_b^2}\Psi_t^{(2q-1)}(x)\|h_1\|_{L_\omega^{m_1}}\|h_2\|_{L_\omega^{m_2}}. \label{b2-start}
\end{align}
Taking $u=0$, $h_1=h$, and $h_2=k$ in \eqref{b2-start} gives \eqref{D2U-H}.

It remains to derive the spatial smoothing estimates.
For $t\ge1$, the semigroup property and the chain rule give
\begin{align*}
D^2U^M(t,x)(h,k) =&~\ee[D^2U^M(t-\tfrac12,X^M(\tfrac12,x))(\eta^h(\tfrac12,x),\eta^k(\tfrac12,x))]\\
&~+\ee[DU^M(t-\tfrac12,X^M(\tfrac12,x))\zeta^{h,k}(\tfrac12,x)].
\end{align*}
Applying \eqref{b2-start} with $u=1/2$ and $m_1=m_2=r_0$ to the first term and \eqref{DU-H} to the second yields
\begin{align*}
|D^2U_t^M(h,k)| \le&~Ce^{-c_2t}\|\varphi\|_{\CC_b^2} [\Psi_t^{(2q-1)} \|\eta^h(\tfrac12, x)\|_{L_\omega^{r_0}}\|\eta^k(\tfrac12, x)\|_{L_\omega^{r_0}} +\|\zeta^{h,k}(\tfrac12, x)\|_{L_\omega^1} ].
\end{align*}
Then, \eqref{DX-est} and \eqref{D2X-est} at time $1/2$ imply \eqref{D2u} for $t\ge1$.
Similarly, \eqref{DX-est}, \eqref{b2-random}, \eqref{D2X-mix}, and the embedding $\dot H^\chi\hookrightarrow H$ yield \eqref{D2u-mix} for $t\ge1$.
Combining these bounds with \eqref{D2u-short} and \eqref{D2u-ms} on $(0,1]$ completes the proof. 
\end{proof}

\begin{lm}\label{lm-D3U}
Suppose that Assumptions~\ref{ap-f}--\ref{ap-non} hold and let $\varrho,\chi,\varepsilon_1,\varepsilon_2$, and $\delta$ be as in Lemma~\ref{lm-DU-}.
Then there exist constants $C,c_3>0$ such that for all $M\ge N_*$, $\varphi\in\CC_b^3(H)$, $x,h,k,l\in V_M$, and $t>0$,
\begin{align}
|D^3U_t^M (h,k,l)| \le&~C\|\varphi\|_{\CC_b^3}(1+t^{-\varepsilon_1-\varepsilon_2-\delta-\kappa_{d,\varrho,\chi}})e^{-c_3t}\Psi_t^{(8q-2)} \|h\|_{-2\varepsilon_1}\|k\|_{-2\varepsilon_2}\|l\|_\chi. \label{D3u}
\end{align}
\end{lm}

\begin{proof}
In view of \eqref{D3u-short}, it suffices to consider $t\ge1$ and $h,k,l\in V_M$ satisfying $\|h\|_{-2\varepsilon_1}=\|k\|_{-2\varepsilon_2}=\|l\|_\chi=1$.
We use the notation from the proof of Lemma~\ref{lm-D2U} with $m_1=m_2=r_0$ and set $\frac1{r_F}:=\frac{4q-2}{R}+\frac3{r_0}<\frac12$.

As in the proof of Lemma~\ref{lm-D2U}, we establish exponential decay by iterating an approximate BEL formula.
To estimate the third-order terms, we first apply the smoothing estimates for the first variations at time $1/2$.
Set $n=\lceil t-1/2\rceil$ and $u_j=\min\{1/2+j,t\}$ for $j=0,\ldots,n$.
At each time $u=u_j$, we restart the variational equations with the directions
\begin{align*}
h_1:=\rho_{1/2}^{\eta^h(1/2,x)}(u-1/2),\qquad h_2:=\eta^k(u,x),\qquad l_u:=\eta^l(u,x),
\end{align*}
and define
\begin{align*}
J_j:=\ee[D^3P_{t-u}^M\varphi(X^M(u,x))(h_1,h_2,l_u)].
\end{align*}
We aim to estimate $J_0$ by controlling the successive differences $J_j-J_{j+1}$.
By \eqref{DX-est} at time $1/2$, \eqref{b2-random}, and $\dot H^\chi\hookrightarrow H$,
\begin{align}
\|h_1\|_{L_\omega^{r_0}}\le&~Ce^{-a_1u}\Psi_t^{(q)}(x),\quad\|h_2\|_{L_\omega^{r_0}}+\|l_u\|_{L_\omega^{r_0}}\le Ce^{bu}\Psi_t^{(q)}(x). \label{b3-dir}
\end{align}
Fix $0\le j<n$ and set $u=u_j$ and $s=u_{j+1}-u_j\in(0,1]$.
Choose $\nu\in[0,\min\{1,d/2\})$ such that $\nu+2\varrho>d/2,~ 3\nu+\min\{2\varrho,d/2\}>d$.
To avoid time singularities in the two uncontrolled directions, we restart their variational equations at $v=u-1/4$.
By uniqueness, for $0<r\le s$,
\begin{align*}
\eta_u^{h_2}(r)=&~\eta_v^{\eta^k(v,x)}(r+1/4),\qquad \eta_u^{l_u}(r)=\eta_v^{\eta^l(v,x)}(r+1/4).
\end{align*}
Since $v\ge1/4$ and $1/4\le r+1/4\le5/4$, we apply \eqref{b2-smo} at time $u$ for the controlled variation and at time $v$ for the other two variations.
Together with \eqref{DX-est} at time $1/4$, \eqref{b2-random}, and \eqref{b3-dir}, this gives
\begin{align}
\begin{split}
&\|\rho_u^{h_1}(r)\|_{L_\omega^{\widehat r}\dot H^\nu} \le~Cr^{-\nu/2}e^{-a_1u}\Psi_t^{(2q)},\\
& \|\eta_u^{h_2}(r)\|_{L_\omega^{\widehat r}\dot H^\nu} +\|\eta_u^{l_u}(r)\|_{L_\omega^{\widehat r}\dot H^\nu} \le~Ce^{bu}\Psi_t^{(2q)}. \label{b3-smo}
\end{split}
\end{align}
Moreover, \eqref{b2-flow-u} and \eqref{b3-dir} yield
\begin{align}
\begin{split}
\|\rho_u^{h_1;h_2}(r)\|_{L_\omega^{\bar r}}+\|\rho_u^{h_1;l_u}(r)\|_{L_\omega^{\bar r}} \le&~Ce^{-a_2u}\Psi_t^{(4q-1)},\quad \\
\|\zeta_u^{h_2,l_u}(r)\|_{L_\omega^{\bar r}}\le&~Ce^{2bu}\Psi_t^{(4q-1)}. \label{b3-second}
\end{split}
\end{align}
We now estimate the third-order controlled variation $\rho_u^{h_1;h_2,l_u}$, defined as the derivative of $\rho_u^{h_1;h_2}$ with respect to the initial state at time $u$ in the direction $l_u$, with $h_1,h_2,l_u$ held fixed.
Differentiating the controlled variational equation twice gives
\begin{align*}
\dd\rho_u^{h_1;h_2,l_u} =&~[\LL_{u+r}\rho_u^{h_1;h_2,l_u}-\ell\PP_*\rho_u^{h_1;h_2,l_u}+\PP_MR_F]\dd r\\
&~+[\PP_MDG(X_u)\rho_u^{h_1;h_2,l_u}+\PP_MR_G]\dd W_u(r),
\end{align*}
with $\rho_u^{h_1;h_2,l_u}(0)=0$, where, for $B=F,G$,
\begin{align*}
R_B:=&~D^3B(X_u)(\eta_u^{h_2},\eta_u^{l_u},\rho_u^{h_1})+D^2B(X_u)(\zeta_u^{h_2,l_u},\rho_u^{h_1})\\
&~+D^2B(X_u)(\rho_u^{h_1;l_u},\eta_u^{h_2})+D^2B(X_u)(\rho_u^{h_1;h_2},\eta_u^{l_u}).
\end{align*}
We omit the time argument $r$ whenever no confusion arises.
By \eqref{D3F-d} with exponents $(\nu,\nu,\nu)$, \eqref{b3-smo}, and H\"older inequality with $1/r_F=(q-2)/R+3/\widehat r$,
\begin{align*}
&~\|\PP_MD^3F(X_u)(\eta_u^{h_2},\eta_u^{l_u},\rho_u^{h_1})\|_{L_\omega^{r_F}\dot H^{-2\varrho}}\\
\le&~C(1+\|X_u\|_{L_\omega^RL_\xi^\infty})^{q-2}\|\eta_u^{h_2}\|_{L_\omega^{\widehat r}\dot H^\nu}\|\eta_u^{l_u}\|_{L_\omega^{\widehat r}\dot H^\nu}\|\rho_u^{h_1}\|_{L_\omega^{\widehat r}\dot H^\nu}\\
\le&~Cr^{-\nu/2}e^{-a_3u}\Psi_t^{(7q-2)}(x).
\end{align*}
The three terms involving $D^2F$ satisfy the same bound by \eqref{D2F-d} with exponents $(0,\nu)$, \eqref{b3-smo}, \eqref{b3-second}, and $1/r_F=(q-1)/R+1/\bar r+1/\widehat r$.
Together with Assumption~\ref{ap-G}, this yields
\begin{align*}
\|\PP_MR_F(r)\|_{L_\omega^{r_F}\dot H^{-2\varrho}}+\|\PP_MR_G(r)\|_{L_\omega^{r_F}\LL_2^0} \le Cr^{-\nu/2}e^{-a_3u}\Psi_t^{(7q-2)}(x).
\end{align*}
Since $\nu<1$, the energy argument leading to \eqref{b2-flow-u}, with exponent $r_F$, gives
\begin{align}
\sup_{0\le v\le s}\|\rho_u^{h_1;h_2,l_u}(v)\|_{L_\omega^{r_F}} \le&~Ce^{-a_3u}\Psi_t^{(7q-2)}(x). \label{b3-local}
\end{align}
Differentiating the restarted control in directions $h_2$ and $l_u$ gives
\begin{align*}
v_u^{h_1;h_2,l_u} =&~\ell[D^2\KK(X_u)(\eta_u^{h_2},\eta_u^{l_u})+D\KK(X_u)\zeta_u^{h_2,l_u}]\PP_*\rho_u^{h_1} +\ell[D\KK(X_u)\eta_u^{h_2}]\PP_*\rho_u^{h_1;l_u} \\
&~+\ell[D\KK(X_u)\eta_u^{l_u}]\PP_*\rho_u^{h_1;h_2} +\ell\KK(X_u)\PP_*\rho_u^{h_1;h_2,l_u}.
\end{align*}
Set
\begin{align*}
I_u^{h_1;h_2,l_u}(s):=\int_0^s\langle v_u^{h_1;h_2,l_u}(r),\dd\widetilde W_u(r)\rangle_U.
\end{align*}
By Assumption~\ref{ap-non}, \eqref{b2-random}, \eqref{b3-dir}, \eqref{b3-second}, and \eqref{b3-local}, the BDG, Minkowski, and H\"older inequalities yield
\begin{align}
\|I_u^{h_1;h_2,l_u}(s)\|_{L_\omega^{r_F}} \le&~Ce^{-a_3u}\Psi_t^{(7q-2)}(x). \label{b3-I}
\end{align}
For fixed $M$ and deterministic initial data and directions, we repeat the difference quotient argument used to derive \eqref{BEL-M2}.
By localization, the difference quotients of $\rho^{h;k}$ and $v^{h;k}$ in the third direction converge in probability at each fixed time to their corresponding derivatives.
Since $D^3F$ has polynomial growth on $V_M$ and $D^3G$ and $D^2\KK$ are bounded, the same energy argument gives uniform $L_\omega^{r_F}$ bounds for these quotients.
As $r_F>2$, Vitali convergence theorem and dominated convergence give convergence in $L^2$ at each fixed time and in $L^2(\Omega\times(0,s))$.
Together with It\^o isometry and the lower-order moment estimates, this justifies differentiation under the expectations in \eqref{BEL-M2}.

We now estimate $J_j-J_{j+1}$.
Set $\Phi:=P_{t-u_{j+1}}^M\varphi$, so that $P_{t-u_j}^M\varphi=P_s^M\Phi$ by the semigroup property.
By uniqueness of the variational equations, $\rho_u^{h_1}(s)$, $\eta_u^{h_2}(s)$, and $\eta_u^{l_u}(s)$ are precisely the three directions in $J_{j+1}$.
Conditioning on $\FFF_u$, we apply the differentiated identity to $\Phi-\Phi(0)$ and then take expectations to obtain
\begin{align}
J_j-J_{j+1} =&\ee[(\Phi(X_u)-\Phi(0))I_u^{h_1;h_2,l_u}] +\ee[D\Phi(X_u)(\eta_u^{l_u}I_u^{h_1;h_2}+\eta_u^{h_2} I_u^{h_1;l_u})]\notag\\
&+\ee[D\Phi(X_u)(\zeta_u^{h_2,l_u}I_u^{h_1}+\rho_u^{h_1;h_2,l_u})]\notag\\
&+\ee[D^2\Phi(X_u)(\eta_u^{h_2} I_u^{h_1}+\rho_u^{h_1;h_2},\eta_u^{l_u})]\notag\\
&+\ee[D^2\Phi(X_u)(\rho_u^{h_1;l_u},\eta_u^{h_2})]+\ee[D^2\Phi(X_u)(\zeta_u^{h_2,l_u},\rho_u^{h_1})], \label{b3-BEL}
\end{align}
where all processes on the right-hand side are evaluated at $s$.
Since $u_{j+1}\ge1/2$, the mean-value theorem, \eqref{x-mom}, and \eqref{DU-H} give
\begin{align*}
\|\Phi(X_u(s))-\Phi(0)\|_{L_\omega^2}+\|D\Phi\|_0 \le Ce^{-c_1(t-u_{j+1})}\|\varphi\|_{\CC_b^1}.
\end{align*}
We estimate the first three terms in \eqref{b3-BEL} using H\"older inequality, \eqref{b2-Ih}--\eqref{b2-I}, \eqref{b3-I}, and the preceding moment bounds.
For the terms involving $D^2\Phi$, we apply \eqref{b2-start} at time $u_{j+1}$ with $(m_1,m_2)=(\bar r,r_0)$, since $\frac{2q-1}{R}+\frac1{\bar r}+\frac1{r_0}=\frac1{r_F}<\frac12$.
In particular, since $\bar r<r_0/2$, H\"older inequality, \eqref{b2-random}, \eqref{b2-Ih}, \eqref{b3-dir}, and \eqref{b3-second} yield
\begin{align*}
\|\eta_u^{h_2}(s)I_u^{h_1}(s)+\rho_u^{h_1;h_2}(s)\|_{L_\omega^{\bar r}} \le&~\|\eta_u^{h_2}(s)\|_{L_\omega^{r_0}}\|I_u^{h_1}(s)\|_{L_\omega^{r_0}}+\|\rho_u^{h_1;h_2}(s)\|_{L_\omega^{\bar r}}\\
\le&~Ce^{-a_2u}\Psi_t^{(4q-1)}.
\end{align*}
Combining these estimates with \eqref{b3-BEL} and using $a_3=a_2-b$ and $c_2<c_1$, we obtain
\begin{align}
|J_j-J_{j+1}|\le Ce^{-c_2(t-u_{j+1})}e^{-a_3u_j}\|\varphi\|_{\CC_b^2}\Psi_t^{(7q-2)}(x). \label{b3-inc}
\end{align}
Since $u_n=t$, \eqref{b3-dir} and H\"older inequality give
\begin{align*}
|J_n|\le Ce^{-a_3t}\|\varphi\|_{\CC_b^3}\Psi_t^{(3q)}(x).
\end{align*}
Fix $0<c_3<\min\{c_2,a_3\}$.
Summing \eqref{b3-inc} and using $u_{j+1}-u_j\le1$, we obtain
\begin{align}
|J_0|\le&~\sum_{j=0}^{n-1}|J_j-J_{j+1}|+|J_n| \le Ce^{-c_3t}\|\varphi\|_{\CC_b^3}\Psi_t^{(7q-2)}(x). \label{b3-start}
\end{align}
Finally, we apply the third-order chain rule to $U^M(t,x)=\ee[U^M(t-\tfrac12,X^M(\tfrac12,x))]$.
The term involving $D^3U^M$ is exactly $J_0$.
We estimate the three terms involving $D^2U^M$ by \eqref{b2-start} with $u=1/2$ and $m_1=m_2=r_0$, and the remaining term by \eqref{DU-H}.
Since $R/(4q-1)\ge r_0$, combining \eqref{b3-start} with \eqref{DX-est}--\eqref{D3X-mix} at time $1/2$ yields
\begin{align*}
|D^3U^M(t,x)(h,k,l)| \le&~|J_0|+Ce^{-c_3t}\|\varphi\|_{\CC_b^3}\Psi_t^{(8q-2)} \le Ce^{-c_3t}\|\varphi\|_{\CC_b^3}\Psi_t^{(8q-2)}.
\end{align*}
Combining this estimate with \eqref{D3u-short} completes the proof.
\end{proof}

\subsection{Improved long-time regularity of BKE}

To improve the spatial weak convergence rate, we derive stronger regularity estimates in negative Sobolev directions by applying It\^o formula to the first derivative of the BKE solution.
Motivated by \eqref{psi-est}, we set 
\begin{align*}
\mathcal V_r(x):=1+\|x\|_\gamma^r+\|x\|_1^{r(q+1)}, \quad r>0.
\end{align*}

\begin{tm}\label{tm-BKE+}
Suppose that Assumptions~\ref{ap-f}--\ref{ap-non} hold and let $\varrho$ and $\chi$ be as in Lemma~\ref{lm-DU-}.
For every $\alpha,\vartheta\in[0,1)$, there exist constants $C,c>0$, independent of $M$, such that for all $M\ge N_*$, $\varphi\in\CC_b^3(H)$, $x,h,k\in V_M$, and $t>0$,
\begin{align}
|DU_t^M h|\le&~C\|\varphi\|_{\CC_b^3}\mathcal V_{2q} (1+t^{-\alpha})e^{-ct}\|h\|_{-2\alpha}, \label{DU+}\\
|D^2U_t^M (h,k)|\le&~C\|\varphi\|_{\CC_b^3}\mathcal V_{8q-1} (1+t^{-\vartheta})e^{-ct}\|h\|_{-2\vartheta}\|k\|_\chi. \label{D2U+}
\end{align}
Moreover, if $1\le N\le M$ and $\PP_Nh=0$, then, with $s=(t\wedge1)/2$, we have
\begin{align}
|DU_t^M h| \le&~Ce^{-ct}\|\varphi\|_{\CC_b^3}\mathcal V_{2q} (e^{-\lambda_{N+1}s}+\lambda_{N+1}^{-1})\|h\|, \label{DU-high}\\
|D^2U_t^M (h,k)| \le&~Ce^{-ct}\|\varphi\|_{\CC_b^3}\mathcal V_{8q-1} (e^{-\lambda_{N+1}s}+s^{-1/2}\lambda_{N+1}^{-1})\|h\|\|k\|_\chi. \label{D2U-high}
\end{align} 
\end{tm}

\begin{proof}
Fix $t>0$ and set $s=(t\wedge1)/2$.
For $0\le r\le s$, we apply It\^o formula to $DU^M(t-r,X^M(r,x))e^{rA_M}h$.
Since $\dd(e^{rA_M}h)=A_Me^{rA_M}h\dd r$, we obtain
\begin{align*}
&~\dd[DU^M(t-r,X^M(r,x))e^{rA_M}h]\\
=&~-\partial_tDU^M(t-r,X^M(r,x))e^{rA_M}h\dd r +DU^M(t-r,X^M(r,x))A_Me^{rA_M}h\dd r\\
&~+D^2U^M(t-r,X^M(r,x)) (e^{rA_M}h,A_MX^M(r,x)+\PP_MF(X^M(r,x)))\dd r\\
&~+\frac12\sum_{j\ge1}D^3U^M(t-r,X^M(r,x)) (e^{rA_M}h,B_j^M(X^M(r,x)),B_j^M(X^M(r,x)))\dd r\\
&~+D^2U^M(t-r,X^M(r,x)) (e^{rA_M}h,\PP_MG(X^M(r,x))\dd W(r)).
\end{align*}
Applying \eqref{kol-D} with $\Phi=\varphi|_{V_M}$ at $(t-r,X^M(r,x))$ in the direction $e^{rA_M}h$,
we obtain, after cancellation,
\begin{align*}
&~\dd[DU^M(t-r,X^M(r,x))e^{rA_M}h]\\
=&~-DU^M(t-r,X^M(r,x))\PP_MDF(X^M(r,x)) e^{rA_M}h\dd r\\
&~-\sum_{j\ge1}D^2U^M(t-r,X^M(r,x)) (B_j^M(X^M(r,x)),DB_j^M(X^M(r,x))e^{rA_M}h)\dd r\\
&~+D^2U^M(t-r,X^M(r,x)) (e^{rA_M}h,\PP_MG(X^M(r,x))\dd W(r)).
\end{align*}
For fixed $M$, the stochastic integral is square integrable by Appendix~\ref{app-B}, \eqref{G-growth}, and \eqref{xnm}.
Integrating over $[0,s]$ and taking expectations yields
\begin{align}
DU^M(t,x)h =&~\ee[DU^M(t-s,X^M(s,x))e^{sA_M}h]\notag\\
&~+\int_0^s\ee[DU^M(t-r,X^M(r,x))\PP_MDF(X^M(r,x))e^{rA_M}h]\dd r\notag\\
&~+\int_0^s\ee\sum_{j\ge1}D^2U^M(t-r,X^M(r,x))\notag\\*
&\qquad(B_j^M(X^M(r,x)),DB_j^M(X^M(r,x))e^{rA_M}h)\dd r\notag\\
=:&~\Gamma_1+\Gamma_2+\Gamma_3. \label{DU-id}
\end{align}
By \eqref{DU-H}, \eqref{F1}, \eqref{gamma}, and \eqref{xnm}, we have
\begin{align*}
|\Gamma_1|+|\Gamma_2| \le&~Ce^{-ct}\|\varphi\|_{\CC_b^1}[\|e^{sA_M}h\|+\mathcal V_q(x)\int_0^s\|e^{rA_M}h\|\dd r].
\end{align*}
For $\Gamma_3$, Cauchy--Schwarz inequality, \eqref{D2U-H}, \eqref{DG}, \eqref{G-growth}, \eqref{psi-est}, and \eqref{xnm} yield
\begin{align*}
|\Gamma_3| \le&~Ce^{-ct}\|\varphi\|_{\CC_b^2}\int_0^s\ee[\Psi_{t-r}^{(2q-1)}(X^M(r,x))(1+\|X^M(r,x)\|)]\|e^{rA_M}h\|\dd r\\
\le&~Ce^{-ct}\|\varphi\|_{\CC_b^2}\mathcal V_{2q}(x)\int_0^s\|e^{rA_M}h\|\dd r.
\end{align*}
Combining the above estimates, we conclude that
\begin{align*}
|DU^M(t,x)h| \le&~Ce^{-ct}\|\varphi\|_{\CC_b^2}\mathcal V_{2q}(x)[\|e^{sA_M}h\|+\int_0^s\|e^{rA_M}h\|\dd r].
\end{align*}
Appendix~\ref{app-C} justifies differentiation under the expectations and time integrals in \eqref{DU-id}.
Using $D_xX^M(r,x)k=\eta^k(r,x)$, we obtain
\begin{align}
&~D^2U^M(t,x)(h,k)\notag\\
=&~\ee[D^2U^M(t-s,X^M(s,x))(e^{sA_M}h,\eta^k(s,x))]\notag\\
&~+\int_0^s\ee[D^2U^M(t-r,X^M(r,x))(\eta^k(r,x),\PP_MDF(X^M(r,x))e^{rA_M}h)]\dd r\notag\\
&~+\int_0^s\ee[DU^M(t-r,X^M(r,x))\PP_MD^2F(X^M(r,x))(\eta^k(r,x),e^{rA_M}h)]\dd r\notag\\
&~+\int_0^s\ee\sum_{j\ge1}D^3U^M(t-r,X^M(r,x))\notag\\*
&\qquad(\eta^k(r,x),B_j^M(X^M(r,x)),DB_j^M(X^M(r,x))e^{rA_M}h)\dd r\notag\\
&~+\int_0^s\ee\sum_{j\ge1}D^2U^M(t-r,X^M(r,x))\notag\\*
&\qquad(DB_j^M(X^M(r,x))\eta^k(r,x),DB_j^M(X^M(r,x))e^{rA_M}h)\dd r\notag\\
&~+\int_0^s\ee\sum_{j\ge1}D^2U^M(t-r,X^M(r,x))\notag\\*
&\qquad(B_j^M(X^M(r,x)),D^2B_j^M(X^M(r,x))(\eta^k(r,x),e^{rA_M}h))\dd r\notag\\
=:&~\Gamma_{11}+\Gamma_{21}+\Gamma_{22}+\Gamma_{31}+\Gamma_{32}+\Gamma_{33}. \label{D2U-id}
\end{align}
By H\"older inequality, \eqref{D2U-H}, \eqref{F1}, \eqref{gamma}, \eqref{eta-mom}, \eqref{psi-est}, and \eqref{xnm}, we obtain
\begin{align*}
|\Gamma_{11}|+|\Gamma_{21}| \le&~Ce^{-ct}\|\varphi\|_{\CC_b^2}\mathcal V_{2q-1}(x)\|k\| [\|e^{sA_M}h\|+\mathcal V_q(x)\int_0^s\|e^{rA_M}h\|\dd r].
\end{align*}
For $\Gamma_{22}$, using $\|e^{rA_M}k\|_\chi\le\|k\|_\chi$, $\chi<1$, and $\dot H^\chi\hookrightarrow H$, we deduce from the argument of \eqref{b2-smo}, \eqref{eta-mom}, \eqref{gamma}, and \eqref{xnm} that, for $0\le r\le1$,
\begin{align}
\|\eta^k(r,x)\|_{L_\omega^2\dot H^\chi} \le&~\|k\|_\chi+C[r^{1-\chi/2}\mathcal V_q(x)+r^{(1-\chi)/2}]\|k\|\notag\\
\le&~C\mathcal V_q(x)\|k\|_\chi. \label{eta-chi}
\end{align}
By \eqref{D2F-d} with $(\mu_1,\mu_2)=(0,0)$ for $d=1$ and $(\chi,0)$ for $d=2,3$, we have
\begin{align*}
&~\|\PP_MD^2F(X^M(r,x))(\eta^k(r,x),e^{rA_M}h)\|_{-2\varrho}\\
\le&~C(1+\|X^M(r,x)\|_{L_\xi^\infty}^{q-1})\|\eta^k(r,x)\|_\chi\|e^{rA_M}h\|.
\end{align*}
Since $t-r\ge s$ and $\varrho<1/2$, applying \eqref{Du} with $\alpha=\varrho$ and using H\"older inequality, \eqref{eta-chi}, \eqref{gamma}, \eqref{psi-est}, and \eqref{xnm}, we obtain
\begin{align*}
|\Gamma_{22}| \le&~Ce^{-ct}\|\varphi\|_{\CC_b^1}s^{-1/2}\int_0^s\ee[\Psi_{t-r}^{(q)}(X^M(r,x))(1+\|X^M(r,x)\|_{L_\xi^\infty}^{q-1})\\
&\qquad\times\|\eta^k(r,x)\|_\chi]\|e^{rA_M}h\|\dd r\\
\le&~Ce^{-ct}\|\varphi\|_{\CC_b^1}s^{-1/2}\mathcal V_{3q-1}(x)\|k\|_\chi\int_0^s\|e^{rA_M}h\|\dd r.
\end{align*}
For $\Gamma_{31}$, by symmetry, we apply \eqref{D3u} with $\varepsilon_1=\varepsilon_2=0$ and $\kappa_{d,\varrho,\chi}+\delta<1/2$, estimating $B_j^M(X^M(r,x))$ in $\dot H^\chi$.
Then Cauchy--Schwarz and H\"older inequalities, \eqref{DG}, \eqref{G-gamma}, \eqref{eta-mom}, \eqref{psi-est}, and \eqref{xnm} yield
\begin{align*}
|\Gamma_{31}| \le&~Ce^{-ct}\|\varphi\|_{\CC_b^3}s^{-1/2}\int_0^s\ee[\Psi_{t-r}^{(8q-2)}(X^M(r,x))\|\eta^k(r,x)\|\\
&\qquad\times\|G(X^M(r,x))\|_{\LL_2^\chi}]\|e^{rA_M}h\|\dd r\\
\le&~Ce^{-ct}\|\varphi\|_{\CC_b^3}s^{-1/2}\mathcal V_{8q-1}(x)\|k\|\int_0^s\|e^{rA_M}h\|\dd r.
\end{align*}
Similarly, by \eqref{D2U-H}, Assumption~\ref{ap-G}, \eqref{G-growth}, \eqref{eta-mom}, \eqref{psi-est}, and \eqref{xnm}, we obtain
\begin{align*}
|\Gamma_{32}|+|\Gamma_{33}| \le&~Ce^{-ct}\|\varphi\|_{\CC_b^2}\int_0^s\ee[\Psi_{t-r}^{(2q-1)}(X^M(r,x))(1+\|X^M(r,x)\|)\\
&\qquad\times\|\eta^k(r,x)\|]\|e^{rA_M}h\|\dd r\\
\le&~Ce^{-ct}\|\varphi\|_{\CC_b^2}\mathcal V_{2q}(x)\|k\|\int_0^s\|e^{rA_M}h\|\dd r.
\end{align*}
Combining the above estimates in \eqref{D2U-id} and using $\dot H^\chi\hookrightarrow H$, we conclude that
\begin{align*}
|D^2U^M(t,x)(h,k)| \le&~Ce^{-ct}\|\varphi\|_{\CC_b^3}\mathcal V_{8q-1}(x)\|k\|_\chi\\
&\quad\times \Big[\|e^{sA_M}h\|+s^{-1/2}\int_0^s\|e^{rA_M}h\|\dd r \Big].
\end{align*}
For $\beta\in[0,1)$ and $r>0$, the spectral representation of $A_M$ gives $\|e^{rA_M}h\|\le C_\beta r^{-\beta}\|h\|_{-2\beta}$ uniformly in $M$.
Hence
\begin{align*}
\|e^{sA_M}h\|+s^{-1/2}\int_0^s\|e^{rA_M}h\|\dd r \le&~C(1+t^{-\beta})\|h\|_{-2\beta}.
\end{align*}
Taking $\beta=\alpha$ and $\beta=\vartheta$, respectively, yields \eqref{DU+} and \eqref{D2U+}.

Finally, if $\PP_Nh=0$, the spectral representation of $A_M$ gives, for every $r\ge0$,
\begin{align*}
\|e^{rA_M}h\|^2 =&~\sum_{j=N+1}^M e^{-2\lambda_jr}|\langle h,e_j\rangle|^2 \le e^{-2\lambda_{N+1}r}\|h\|^2.
\end{align*}
Consequently,
\begin{align*}
\|e^{sA_M}h\| \le&~e^{-\lambda_{N+1}s}\|h\|,\quad \int_0^s\|e^{rA_M}h\|\dd r \le\frac{1-e^{-\lambda_{N+1}s}}{\lambda_{N+1}}\|h\| \le\lambda_{N+1}^{-1}\|h\|.
\end{align*}
In particular, integration in time yields the factor $\lambda_{N+1}^{-1}$ without any loss in the exponent.
Substituting these bounds into the preceding estimates for $DU^M$ and $D^2U^M$ proves \eqref{DU-high} and \eqref{D2U-high}, respectively.
\end{proof}

\begin{rk}\label{rk-D3U}

For sufficiently smooth coefficients and test functions, $D^3U^M$ may admit a smoothing estimate analogous to \eqref{D2U+}, with one direction measured in $\dot H^{-2\alpha}$ for any $\alpha\in[0,1)$.
However, differentiating \eqref{D2U-id} once more with respect to $x$ would introduce $D^4U^M$ through $\Gamma_{31}$, requiring bounds uniform in $M$.
We do not pursue this extension since \eqref{D3u} suffices for our weak error analysis.
\end{rk}

\section{Proof of UIT Weak Error Estimate}
\label{sec6}

In this section, we prove the UIT weak error estimate in Theorem~\ref{tm-weak}.
Fix $m\ge2$, $N\in\nn_+$, $M\ge\max\{N,N_*\}$, and $\varphi\in\CC_b^3(H)$.
Choose $\varrho\in(1/4,1/2)$ and $\chi$ such that $\chi+2\varrho>d/2$, with $\chi=0$ for $d=1$ and $\chi\in(0,\gamma-1)$ for $d=2,3$.
We also fix $0<\delta<\min\{1/2-\kappa_{d,\varrho,\chi},\varrho-\widetilde\kappa_{d,\chi}\}$.

For $\alpha\in[0,1)$, $t>0$, and $r>0$, set
\begin{align}
\phi_\alpha(t):=(1+t^{-\alpha})e^{-ct},\qquad \mathcal W_r(x):=1+\|x\|_\gamma^r. \label{phi-a}
\end{align}
Let $Y$ denote $X_i^N$, $\hat X^N(t)$, $X^M(t_1,X_0^N)$, or any convex combination thereof.
By \eqref{psi-est}, \eqref{xnm}, Lemma~\ref{lm-xnm}, and Lemma~\ref{lm-xhat}, for any $p\ge2$, $r>0$, and sufficiently small $\tau$, we have
\begin{align}
\begin{split}
\|Y\|_{L_\omega^p\dot H^1} \le&~C(1+\|X_0\|_1), \\
\sup_{u>0}\|\Psi_u^{(r)}(Y)\|_{L_\omega^p} \le&~C\|\mathcal V_r(Y)\|_{L_\omega^p} \le C\mathcal W_{r(q+1)}(X_0). \label{phi}
\end{split}
\end{align}

We first estimate the initial projection and first-step errors.

\begin{lm}\label{lm-u}
Suppose that the assumptions of Theorem~\ref{tm-weak} hold.
There exist constants $C>0$ and $\tau_{\max}\in(0,1)$ such that, for all $\tau\in(0,\tau_{\max}]$ and $m\ge2$,
\begin{align}
\begin{split}
&~|U_{t_m}^M(X_0^M)-\ee U_{t_m-t_1}^M(X_1^N)|\\
\le&~C\mathcal W_{(2q+1)(q+1)}(X_0) [(1+t_m^{-(1-\gamma/2)})\tau+(1+t_m^{-1})\lambda_{N+1}^{-1-\gamma/2}]. \label{u-est}
\end{split}
\end{align}
\end{lm}

\begin{proof}
By the triangle inequality,
\begin{align*}
&~|U_{t_m}^M(X_0^M)-\ee U_{t_m-t_1}^M(X_1^N)|\\
\le&~|U_{t_m}^M(X_0^M)-U_{t_m}^M(X_0^N)| +|\ee[U_{t_m}^M(X_0^N)-U_{t_m-t_1}^M(X_1^N)]|.
\end{align*}
Since $\PP_N(X_0^M-X_0^N)=0$, the mean-value theorem and \eqref{DU-high} yield
\begin{align*}
&~|U_{t_m}^M(X_0^M)-U_{t_m}^M(X_0^N)|\\
\le&~C(e^{-\lambda_{N+1}(t_m\wedge1)/2}+\lambda_{N+1}^{-1})\mathcal W_{2q(q+1)}(X_0)\|(\mathrm{Id}-\PP_N)X_0^M\|\\
\le&~C\mathcal W_{2q(q+1)+1}(X_0)(1+t_m^{-1})\lambda_{N+1}^{-1-\gamma/2},
\end{align*}
where we used the spectral projection bound $\|(\PP_M-\PP_N)v\|\le\lambda_{N+1}^{-\gamma/2}\|v\|_\gamma$ for $v\in\dot H^\gamma$ and the inequality $e^{-\lambda_{N+1}(t_m\wedge1)/2}\le C(1+t_m^{-1})\lambda_{N+1}^{-1}$.

For the second term, we apply the Markov property and the mean-value theorem along $Z_\theta:=\theta X^M(t_1, X_0^N)+(1-\theta)X_1^N$, $\theta\in[0,1]$.
Using $\PP_N(\mathrm{Id}-\PP_N)=0$ and $t_m-t_1\ge t_m/2$, we obtain from \eqref{DU-high}, \eqref{Du} with $\alpha=1-\gamma/2$, H\"older inequality, and \eqref{phi} that
\begin{align*}
&~|\ee[U_{t_m}^M(X_0^N)-U_{t_m-t_1}^M(X_1^N)]|\\
\le&~\int_0^1\ee|DU_{t_m-t_1}^M(Z_\theta)({\rm Id}-\PP_N)X^M(t_1,X_0^N)|\dd\theta\\
&~+\int_0^1\ee|DU_{t_m-t_1}^M(Z_\theta)(\PP_NX^M(t_1,X_0^N)-X_1^N)|\dd\theta\\
\le&~C(e^{-\lambda_{N+1}(t_m\wedge1)/4}+\lambda_{N+1}^{-1})\mathcal W_{2q(q+1)}(X_0) \|({\rm Id}-\PP_N)X^M(t_1,X_0^N)\|_{L_\omega^2H}\\
&~+C\phi_{1-\gamma/2}(t_m-t_1)\mathcal W_{q(q+1)}(X_0)\|\PP_NX^M(t_1,X_0^N)-X_1^N\|_{L_\omega^2\dot H^{\gamma-2}}.
\end{align*}
We estimate the first term using the same projection bound and \eqref{xnm}.
For the second term, we compare \eqref{spe} and \eqref{gtem} over the first time step using the same Wiener process.
By $\|A_Nv\|_{\gamma-2}=\|v\|_\gamma$, It\^o isometry, \eqref{f-tau}, \eqref{f-grow}, \eqref{embedding}, \eqref{DG}, \eqref{xnm}, and Lemma~\ref{lm-xnm}, we obtain
\begin{align*}
&~\ee\|\PP_NX^M(t_1,X_0^N)-X_1^N\|_{\gamma-2}^2\\
\le&~C\tau^2\mathcal W_{q+1}^2(X_0)+C\int_0^{t_1}\ee\|X^M(r,X_0^N)-X_0^N\|^2\dd r.
\end{align*}
For the last integral, the condition \eqref{G-growth} and the above estimates yield
\begin{align*}
\|X^M(r,X_0^N)-X_0^N\|_{L_\omega^2H} \le Cr^{1/2}\mathcal W_{q+1}(X_0),\qquad 0\le r\le t_1.
\end{align*}
Combining the above estimates yields \eqref{u-est}.
\end{proof}

We next consider the remaining time steps.
For $1\le i\le m-1$, It\^o formula, \eqref{kol}, and \eqref{xhat} give
\begin{align}
&~\ee [U_{t_m-t_{i+1}}^M(\hat X^N(t_{i+1}))-U_{t_m-t_{i}}^M(\hat X^N(t_{i}))] \notag\\
=&~\ee \int_{t_i}^{t_{i+1}} [-\partial_t U_{t_m-t}^M(\hat X^N)\notag\\
&\qquad + DU_{t_m-t}^M(\hat X^N)(A_N S_{N,\tau} X_i^N+S_{N,\tau}\PP_NF_\tau(X_i^N)) \notag\\
& \quad + \frac12 \sum_{k \in \nn_+} D^2U_{t_m-t}^M(\hat X^N)(S_{N,\tau}B_k^N(X_i^N), S_{N,\tau}B_k^N(X_i^N))] \dd t =: \sum_{j=1}^3 I_j^i, \label{weak-local}
\end{align}
where
\begin{align*}
I_1^i :=&~\ee \int_{t_i}^{t_{i+1}}DU_{t_m-t}^M(\hat X^N) (A_N  S_{N,\tau} X_i^N-A  \hat X^N)\dd t, \\
I_2^i :=&~\ee \int_{t_i}^{t_{i+1}}DU_{t_m-t}^M(\hat X^N)( S_{N,\tau}\PP_NF_\tau(X_i^N)-\PP_MF(\hat X^N))\dd t, \\
I_3^i :=&~\frac12 \sum_{k \in \nn_+} \ee \int_{t_i}^{t_{i+1}} [D^2U_{t_m-t}^M(\hat X^N) (S_{N,\tau}B_k^N(X_i^N), S_{N,\tau}B_k^N(X_i^N))\\
& \qquad  \qquad - D^2U_{t_m-t}^M(\hat X^N) (B_k^M(\hat X^N), B_k^M(\hat X^N))] \dd t.
\end{align*}
We estimate $I_1^i$, $I_2^i$, and $I_3^i$ successively.
To this end, we recall the discrete convolution estimates from \cite[Appendix~C]{CLW26}.
For $c>0$, $\eta\in[0,1)$, and $\varepsilon>0$,
\begin{align}
\begin{split}
\int_0^{t_m}(t_m-[s]_\tau)^{-1+\varepsilon}e^{-c(t_m-[s]_\tau)}\dd s \le&~\tau\sum_{\ell=1}^\infty(\ell\tau)^{-1+\varepsilon}e^{-c\ell\tau}\le C,\\
\sum_{i=1}^{m-1}\int_{t_i}^{t_{i+1}}\phi_\eta(t_m-t)(1+t_i^{-1+\varepsilon}e^{-ct_i})\dd t \le&~C(1+t_m^{-\max\{\eta-\varepsilon,0\}}). \label{ele-int}
\end{split}
\end{align}

Throughout the following three lemmas, for $t\in[t_i,t_{i+1}]$ and $\theta\in[0,1]$, we write
\begin{align*}
\Delta_i:=\hat X^N(t)-X_i^N,\qquad Z_\theta^i:=X_i^N+\theta\Delta_i.
\end{align*}

\begin{lm}\label{lm-I1}
Suppose that the assumptions of Theorem~\ref{tm-weak} hold.
There exist constants $C>0$ and $\tau_{\max}\in(0,1)$ such that, for any $\tau\in(0,\tau_{\max}]$ and $m\ge2$,
\begin{align}
\sum_{i=1}^{m-1}|I_1^i| \le C(1+t_m^{-(1-\gamma/2)})\mathcal W_{(4q+1)(q+1)}(X_0)\tau. \label{I1-est}
\end{align}
\end{lm}

\begin{proof}
Let $1 \le i \le m-1$.
The definition \eqref{xhat} of $\hat X^N$ leads to 
\begin{align*}
	I_1^i =&~\int_{t_i}^{t_{i+1}}\ee [DU_{t_m-t}^M(\hat X^N)(A_N [S_{N,\tau} - {\rm Id} ] X_i^N)] \dd t \\
	&~- \int_{t_i}^{t_{i+1}}\ee [DU_{t_m-t}^M(\hat X^N) ([t-t_i] A_N ^2S_{N,\tau} X_i^N)] \dd t \\
	&~- \int_{t_i}^{t_{i+1}}\ee [DU_{t_m-t}^M(\hat X^N) ([t-t_i] A_N  S_{N,\tau} \PP_N F_\tau(X_i^N))] \dd t \\
	&~- \int_{t_i}^{t_{i+1}}\ee [DU_{t_m-t}^M(\hat X^N) (A_N S_{N,\tau} \PP_N G(X_i^N) [W(t)-W(t_i)])] \dd t =: \sum_{j=1}^4 I_{1j}^i.
\end{align*}
\emph{Estimate of $I_{11}^i$.}
Using the identity $S_{N,\tau} - {\rm Id}  = \tau A_N S_{N,\tau}$ and \eqref{full-sum}, we can decompose the first term $I_{11}^i$ into three terms:
\begin{align*}
    I_{11}^i =&\tau \int_{t_i}^{t_{i+1}} \ee [DU_{t_m-t}^M(\hat X^N) ((-A_N)^2 S_{N,\tau}^{i+1} X^N_0)] \dd t  \\
    &+ \tau^2 \int_{t_i}^{t_{i+1}} \ee [DU_{t_m-t}^M(\hat X^N) ((-A_N)^2 \sum_{j=0}^{i-1} S_{N,\tau}^{i+1-j} \PP_NF_\tau(X^N_j) )] \dd t  \\
    &+ \tau \int_{t_i}^{t_{i+1}} \ee [DU_{t_m-t}^M(\hat X^N)  ((-A_N)^2 \sum_{j=0}^{i-1} S_{N,\tau}^{i+1-j} \PP_NG(X^N_j)\delta_j W)] \dd t =: \sum_{j=1}^3 I_{11j}^i.
\end{align*} 
Choose $0<2\sigma<\min\{\gamma-1,1/2\}$.
By \eqref{DU+} with $\alpha=1-\sigma/2$, H\"older inequality, \eqref{phi}, and a distribution of fractional powers of $-A_N$, we obtain
\begin{align*}
 |I_{111}^i|+|I_{112}^i| \le&~C\tau\mathcal W_{2q(q+1)}(X_0)\int_{t_i}^{t_{i+1}}\phi_{1-\sigma/2}(t_m-t)\\
&\quad\times[\|(-A_N)^{1+\frac{\sigma-\gamma}{2}}S_{N,\tau}^{i+1}\|_{\LL(V_N)}\|X_0^N\|_\gamma\\
&\qquad + \tau\sum_{j=0}^{i-1}\|(-A_N)^{1-\frac{\sigma}{2}}S_{N,\tau}^{i+1-j}\|_{\LL(V_N)}\|F_\tau(X_j^N)\|_{L_\omega^2\dot H^{2\sigma}}]\dd t.
\end{align*}
We apply \cite[(B.2)]{CLW26} with $\beta=1+(\sigma-\gamma)/2$ and $\beta=1-\sigma/2$ to the two terms, respectively.
Using \eqref{F0}, \eqref{gamma}, Lemma~\ref{lm-xnm}, and \eqref{ele-int}, we obtain
\begin{align*}
|I_{111}^i|+|I_{112}^i| \le&~C\tau\mathcal W_{(3q+1)(q+1)}(X_0)\int_{t_i}^{t_{i+1}}\phi_{1-\sigma/2}(t_m-t)\\
&\quad\times[t_{i+1}^{-1+\frac{\gamma-\sigma}{2}}e^{-ct_{i+1}}+\tau\sum_{j=0}^{i-1}t_{i+1-j}^{-1+\frac{\sigma}{2}}e^{-ct_{i+1-j}}]\dd t\\
\le&~C\tau\mathcal W_{(3q+1)(q+1)}(X_0)\int_{t_i}^{t_{i+1}}\phi_{1-\sigma/2}(t_m-t)(1+t_i^{-1+\frac{\gamma-\sigma}{2}}e^{-ct_i})\dd t.
\end{align*}
Next, we estimate $I_{113}^i$ using It\^o isometry.
Since
\begin{align*}
\sum_{j=0}^{i-1}S_{N,\tau}^{i+1-j}\PP_NG(X_j^N)\delta_jW =\int_0^{t_i}S_{N,\tau}^{i+1-\ell(s)}\PP_NG(X_{\ell(s)}^N)\dd W(s),
\end{align*}
by \eqref{DU+} with $\alpha=1-\sigma/2$, H\"older inequality, \eqref{phi}, and It\^o isometry, we obtain
\begin{align*}
|I_{113}^i| \le&~C\tau\mathcal W_{2q(q+1)}(X_0)\int_{t_i}^{t_{i+1}}\phi_{1-\sigma/2}(t_m-t)\\
&\quad\times \Big(\int_0^{t_i}\ee\|(-A_N)^{1+\frac{\sigma}{2}}S_{N,\tau}^{i+1-\ell(s)}\PP_NG(X_{\ell(s)}^N)\|_{\LL_2^0}^2\dd s \Big)^{1/2}\dd t\\
\le&~C\tau\mathcal W_{2q(q+1)}(X_0)\int_{t_i}^{t_{i+1}}\phi_{1-\sigma/2}(t_m-t)\\
&\quad\times \Big(\int_0^{t_i}\|(-A_N)^{1+\frac{\sigma-\gamma}{2}}S_{N,\tau}^{i+1-\ell(s)}\|_{\LL(V_N)}^2 \|G(X_{\ell(s)}^N)\|_{L_\omega^2\LL_2^\gamma}^2\dd s \Big)^{1/2}\dd t.
\end{align*}
Using the same discrete smoothing estimate with $\beta=1+(\sigma-\gamma)/2$, together with \eqref{G-gamma}, Lemma~\ref{lm-xnm}, and \eqref{ele-int}, we obtain
\begin{align*}
|I_{113}^i| \le&~C\tau\mathcal W_{(2q+1)(q+1)}(X_0)\int_{t_i}^{t_{i+1}}\phi_{1-\sigma/2}(t_m-t)\\
&\quad\times \Big(\int_0^{t_i}(t_{i+1}-[s]_\tau)^{-2+\gamma-\sigma}e^{-c(t_{i+1}-[s]_\tau)}\dd s \Big)^{1/2}\dd t\\
\le&~C\tau\mathcal W_{(2q+1)(q+1)}(X_0)\int_{t_i}^{t_{i+1}}\phi_{1-\sigma/2}(t_m-t)\dd t,
\end{align*}
where the last inequality follows from $\gamma-\sigma>1$.
Combining the above estimates with \eqref{ele-int} for $\eta=1-\sigma/2$ and $\varepsilon=(\gamma-\sigma)/2$, we obtain
\begin{align}
\sum_{i=1}^{m-1}|I_{11}^i| \le C(1+t_m^{-(1-\gamma/2)})\mathcal W_{(3q+1)(q+1)}(X_0)\tau. \label{i11}
\end{align}
\emph{Estimate of $I_{12}^i$, $I_{13}^i$, and $I_{14}^i$.}
The term $I_{12}^i$ has the same structure as $I_{11}^i$, with $\tau$ replaced by $-(t-t_i)$.
Since $t-t_i\le\tau$, repeating the preceding argument gives
\begin{align}
\sum_{i=1}^{m-1}|I_{12}^i| \le C(1+t_m^{-(1-\gamma/2)})\mathcal W_{(3q+1)(q+1)}(X_0)\tau. \label{i12}
\end{align}
For $I_{13}^i$, by \eqref{DU+} with $\alpha=1/2$, the contractivity of $S_{N,\tau}$, and H\"older inequality, we have
\begin{align*}
|I_{13}^i| \le&~C\tau\int_{t_i}^{t_{i+1}}\phi_{1/2}(t_m-t) \ee[\mathcal V_{2q}(\hat X^N)\|F_\tau(X_i^N)\|_1]\dd t\\
\le&~C\tau\int_{t_i}^{t_{i+1}}\phi_{1/2}(t_m-t) \|\mathcal V_{2q}(\hat X^N)\|_{L_\omega^2} \|F_\tau(X_i^N)\|_{L_\omega^2\dot H^1}\dd t.
\end{align*}
Then \eqref{F0}, \eqref{gamma}, Lemma~\ref{lm-xnm}, \eqref{phi}, and \eqref{phi-a} yield
\begin{align}
\sum_{i=1}^{m-1}|I_{13}^i| \le C\mathcal W_{(3q+1)(q+1)}(X_0)\tau. \label{i13}
\end{align}
Using the martingale property and the mean value theorem, we rewrite $I_{14}^i$ as
\begin{align*}
I_{14}^i =&~-\ee\int_{t_i}^{t_{i+1}}\int_0^1D^2U_{t_m-t}^M(Z_\theta^i)\\
&\qquad (A_NS_{N,\tau}\PP_NG(X_i^N)[W(t)-W(t_i)],\hat X^N-X_i^N)\dd\theta\dd t.
\end{align*}
By \eqref{D2u-mix} with $\vartheta=1-\gamma/2$ and H\"older inequality, we have
\begin{align*}
|I_{14}^i| \le&~C\int_{t_i}^{t_{i+1}}\int_0^1\phi_{1-\gamma/2}(t_m-t) \ee[\Psi_{t_m-t}^{(4q-1)}(Z_\theta^i)\|\hat X^N-X_i^N\|_\chi\\
&\qquad\times\|(-A_N)^{\gamma/2}S_{N,\tau}\PP_NG(X_i^N)[W(t)-W(t_i)]\|]\dd\theta\dd t\\
\le&~C\int_{t_i}^{t_{i+1}}\phi_{1-\gamma/2}(t_m-t) \int_0^1\|\Psi_{t_m-t}^{(4q-1)}(Z_\theta^i)\|_{L_\omega^2} \|\hat X^N-X_i^N\|_{L_\omega^4\dot H^\chi}\\
&\qquad\times\|(-A_N)^{\gamma/2}S_{N,\tau}\PP_NG(X_i^N)[W(t)-W(t_i)]\|_{L_\omega^4H} \dd\theta\dd t.
\end{align*}
The BDG inequality, the contractivity of $S_{N,\tau}$, and \eqref{G-gamma} yield
\begin{align*}
&\|(-A_N)^{\gamma/2}S_{N,\tau}\PP_NG(X_i^N)[W(t)-W(t_i)]\|_{L_\omega^4H} \le C(t-t_i)^{1/2}(1+\|X_i^N\|_{L_\omega^4\dot H^\gamma}).
\end{align*}
Using \eqref{phi} with $Y=Z_\theta^i$ and $r=4q-1$, Lemma~\ref{lm-xhat}, and \eqref{phi-a}, we obtain
\begin{align}
\sum_{i=1}^{m-1}|I_{14}^i| \le&~C\tau\mathcal W_{(4q+1)(q+1)}(X_0) \int_0^\infty\phi_{1-\gamma/2}(s)\dd s \le C\mathcal W_{(4q+1)(q+1)}(X_0)\tau. \label{i14}
\end{align}
Combining \eqref{i11}--\eqref{i14} completes the proof.
\end{proof}

\begin{lm} \label{lm-I2}
Suppose that the assumptions of Theorem~\ref{tm-weak} hold. 
There exist constants $C>0$ and $\tau_{\max}\in(0,1)$ such that for any $\tau\in(0,\tau_{\max}]$,
\begin{align}
\sup_{m\ge2}\sum_{i=1}^{m-1}|I_2^i| \le C\mathcal W_{(3q+1)(q+1)}(X_0)(\lambda_{N+1}^{-1-\gamma/2}+\tau). \label{I2-est}
\end{align}

\end{lm}

\begin{proof}
We first decompose
\begin{align*}
I_2^i =&~\ee\int_{t_i}^{t_{i+1}}DU_{t_m-t}^M(\hat X^N)((S_{N,\tau}-\mathrm{Id})\PP_NF_\tau(X_i^N))\dd t\\
&~+\ee\int_{t_i}^{t_{i+1}}DU_{t_m-t}^M(\hat X^N)(\PP_N[F_\tau(X_i^N)-F(X_i^N)])\dd t\\
&~+\ee\int_{t_i}^{t_{i+1}}DU_{t_m-t}^M(\hat X^N)(\PP_N[F(X_i^N)-F(\hat X^N)])\dd t\\
&~+\ee\int_{t_i}^{t_{i+1}}DU_{t_m-t}^M(\hat X^N)((\PP_N-\PP_M)F(\hat X^N))\dd t =:\sum_{j=1}^4I_{2j}^i.
\end{align*}

\emph{Estimate of $I_{21}^i$, $I_{22}^i$, and $I_{24}^i$.}
For $I_{21}^i$, using $S_{N,\tau}-\mathrm{Id}=\tau A_NS_{N,\tau}$, \eqref{DU+} with $\alpha=1/2$, H\"older inequality, \eqref{F0}, \eqref{gamma}, Lemma~\ref{lm-xnm}, \eqref{phi}, and \eqref{phi-a}, we obtain
\begin{align}
\sum_{i=1}^{m-1}|I_{21}^i| \le&~C\tau\sum_{i=1}^{m-1}\int_{t_i}^{t_{i+1}}\phi_{1/2}(t_m-t) \ee[\mathcal V_{2q}(\hat X^N)\|F_\tau(X_i^N)\|_1]\dd t \notag \\
\le&~C\tau\mathcal W_{(3q+1)(q+1)}(X_0). \label{i21}
\end{align}
For $I_{22}^i$, by \eqref{DU-H}, \eqref{f-ftau}, \eqref{gamma}, and Lemma~\ref{lm-xnm}, we derive
\begin{align}
\sum_{i=1}^{m-1}|I_{22}^i| \le&~C\tau\sum_{i=1}^{m-1}\int_{t_i}^{t_{i+1}}e^{-c(t_m-t)} \ee[1+\|X_i^N\|_{L_\xi^{6q+2}}^{3q+1}]\dd t \le C\tau\mathcal W_{(3q+1)(q+1)}(X_0). \label{i22}
\end{align}
For $I_{24}^i$, since $(\PP_N-\PP_M)F(\hat X^N)$ is orthogonal to $V_N$, we apply \eqref{DU-high}.
By the spectral projection bound, \eqref{F-Hs}, \eqref{phi}, and H\"older inequality, we obtain
\begin{align}
\sum_{i=1}^{m-1}|I_{24}^i| \le&~C\lambda_{N+1}^{-\gamma/2}\mathcal W_{(3q+1)(q+1)}(X_0) \int_0^\infty e^{-ct}(e^{-\lambda_{N+1}(t\wedge1)/2}+\lambda_{N+1}^{-1})\dd t\notag\\
\le&~C\mathcal W_{(3q+1)(q+1)}(X_0)\lambda_{N+1}^{-1-\gamma/2}, \label{i24}
\end{align}
where the last inequality follows by splitting the integral at $t=1$.

\emph{Estimate of $I_{23}^i$.}
We first derive a weighted energy estimate for the GTEM.
Taking $r=1$ in \eqref{h1-rec} gives
\begin{align*}
2\tau\ee\|X_i^N\|_2^2 \le\ee\|X_{i-1}^N\|_1^2-\ee\|X_i^N\|_1^2+C\tau(1+\ee\|X_{i-1}^N\|_1^2).
\end{align*}
Since $e^{-c(t_m-t_i)}$ is increasing in $i$, summation by parts yields
\begin{align*}
&~\sum_{i=1}^{m-1}e^{-c(t_m-t_i)}(\ee\|X_{i-1}^N\|_1^2-\ee\|X_i^N\|_1^2)\\
\le&~e^{-c(t_m-t_1)}\ee\|X_0^N\|_1^2+\sum_{i=1}^{m-2}(e^{-c(t_m-t_{i+1})}-e^{-c(t_m-t_i)})\ee\|X_i^N\|_1^2\\
\le&~e^{-c\tau}\sup_{j\in\nn}\ee\|X_j^N\|_1^2.
\end{align*}
Combining the above estimates with $\tau\sum_{i=1}^{m-1}e^{-c(t_m-t_i)}\le1/c$ and \eqref{xnm-r}, we obtain
\begin{align}
\tau\sum_{i=1}^{m-1}e^{-c(t_m-t_i)}\ee\|X_i^N\|_2^2 \le C(1+\sup_{j\in\nn}\ee\|X_j^N\|_1^2) \le C(1+\|X_0\|_1^2). \label{weighted-energy}
\end{align}
By Taylor formula for $F$ and the mean value theorem for $DU_{t_m-t}^M$, we obtain
\begin{align*}
I_{23}^i =&~-\ee\int_{t_i}^{t_{i+1}}DU_{t_m-t}^M(X_i^N)(\PP_NDF(X_i^N)\Delta_i)\dd t\\
&~-\ee\int_{t_i}^{t_{i+1}}\int_0^1D^2U_{t_m-t}^M(Z_\theta^i)(\Delta_i,\PP_NDF(X_i^N)\Delta_i)\dd\theta\dd t\\
&~-\ee\int_{t_i}^{t_{i+1}}\int_0^1(1-\theta)DU_{t_m-t}^M(\hat X^N) (\PP_ND^2F(Z_\theta^i)(\Delta_i,\Delta_i))\dd\theta\dd t\\
=:&~I_{231}^i+I_{232}^i+I_{233}^i.
\end{align*}
For $I_{231}^i$, since $DU_{t_m-t}^M(X_i^N)$ and $\PP_NDF(X_i^N)$ are $\FFF_{t_i}$-measurable, we may replace $\Delta_i$ by its conditional expectation, which by \eqref{xhat} satisfies
\begin{align*}
\ee[\Delta_i\mid\FFF_{t_i}] =(t-t_i)[A_NS_{N,\tau}X_i^N+S_{N,\tau}\PP_NF_\tau(X_i^N)].
\end{align*}
By Cauchy--Schwarz inequality, \eqref{DU-H}, \eqref{F0}, \eqref{F1}, \eqref{gamma}, Lemma~\ref{lm-xnm}, and \eqref{weighted-energy}, we obtain
\begin{align*}
\sum_{i=1}^{m-1}|I_{231}^i| \le&~C\tau^2\sum_{i=1}^{m-1}e^{-c(t_m-t_i)}\ee[(1+\|X_i^N\|_\gamma^q)(\|X_i^N\|_2+\|F_\tau(X_i^N)\|)]\\
\le&~C\tau\mathcal W_{q(q+1)}(X_0)(\tau\sum_{i=1}^{m-1}e^{-c(t_m-t_i)}\ee\|X_i^N\|_2^2)^{1/2} +C\tau\mathcal W_{2q(q+1)+1}(X_0)\\
\le&~C\tau\mathcal W_{2q(q+1)+1}(X_0).
\end{align*}
We estimate $I_{232}^i$ using \eqref{D2U-H} and \eqref{F1}, and $I_{233}^i$ using \eqref{Du} with $\alpha=\varrho$ and \eqref{D2F-d} with $(\mu_1,\mu_2)=(\chi,0)$, since $\chi+2\varrho>d/2$.
By H\"older inequality, \eqref{phi}, \eqref{gamma}, and Lemma~\ref{lm-xhat}, we obtain
\begin{align*}
|I_{232}^i|+|I_{233}^i| \le&~C\mathcal W_{(3q-1)(q+1)}(X_0) \int_{t_i}^{t_{i+1}}\phi_\varrho(t_m-t) \|\Delta_i\|_{L_\omega^4\dot H^\chi}^2\dd t\\
\le&~C\tau\mathcal W_{(3q+1)(q+1)}(X_0) \int_{t_i}^{t_{i+1}}\phi_\varrho(t_m-t)\dd t.
\end{align*}
Combining the above estimates and using \eqref{phi-a} yields
\begin{align}
\sum_{i=1}^{m-1}|I_{23}^i| \le C\mathcal W_{(3q+1)(q+1)}(X_0)\tau. \label{i23}
\end{align}
Together with \eqref{i21}, \eqref{i22}, and \eqref{i24}, this proves \eqref{I2-est}.

\end{proof}

\begin{lm}\label{lm-I3}
Suppose that the assumptions of Theorem~\ref{tm-weak} hold.
There exist constants $C>0$ and $\tau_{\max}\in(0,1)$ such that for any $\tau\in(0,\tau_{\max}]$,
\begin{align}
\sup_{m\ge2}\sum_{i=1}^{m-1}|I_3^i| \le C\mathcal W_{8q(q+1)+1}(X_0)(\lambda_{N+1}^{-1-\gamma/2}+\tau). \label{I3-est}
\end{align}
\end{lm}

\begin{proof}
We decompose $I_3^i=I_{31}^i+I_{32}^i$, where
\begin{align*}
I_{31}^i :=&~\frac12\ee\int_{t_i}^{t_{i+1}}\sum_{l\in\nn_+}[D^2U_{t_m-t}^M(\hat X^N)(S_{N,\tau}B_l^N(X_i^N),S_{N,\tau}B_l^N(X_i^N))\\
&\qquad-D^2U_{t_m-t}^M(\hat X^N)(B_l^M(X_i^N),B_l^M(X_i^N))]\dd t,\\
I_{32}^i :=&~-\frac12\ee\int_{t_i}^{t_{i+1}}\sum_{l\in\nn_+}[D^2U_{t_m-t}^M(\hat X^N)(B_l^M(\hat X^N),B_l^M(\hat X^N))\\
&\qquad-D^2U_{t_m-t}^M(\hat X^N)(B_l^M(X_i^N),B_l^M(X_i^N))]\dd t.
\end{align*}
We further decompose $I_{31}^i=I_{311}^i+I_{312}^i$, where
\begin{align*}
I_{311}^i :=&~\frac12\sum_{l\in\nn_+}\ee\int_{t_i}^{t_{i+1}}D^2U_{t_m-t}^M(\hat X^N)((S_{N,\tau}-{\rm Id})\PP_NG(X_i^N)\widetilde g_l,\\
&\qquad\qquad\qquad\qquad(S_{N,\tau}\PP_N+\PP_M)G(X_i^N)\widetilde g_l)\dd t,\\
I_{312}^i :=&~\frac12\sum_{l\in\nn_+}\ee\int_{t_i}^{t_{i+1}}D^2U_{t_m-t}^M(\hat X^N)((\PP_N-\PP_M)G(X_i^N)\widetilde g_l,\\
&\qquad\qquad\qquad\qquad(S_{N,\tau}\PP_N+\PP_M)G(X_i^N)\widetilde g_l)\dd t.
\end{align*}
Here $\widetilde g_l$ is given in \eqref{gl+}.
For $I_{311}^i$, we apply \eqref{D2U+} with $\vartheta=\gamma/2$ and use $S_{N,\tau}-\mathrm{Id}=\tau A_NS_{N,\tau}$ and $\gamma>1$.
By Cauchy--Schwarz and H\"older inequalities, \eqref{G-gamma}, \eqref{phi}, and Lemma~\ref{lm-xnm}, we obtain
\begin{align*}
\sum_{i=1}^{m-1}|I_{311}^i| \le&~C\tau\mathcal W_{(8q-1)(q+1)}(X_0)\mathcal W_{q+1}(X_0)\mathcal W_1(X_0) \int_0^\infty\phi_{\gamma/2}(t)\dd t\\
\le&~C\tau\mathcal W_{8q(q+1)+1}(X_0).
\end{align*}
For $I_{312}^i$, since $\PP_N(\PP_N-\PP_M)=0$, we apply \eqref{D2U-high}.
Using the spectral projection bound, \eqref{G-gamma}, and \eqref{phi}, we obtain as in \eqref{i24}
\begin{align*}
\sum_{i=1}^{m-1}|I_{312}^i| \le&~C\lambda_{N+1}^{-\gamma/2}\mathcal W_{8q(q+1)+1}(X_0)\\*
&\quad\times\int_0^\infty e^{-ct}(e^{-\lambda_{N+1}(t\wedge1)/2}+(t\wedge1)^{-1/2}\lambda_{N+1}^{-1})\dd t\\*
\le&~C\lambda_{N+1}^{-1-\gamma/2}\mathcal W_{8q(q+1)+1}(X_0).
\end{align*}
Combining these estimates yields
\begin{align}
\sum_{i=1}^{m-1}|I_{31}^i| \le&~C\mathcal W_{8q(q+1)+1}(X_0)(\tau+\lambda_{N+1}^{-1-\gamma/2}). \label{I31}
\end{align}

Next, we turn to $I_{32}^i$.
For $v\in H$, define
\begin{align*}
\mathcal H_i^t(v) :=\sum_{l\in\nn_+}D^2U_{t_m-t}^M(X_i^N)(DB_l^M(X_i^N)v,B_l^M(X_i^N)).
\end{align*}
As in the estimate of $I_{23}^i$, we first apply Taylor formula at $X_i^N$ to the mapping
\begin{align*}
v\mapsto\frac12\sum_{l\in\nn_+}D^2U_{t_m-t}^M(\hat X^N)(B_l^M(v),B_l^M(v)).
\end{align*}
Applying the mean value theorem to $D^2U_{t_m-t}^M$ in the resulting linear term, we obtain
\begin{align*}
I_{32}^i =&~-\ee\int_{t_i}^{t_{i+1}}\mathcal H_i^t(\Delta_i)\dd t -\ee\int_{t_i}^{t_{i+1}}\int_0^1\sum_{l\in\nn_+}D^3U_{t_m-t}^M(Z_\theta^i)\\
&\qquad(\Delta_i,DB_l^M(X_i^N)\Delta_i,B_l^M(X_i^N))\dd\theta\dd t\\
&~-\ee\int_{t_i}^{t_{i+1}}\int_0^1(1-\theta)\sum_{l\in\nn_+}[D^2U_{t_m-t}^M(\hat X^N) (DB_l^M(Z_\theta^i)\Delta_i,DB_l^M(Z_\theta^i)\Delta_i)\\
&\qquad+D^2U_{t_m-t}^M(\hat X^N)(D^2B_l^M(Z_\theta^i)(\Delta_i,\Delta_i),B_l^M(Z_\theta^i))]\dd\theta\dd t\\
=:&~I_{321}^i+I_{322}^i+I_{323}^i.
\end{align*}
For $I_{321}^i$, since $\mathcal H_i^t$ is $\FFF_{t_i}$-measurable, conditioning on $\FFF_{t_i}$ and using \eqref{xhat} give
\begin{align*}
\ee\mathcal H_i^t(\Delta_i) =(t-t_i)\ee\mathcal H_i^t(A_NS_{N,\tau}X_i^N+S_{N,\tau}\PP_NF_\tau(X_i^N)).
\end{align*}
By \eqref{D2U-H}, \eqref{DG}, \eqref{G-growth}, and Cauchy--Schwarz inequality, we have
\begin{align*}
|\mathcal H_i^t(v)| \le Ce^{-c(t_m-t)}\Psi_{t_m-t}^{(2q-1)}(X_i^N)(1+\|X_i^N\|)\|v\|.
\end{align*}
As in the estimate of $I_{231}^i$, we use \eqref{F0}, \eqref{gamma}, \eqref{psi-est}, Lemma~\ref{lm-xnm}, and \eqref{weighted-energy} to obtain
\begin{align*}
\sum_{i=1}^{m-1}|I_{321}^i| \le&~C\tau\mathcal W_{(2q-1)(q+1)+1}(X_0) (\tau\sum_{i=1}^{m-1}e^{-c(t_m-t_i)}\ee\|X_i^N\|_2^2)^{1/2}\\
&~+C\tau\mathcal W_{(3q-1)(q+1)+2}(X_0)\\
\le&~C\tau\mathcal W_{(3q-1)(q+1)+2}(X_0).
\end{align*}
For $I_{322}^i$, we apply \eqref{D3u} with $\varepsilon_1=\varepsilon_2=0$ and estimate $B_l^M(X_i^N)$ in $\dot H^\chi$ using \eqref{G-gamma}.
For $I_{323}^i$, we use \eqref{D2U-H}, \eqref{G-growth}, and Assumption~\ref{ap-G}.
By H\"older inequality, \eqref{DG}, \eqref{phi}, and Lemma~\ref{lm-xhat}, we obtain
\begin{align*}
|I_{322}^i|+|I_{323}^i| \le&~C\mathcal W_{(8q-2)(q+1)+1}(X_0) \int_{t_i}^{t_{i+1}}\phi_{\kappa_{d,\varrho,\chi}+\delta}(t_m-t) \|\Delta_i\|_{L_\omega^4H}^2\dd t\\
\le&~C\tau\mathcal W_{(8q-2)(q+1)+3}(X_0) \int_{t_i}^{t_{i+1}}\phi_{\kappa_{d,\varrho,\chi}+\delta}(t_m-t)\dd t.
\end{align*}
Combining the above estimates and using \eqref{phi-a}, we obtain
\begin{align}
\sum_{i=1}^{m-1}|I_{32}^i| \le C\mathcal W_{(8q-2)(q+1)+3}(X_0)\tau. \label{I32}
\end{align}
Together with \eqref{I31}, this proves \eqref{I3-est}. 
\end{proof}

\begin{proof}[Proof of Theorem~\ref{tm-weak}]
By the mean-value theorem and the strong convergence estimate in the proof of Corollary~\ref{cor-mix},
\begin{align*}
|\ee[\varphi(X(t_m))-\varphi(X^M(t_m))]| \le C(t_m,X_0)\lambda_{M+1}^{-\gamma/2} \to0,\qquad M\to\infty.
\end{align*}
By \eqref{xhat} and \eqref{weak-local}, we have
\begin{align*}
&|\ee[\varphi(X^M(t_m))-\varphi(X_m^N)]|\le |U_{t_m}^M(X_0^M)-\ee U_{t_m-t_1}^M(X_1^N)| +\sum_{j=1}^3\sum_{i=1}^{m-1}|I_j^i|.
\end{align*}
Applying Lemmas~\ref{lm-u}--\ref{lm-I3} and letting
$M\to\infty$ yield \eqref{weak}.
\end{proof}

\section{Numerical Experiments}\label{sec7}

We study weak convergence and long-time behavior of the GTEM \eqref{gtem} for two SACE examples.
Let $X_m^{N,\tau}$ denote the $N$-mode approximation at $t_m=m\tau$ and $\ee_{\rm mc}Z=K_{\rm mc}^{-1}\sum_{\ell=1}^{K_{\rm mc}}Z^{(\ell)}$ the sample mean.
We couple adjacent levels \cite{BG19, LP18} and fit rates $p$ by least squares on log--log axes, using five points unless stated otherwise.
In both examples, the right inverse $\KK\in\CC_b^2(H;\LL(V_{N_*},U))$ satisfies $G(u)Q^{1/2}\KK(u)y=y$ for $u\in H$, $y\in V_{N_*}$.

\subsection{One-dimensional SACE}

On $(0,\pi)$, consider
\begin{align}
\dd X=[\Delta X+\tfrac65(X-X^3)]\dd t +a(\langle X,e_1\rangle)e_1\dd\beta_1+[e_1+a(\langle X,e_1\rangle)w_\gamma]\dd\beta_2, \label{num-G}
\end{align}
where $a(z)=1+0.1\tanh z$ and $\beta_1,\beta_2$ are independent standard Brownian motions.
Let $e_k(\xi)=\sqrt{2/\pi}\sin(k\xi)$, $\lambda_k=k^2$, and $k_j=2^{j+1}$. For $\gamma\in\{1.2,1.5,1.8\}$, set
\begin{align*}
c_j=(1+(j/8)^8)^{-1/2},\qquad v=\sum_{j\ge1}c_je_{k_j},\qquad w_\gamma=(-A)^{-\gamma/2}v=\sum_{j\ge1}c_jk_j^{-\gamma}e_{k_j}.
\end{align*}
Since $c_j\sim(8/j)^4$, $\|w_\gamma\|_\gamma^2=\|v\|^2=\sum_{j\ge1}c_j^2<\infty$, yet $w_\gamma\notin\dot H^{\gamma+\varepsilon}$ for every $\varepsilon>0$.

Assumption~\ref{ap-f} holds with $q=2$ and $K_3=6/5>\lambda_1=1$.
For $U=\rr^2$, $Q=\mathrm{Id}_U$, and $u_1=\langle u,e_1\rangle$, we have
\begin{align*}
\|G(u)\|_{\LL_2^\gamma}^2=1+a(u_1)^2(1+\|v\|^2),\qquad K_6^2=\|a'\|_\infty^2(1+\|w_\gamma\|^2).
\end{align*}
Since $a\in\CC_b^3(\rr)$ and $a\ge0.9$, Assumptions~\ref{ap-G} and~\ref{ap-non} hold with $N_*=1$ and $\KK(u)y=\langle y,e_1\rangle(1,0)^\top/a(u_1)$ on $V_1$.
The bound $\|w_\gamma\|^2\le\sum_{j\ge1}k_j^{-2}=1/12$ gives $3(K_3+\tfrac92K_6^2)<3.747<\lambda_2=4$.

In both tests, adjacent levels share the same Brownian paths.

\subsubsection{Temporal weak convergence}
\begin{figure}[!htbp]
\centering
\includegraphics[width=\linewidth]{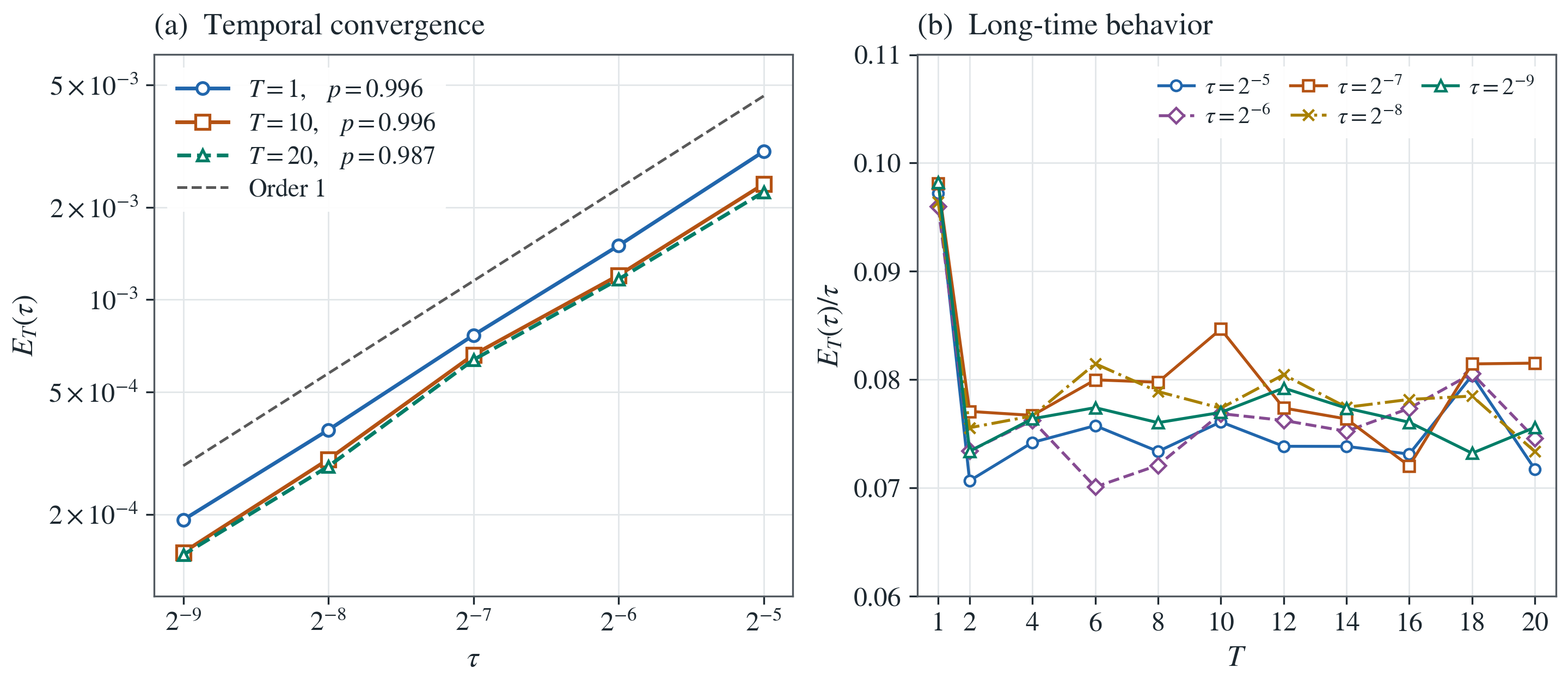}
\caption{Temporal weak convergence of the GTEM in one dimension.}
\label{fig:time}
\end{figure}

For $\gamma=1.5$, $X_0=0$, $N=15$, and $\varphi(u)=e^{-\|u\|^2}$, we use $K_{\rm mc}=16\,384$ paths to compute
\begin{align*}
E_T(\tau)=\left|\ee_{\rm mc}[\varphi(X_{T/\tau}^{N,\tau})-\varphi(X_{2T/\tau}^{N,\tau/2})]\right|, \qquad \tau=2^{-k},\quad k=5,\ldots,9.
\end{align*}
Each coarse increment is the sum of two fine increments.
The slopes at $T=1,10,20$ are $0.996,0.996,0.987$, respectively, consistent with first-order weak convergence (Figure~\ref{fig:time}(a)).
Panel~(b) shows $E_T(\tau)/\tau$ at $T=1,2,4,\ldots,20$.

\subsubsection{Spatial weak convergence}
Take $X_0=0.8e_1+w_\gamma$, so $\|X_0\|_\gamma^2=0.64+\|v\|^2$.
For $j=1,\ldots,5$, we compare $N=k_j-1$ and $M=2k_j-1$ modes on $K_{\rm mc}=2048$ paired paths, evaluating the nonlinearity by discrete sine transforms on $2N+1$ and $2M+1$ interior points, respectively.
Each refinement adds one directly forced mode $e_{k_j}$. Since it shares $\beta_2$ with $e_1$, we use
\begin{align}
\varphi(u)=\arctan(\langle u,e_1\rangle)\arctan(\langle u,v\rangle). \label{num-test}
\end{align}
With $\tau=2^{-12}$ and $m=T/\tau$, we use mode $k_j$ in \eqref{full-sum} to construct the control variate \cite{MT09} and the corresponding estimator
\begin{align*}
& C_j= c_jk_j^{-\gamma}\sum_{n=0}^{m-1}\frac{a(\langle X_n^{M,\tau},e_1\rangle)D\varphi(X_n^{N,\tau})e_{k_j}}{(1+\tau k_j^2)^{m-n}}\delta_n\beta_2,\\*
& \widehat E_j(T)= |\ee_{\rm mc}[\varphi(X_m^{M,\tau})-\varphi(X_m^{N,\tau})-C_j]|.
\end{align*}
Here $\delta_n\beta_2=\beta_2(t_{n+1})-\beta_2(t_n)$ has an $\FFF_{t_n}$-measurable coefficient, so $\ee C_j=0$.

\begin{figure}[!htbp]
\centering
\includegraphics[width=\linewidth]{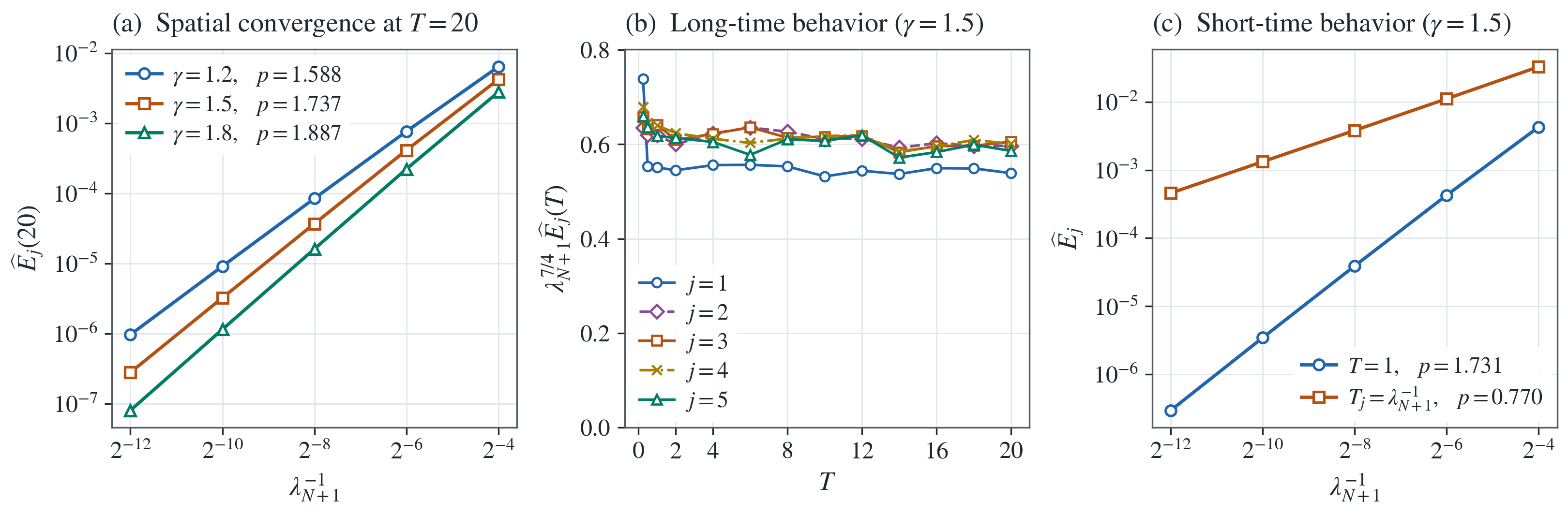}
\caption{Spatial weak convergence and its time dependence in one dimension.}
\label{fig:space}
\end{figure}

Figure~\ref{fig:space}(a) plots $\widehat E_j(20)$ against $\lambda_{N+1}^{-1}$.
For $\gamma=1.2,1.5,1.8$, the fitted slopes $1.588,1.737,1.887$ agree closely with the orders $1.60,1.75,1.90$ predicted by $1+\gamma/2$ in \eqref{weak}.
Halving $\tau$ changes each slope by less than $0.002$.
The weights satisfy $0.977<c_j^2\le1$ on all five levels.

We fix $\gamma=1.5$ in panels~(b) and~(c). Panel~(b) shows $\lambda_{N+1}^{7/4}\widehat E_j(T)$ for all five levels along the same paths at $T=0.25,0.5,1,2,4,\ldots,20$.
Panel~(c) compares $\widehat E_j(1)$ with the weak differences at $T_j=\lambda_{N+1}^{-1}$, computed with $m_j=8k_j$, $\tau_j=T_j/m_j$, and no control variate.
As $T_j\to0$, the temporal and spatial terms in \eqref{weak} scale as $\lambda_{N+1}^{-5/4}$ and $\lambda_{N+1}^{-3/4}$, respectively.

\begin{rk}
For \eqref{num-G}, the factor $t_m^{-1}$ in \eqref{weak} cannot be replaced by $t_m^{-\alpha}$ with $\alpha<1$.
Consider the setting of Figure~\ref{fig:space}(c) with $\gamma=1.5$ and extend it to all $j\ge1$.
Set $Y_L=S_{L,\tau_j}^{m_j}\PP_LX_0$ for $L=N,M$.
In \eqref{full-sum}, the drift sum is $O(T_j)$ in $L_\omega^1H$ by Lemma~\ref{lm-xnm}, \eqref{f-tau}, and \eqref{f-grow}.
The stochastic sum is centered with second moment $O(T_j)$ by It\^o isometry.
Since $\varphi\in\CC_b^2(H)$, Taylor formula gives $\ee\varphi(X_{m_j}^{L,\tau_j})=\varphi(Y_L)+O(T_j)$ uniformly in $L$.
The sine expansion yields $Y_N\to X_0$ and $Y_M-Y_N=(1+1/m_j)^{-m_j}c_jk_j^{-3/2}e_{k_j}$.
Since $\langle e_{k_j},v\rangle=c_j$ and $T_j=o(c_j^2k_j^{-3/2})$, \eqref{num-test} gives
\begin{align*}
\ee[\varphi(X_{m_j}^{M,\tau_j})-\varphi(X_{m_j}^{N,\tau_j})] \sim\frac{e^{-1}\arctan(0.8)}{1+\langle w_\gamma,v\rangle^2}c_j^2k_j^{-3/2}.
\end{align*}
The modified bound and the triangle inequality would give $O(k_j^{-5/2}+k_j^{2\alpha-7/2})=o(c_j^2k_j^{-3/2})$, a contradiction.
\end{rk}

\subsection{Two-dimensional SACE}

On $(0,1)^2$, consider
\begin{align*}
\dd X=&~[\Delta X+25(X-X^3)]\dd t+g(\langle X,e_{1,1}\rangle)\dd W,\\
W(t)=&~\frac{\beta_{1,1}(t)}{\sqrt{27}}e_{1,1} +\frac{\beta_{1,2}(t)e_{1,2}+\beta_{2,1}(t)e_{2,1}}{\sqrt{216}},
\end{align*}
where $g(z)=2+0.2\tanh z$, $e_{k,\ell}(\xi)=2\sin(k\pi\xi_1)\sin(\ell\pi\xi_2)$, and the three Brownian motions are independent.

Assumption~\ref{ap-f} holds with $q=2$ and $K_3=25>\lambda_1=2\pi^2$.
Here $U=H$, $\operatorname{Ran}(Q)=V_3$, and $G(u)=g(u_{1,1})\mathrm{Id}_H$ with $u_{1,1}=\langle u,e_{1,1}\rangle$.
For $\gamma\in(1,2)$,
\begin{align*}
\|G(u)\|_{\LL_2^\gamma}^2=g(u_{1,1})^2[(2\pi^2)^\gamma/27+(5\pi^2)^\gamma/108],\qquad K_6^2=\|g'\|_\infty^2\operatorname{Tr}(Q)=1/540.
\end{align*}
Since $g\in\CC_b^3(\rr)$, $g\ge1.8$, and $Q^{-1/2}$ is bounded on $V_3$, Assumptions~\ref{ap-G} and~\ref{ap-non} hold with $N_*=3$ and $\KK(u)y=Q^{-1/2}y/g(u_{1,1})$ on $V_3$.
Thus $3(K_3+\tfrac92K_6^2)=75.025<\lambda_4=8\pi^2$.

Both tests use $N=13$ modes and a $12\times12$ grid of interior points. Set
\begin{align*}
\varphi_1(u)=&~\tanh(\langle u,e_{1,1}\rangle),& \varphi_2(u)=&~1-e^{-\|u\|^2},\\
X_0^{(1)}=&~-X_0^{(2)}=1.4e_{1,1},& X_0^{(3)}=&~(e_{1,2}+e_{2,1})/\sqrt{2}.
\end{align*}

\subsubsection{Temporal weak convergence}
For $X_0=X_0^{(1)}$ and $\varphi=\varphi_2$, we compare $\tau=2^{-k}$ with $\tau/2$, $k=9,\ldots,13$, using $16\,384$ paths per level in $B=256$ independent groups of $64$.
We reuse increments of length $2^{-13}$ from $64$ pilot groups.
A Brownian bridge splits each $2^{-13}$ increment into two of length $2^{-14}$.
At intervals of $1/32$, we sort each group on each level by the $e_{1,1}$ coefficient.
Equal ranks share the next block of increments, with each coarse increment the sum of two fine ones.
Sorting uses only past states, so exchangeability of future increments preserves the expected group averages.
See \cite[Section~4]{GCR16} for related ensemble coupling in particle filtering.

We also use a martingale control variate.
For $h\in\{\tau,\tau/2\}$, write the updated coefficients of the three forced modes as $\mu+\eta$, with conditional mean $\mu$ and $\eta_i\mid\FFF_{nh}\sim\mathcal N(0,v_i)$.
For steps in $[(T-1)\vee0,T]$, set $(s,x)=(T-(n+1)h,\mu_1)$ and define
\begin{align*}
C_n^h=u_x\eta_1+\tfrac12u_{xx}(\eta_1^2-v_1)+\tfrac16u_{xxx}\eta_1^3 +w\sum_{i=2}^3(2\mu_i\eta_i+\eta_i^2-v_i).
\end{align*}
The weights at $(s,x)$ approximate sensitivities to the first mode and to the energy of the other two forced modes.
We use the first-mode Kolmogorov equation for $u$ and a frozen-coefficient approximation for $w$,
\begin{align*}
u_s=&~[(25-2\pi^2)x-56.25x^3]u_x+\tfrac{1}{54}g(x)^2u_{xx}, \qquad u(0,x)=1-e^{-x^2},\\*
w=&~e^{-x^2-as}-112.5x u_x(1-e^{-as})/a,\qquad a=2(5\pi^2-25+112.5x^2).
\end{align*}
We solve for $u$ by implicit finite differences on $[-1.6,1.6]$ with $\Delta x=0.0025$ and $\Delta s=2^{-13}$, interpolating derivatives linearly at half steps.
The GTEM retains all $13$ modes.
Since the weights are $\FFF_{nh}$-measurable, $\ee[C_n^h\mid\FFF_{nh}]=0$.
Subtracting $\sum_n C_n^h$ from the terminal observable therefore preserves the expected group average.

Let $D_b$ denote the corrected coarse mean minus the corrected fine mean in group~$b$.
We report $E_T(\tau)=|\bar D|$ with $\bar D=B^{-1}\sum_{b=1}^B D_b$.
The estimated standard error of $\bar D$ is $s_D/\sqrt B$, where $s_D$ is the sample standard deviation of the $D_b$.

\begin{figure}[!htbp]
\centering
\includegraphics[width=\linewidth]{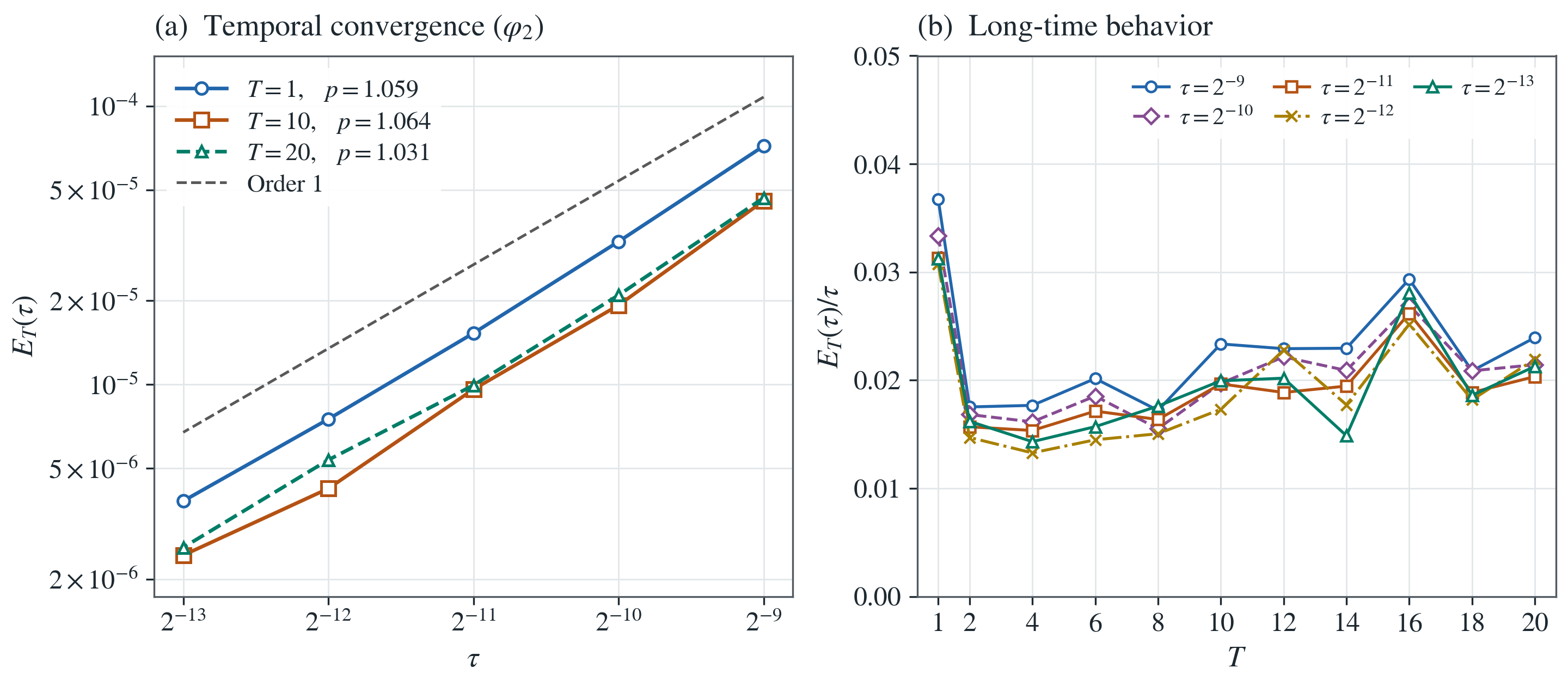}
\caption{Temporal weak convergence of the GTEM in two dimensions.}
\label{fig:time-2d}
\end{figure}

At $T=1,10,20$, Figure~\ref{fig:time-2d}(a) gives slopes $1.059,1.064,1.031$, respectively.
Including $\tau=2^{-8}$ yields six-point slopes of $1.085,1.086,1.056$.
In panel~(a), the estimated standard errors with sorting alone are $2.49$ to $11.45$ times those with the control.
All $15$ pointwise $95\%$ $t$-intervals for the signed means exclude zero.
In panel~(b), $E_T(\tau)/\tau$ peaks at $0.037$ for $T=1$ and $0.029$ over $\TT=\{2,4,\ldots,20\}$.
The slope of $\max_{T\in\TT}E_T(\tau)$ against $\tau$ is $1.022$, consistent with \eqref{weak}.

\subsubsection{Ergodic behavior}
\begin{figure}[!htbp]
\centering
\includegraphics[width=\linewidth]{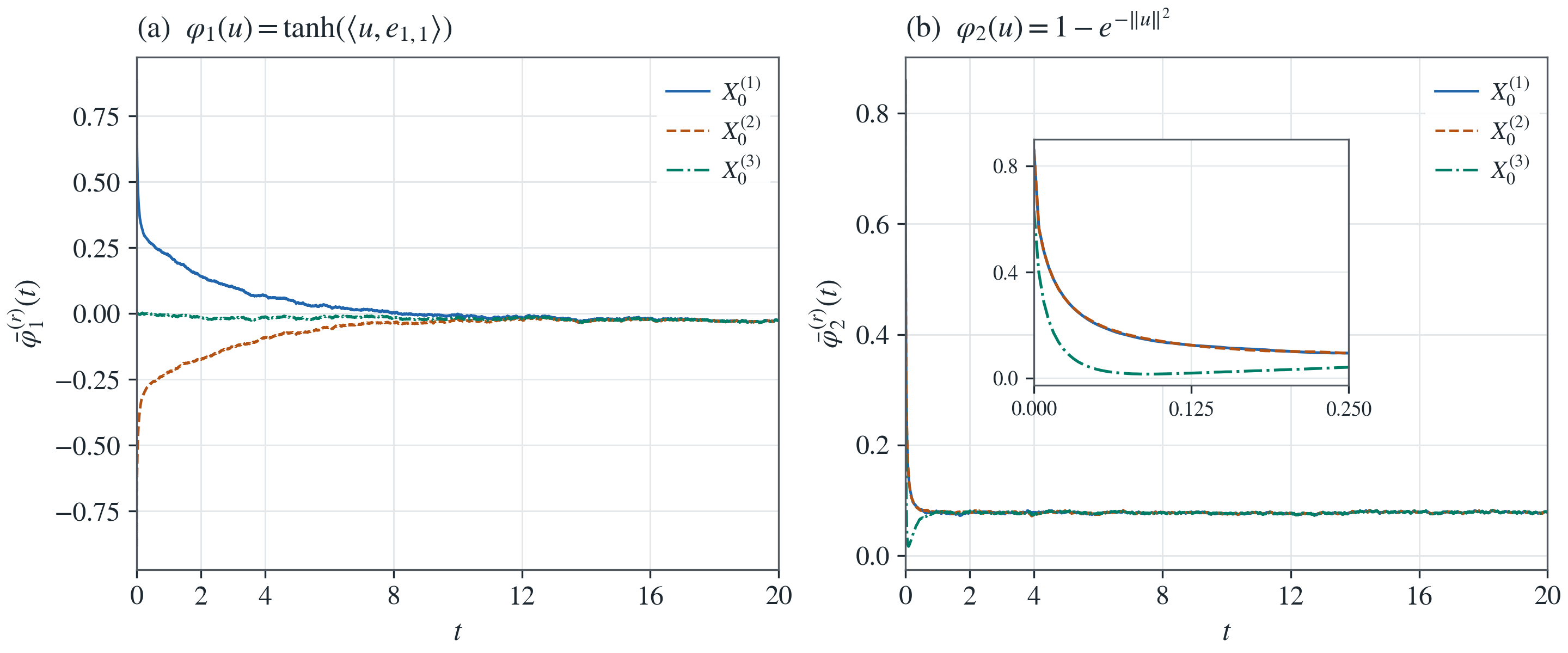}
\caption{Sample means of $\varphi_1$ and $\varphi_2$ for three initial states.}
\label{fig:erg}
\end{figure}

For $\tau=2^{-8}$ and $T=20$, we use $K_{\rm mc}=1024$ independent Wiener paths, sharing increments across the three initial states.
For $\ell=1,2$ and $r=1,2,3$, we compute the sample means in Figure~\ref{fig:erg} and their spreads,
\begin{align*}
\bar\varphi_\ell^{(r)}(t_j)=&~\ee_{\rm mc}[\varphi_\ell(X_j^{N,\tau}(X_0^{(r)}))], \quad R_\ell(t_j)=&~\max_r\bar\varphi_\ell^{(r)}(t_j)-\min_r\bar\varphi_\ell^{(r)}(t_j).
\end{align*}
The spreads $(R_1,R_2)$ fall from $(1.771,0.227)$ at $t=0$ to $(5.36\times10^{-4},1.01\times10^{-4})$ at $t=20$.
At every grid point in $[16,20]$, $R_1<3.44\times10^{-3}$ and $R_2<5.66\times10^{-4}$.
This reduced dependence on the initial state is consistent with the SPDE mixing estimate \eqref{mix-spde}.

\appendix
\section*{Appendix}
\refstepcounter{section}
\subsection*{Appendix~\thesection. Moment estimates for variational processes}
\label{app-A}
For fixed $M$, $T>0$, and $p\ge2$, we establish moment estimates for the solutions $\eta^h$, $\zeta^{h,k}$, and $\psi^{h,k,l}$ of the first three variational equations. 
In Appendix~\ref{app-B}, we identify these processes with the corresponding derivatives of $X^M$ with respect to its initial value.

For the first variation, applying It\^o formula with localization and using \eqref{f'}, \eqref{DG}, and the Poincar\'e inequality \eqref{poin}, we obtain
\begin{align*}
\partial_t \ee\|\eta^h(t,x)\|^p\le p(K_3-\lambda_1+\frac{p-1}{2}K_6^2)\ee\|\eta^h(t,x)\|^p.
\end{align*}
Gronwall inequality therefore yields
\begin{align}
\sup_{x\in V_M}\|\eta^h(t,x)\|_{L_\omega^p} \le e^{(K_3-\lambda_1+\frac{p-1}{2}K_6^2)t}\|h\|,\qquad t\ge0. \label{eta-mom}
\end{align}
The second and third variational equations have the same linear part.
To estimate both, we consider
\begin{align*}
\dd\Xi(t)=&~[\LL_t\Xi(t)+\widehat F(t)]\dd t+[\PP_MDG(X^M(t,x))\Xi(t)+\widehat G(t)]\dd W(t),
\end{align*}
with $\Xi(0)=0$, where $\widehat F$ and $\widehat G$ are predictable processes for which the right-hand side of \eqref{var-est} is finite.
Let $(\sigma_L)_{L\ge1}$ be a localizing sequence and write $\Xi_L(t):=\Xi(t\wedge\sigma_L)$.
Applying It\^o formula to $\|\Xi_L(t)\|^p$ and using \eqref{f'}, \eqref{DG}, and H\"older inequality, we obtain
\begin{align*}
\partial_t \ee\|\Xi_L(t)\|^p \le&~C\ee\|\Xi_L(t)\|^p+C\|\Xi_L(t)\|_{L_\omega^p}^{p-1}\|\widehat F(t)\|_{L_\omega^p} + C\|\Xi_L(t)\|_{L_\omega^p}^{p-2}\|\widehat G(t)\|_{L_\omega^p\LL_2^0}^2.
\end{align*}
Setting $K_t:=\sup_{0\le r\le t}\|\Xi_L(r)\|_{L_\omega^p}$, Gronwall inequality gives, for $0<t\le T$,
\begin{align*}
K_t^p\le&~CK_t^{p-1}\int_0^t\|\widehat F(r)\|_{L_\omega^p}\dd r+CK_t^{p-2}\int_0^t\|\widehat G(r)\|_{L_\omega^p\LL_2^0}^2\dd r.
\end{align*}
Applying Young inequality and letting $L\to\infty$, we obtain by Fatou lemma
\begin{align}
\sup_{0\le r\le t}\|\Xi(r)\|_{L_\omega^p} \le&~C\int_0^t\|\widehat F(r)\|_{L_\omega^p}\dd r+C(\int_0^t\|\widehat G(r)\|_{L_\omega^p\LL_2^0}^2\dd r)^{1/2}. \label{var-est}
\end{align}
For $B=F,G$, define
\begin{align*}
B_2^{h,k}:=&~\PP_MD^2B(X^M)(\eta^h,\eta^k),\\
B_3^{h,k,l}:=&~\PP_MD^3B(X^M)(\eta^h,\eta^k,\eta^l)+\PP_MD^2B(X^M)(\zeta^{h,k},\eta^l)\\
&~+\PP_MD^2B(X^M)(\zeta^{h,l},\eta^k)+\PP_MD^2B(X^M)(\zeta^{k,l},\eta^h).
\end{align*}
The second and third variations satisfy the above linear equation with $(\Xi,\widehat F,\widehat G)=(\zeta^{h,k}, F_2^{h,k}, G_2^{h,k})$ and $(\psi^{h,k,l}, F_3^{h,k,l}, G_3^{h,k,l})$, respectively.

By finite-dimensional norm equivalence, \eqref{f-grow}, and H\"older inequality, together with \eqref{x-mom} and \eqref{eta-mom}, we obtain, for $x\in V_M$ and $0<r\le T$,
\begin{align*}
\|F_2^{h,k}(r,x)\|_{L_\omega^p} \le&~C_M(1+\|X^M(r,x)\|_{L_\omega^{3p(q-1)}}^{q-1}) \|\eta^h(r,x)\|_{L_\omega^{3p}}\|\eta^k(r,x)\|_{L_\omega^{3p}}\\
\le&~C_M(r\wedge1)^{-(q-1)/q}\|h\|\|k\|.
\end{align*}
Similarly, by Assumption~\ref{ap-G}, H\"older inequality, and \eqref{eta-mom} at order $2p$,
\begin{align*}
\|G_2^{h,k}(r,x)\|_{L_\omega^p\LL_2^0}\le C\|h\|\|k\|.
\end{align*}
Substituting these bounds into \eqref{var-est} and using $(q-1)/q<1$, we obtain
\begin{align}
\sup_{x\in V_M}\sup_{0\le t\le T}\|\zeta^{h,k}(t,x)\|_{L_\omega^p} \le&~C_M[\int_0^T(r\wedge1)^{-(q-1)/q}\dd r+\sqrt T]\|h\|\|k\| \le C_M\|h\|\|k\|. \label{zeta-mom}
\end{align}
For the third variation, finite-dimensional norm equivalence, \eqref{f-grow}, H\"older inequality, \eqref{x-mom}, and \eqref{eta-mom} give, for $x\in V_M$ and $0<r\le T$,
\begin{align*}
&~\|\PP_MD^3F(X^M(r,x))(\eta^h(r,x),\eta^k(r,x),\eta^l(r,x))\|_{L_\omega^p}\\
\le&~C_M\|(1+\|X^M(r,x)\|)^{q-2}\|_{L_\omega^{4p}} \|\eta^h(r,x)\|_{L_\omega^{4p}}\|\eta^k(r,x)\|_{L_\omega^{4p}}\|\eta^l(r,x)\|_{L_\omega^{4p}}\\
\le&~C_M(r\wedge1)^{-(q-2)/q}\|h\|\|k\|\|l\|.
\end{align*}
The three terms involving $D^2F$ are estimated as for $F_2^{h,k}$, using \eqref{zeta-mom} for the second variation.
Thus,
\begin{align*}
\|F_3^{h,k,l}(r,x)\|_{L_\omega^p} \le C_M(r\wedge1)^{-(q-1)/q}\|h\|\|k\|\|l\|.
\end{align*}
Similarly, Assumption~\ref{ap-G}, H\"older inequality, \eqref{eta-mom}, and \eqref{zeta-mom} yield
\begin{align*}
\|G_3^{h,k,l}(r,x)\|_{L_\omega^p\LL_2^0} \le C_M\|h\|\|k\|\|l\|.
\end{align*}
Applying \eqref{var-est} again yields
\begin{align}
\sup_{x\in V_M}\sup_{0\le t\le T}\|\psi^{h,k,l}(t,x)\|_{L_\omega^p} \le C_M\|h\|\|k\|\|l\|. \label{psi-mom}
\end{align}

\refstepcounter{section}
\subsection*{Appendix~\thesection. Regularity of the Galerkin semigroup}
\label{app-B} 

Fix $M$, $T>0$, and $p\ge2$. We first justify differentiation of the Galerkin solution \eqref{spe} with respect to its initial value.
For $L>0$, choose a smooth cutoff function $\theta_L\in C_c^\infty(V_M)$ such that $0\le\theta_L\le1$, $\theta_L(y)=1$ for $\|y\|\le L$, and $\theta_L(y)=0$ for $\|y\|\ge2L$.
Consider the truncated Galerkin equation
\begin{align*}
\dd X^{M,L}(t)=&~[A_MX^{M,L}(t)+\theta_L(X^{M,L}(t))\PP_MF(X^{M,L}(t))]\dd t\\
&~+\theta_L(X^{M,L}(t))\PP_MG(X^{M,L}(t))\dd W(t),
\end{align*}
with $X^{M,L}(0)=x$.
By Assumptions~\ref{ap-f} and \ref{ap-G} and finite-dimensional norm equivalence,
\begin{align*}
\theta_L\PP_MF\in\CC_b^3(V_M;V_M),\qquad \theta_L\PP_MGQ^{1/2}\in\CC_b^3(V_M;\operatorname{HS}(U,V_M)).
\end{align*}
Writing $W=Q^{1/2}\widetilde W$, we apply \cite[Theorem~2.1(i), (ix)--(x)]{AJKW17} with $n=3$ and $\alpha=\beta=0$.
Thus, for each $t\in[0, T]$, the mapping $x\mapsto X^{M, L}(t,x)$ is three times continuously Fr\'echet differentiable in $L_\omega^p$, and its derivatives satisfy the corresponding variational equations.

By pathwise uniqueness, $X^{M, L}$ and $X^M$, together with their first three variations, agree up to the stopping time
\begin{align*}
\tau_L:=\inf\{t\ge0:\|X^M(t,x)\|\ge L\}.
\end{align*}
Applying It\^o formula to $\|X^M(t\wedge\tau_L,x)\|^2$, taking expectations and using \eqref{f-coe} and \eqref{G-growth}, we obtain, for $t\in[0,T]$,
\begin{align*}
\ee\|X^M(t\wedge\tau_L,x)\|^2\le\|x\|^2+C\int_0^t(1+\ee\|X^M(r\wedge\tau_L,x)\|^2)\,\dd r.
\end{align*}
Since $\|X^M(T\wedge\tau_L,x)\|\ge L$ on $\{\tau_L\le T\}$, Gronwall inequality yields
\begin{align*}
L^2\pp(\tau_L\le T)\le\ee\|X^M(T\wedge\tau_L,x)\|^2\le C(1+\|x\|^2).
\end{align*}
Consequently, $\pp(\tau_L\le T)\to0$ as $L\to\infty$, locally uniformly in $x$.

For $l\in V_M$ and $\varepsilon\ne0$, write
\begin{align*}
X_\varepsilon^M(t):=X^M(t,x+\varepsilon l),\qquad \Delta_\varepsilon X^M(t):=\frac{X_\varepsilon^M(t)-X^M(t,x)}{\varepsilon},
\end{align*}
and use the same notation for the variations and the coefficients evaluated along the solution.
On the event that both solutions starting from $x$ and $x+\varepsilon l$ remain in the ball of radius $L$ on $[0, T]$, the original and truncated difference quotients, together with the corresponding variations, coincide.
By the preceding estimate, the probability of either exit is bounded by $C(1+\|x\|^2+\|l\|^2)/L^2$ uniformly in $0<|\varepsilon|\le1$.
Using the differentiability of $X^{M,L}$ and letting $\varepsilon\to0$ first and then $L\to\infty$, we obtain, for each $t\in[0,T]$,
\begin{align*}
\Delta_\varepsilon X^M(t)\to\eta^l(t,x),~ \Delta_\varepsilon\eta^h(t)\to\zeta^{h,l}(t,x),~ \Delta_\varepsilon\zeta^{h,k}(t)\to\psi^{h,k,l}(t,x)
\end{align*}
in probability as $\varepsilon\to0$.
For fixed $L$, the truncated solution and its first three variations are continuous in $x$ in $L_\omega^2$ at each fixed time.
Moreover, their equations, standard moment estimates, and It\^o isometry yield $L_\omega^2$-continuity in time locally uniformly in $x$.
The same localization argument therefore gives joint continuity in probability of the original solution and its first three variations with respect to $(t,x)$.

We now establish uniform moment bounds for the difference quotients.
The argument of \eqref{mix-sync} at moment order $p$ gives
\begin{align}
\sup_{0<|\varepsilon|\le1}\sup_{0\le t\le T}\|\Delta_\varepsilon X^M(t)\|_{L_\omega^p}\le C\|l\|. \label{DX-quot}
\end{align}
Taking the difference quotient of the first variational equation yields
\begin{align*}
\dd\Delta_\varepsilon\eta^h=&~[A_M\Delta_\varepsilon\eta^h+\PP_MDF(X_\varepsilon^M)\Delta_\varepsilon\eta^h+\PP_M\Delta_\varepsilon[DF(X^M)]\eta^h]\dd t\\
&~+[\PP_MDG(X_\varepsilon^M)\Delta_\varepsilon\eta^h+\PP_M\Delta_\varepsilon[DG(X^M)]\eta^h]\dd W(t),
\end{align*}
with $\Delta_\varepsilon\eta^h(0)=0$.
By the mean-value formula, finite-dimensional norm equivalence, \eqref{f-grow}, and Assumption~\ref{ap-G},
\begin{align*}
\|\PP_M\Delta_\varepsilon[DF(X^M)]\eta^h\|\le&~C_M(1+\|X^M\|^{q-1}+\|X_\varepsilon^M\|^{q-1})\|\Delta_\varepsilon X^M\|\|\eta^h\|,\\
\|\PP_M\Delta_\varepsilon[DG(X^M)]\eta^h\|_{\LL_2^0}\le&~C\|\Delta_\varepsilon X^M\|\|\eta^h\|.
\end{align*}
Together with \eqref{xnm}, \eqref{eta-mom}, and \eqref{DX-quot}, H\"older inequality gives uniform $L_\omega^p$ bounds for both forcing terms, locally in $x$.
Since the bounds $f'\le K_3$ and \eqref{DG} hold uniformly in the state, \eqref{var-est} also applies along $X_\varepsilon^M$ and yields
\begin{align*}
\sup_{0<|\varepsilon|\le1}\sup_{0\le t\le T}\|\Delta_\varepsilon\eta^h(t)\|_{L_\omega^p}<\infty.
\end{align*}

Similarly, $\Delta_\varepsilon\zeta^{h,k}$ satisfies a linear equation with zero initial value and forcing terms
\begin{align*}
\widehat F=&~\PP_M\Delta_\varepsilon[DF(X^M)]\zeta^{h,k}+\Delta_\varepsilon F_2^{h,k},\\
\widehat G=&~\PP_M\Delta_\varepsilon[DG(X^M)]\zeta^{h,k}+\Delta_\varepsilon G_2^{h,k}.
\end{align*}
For $B=F, G$, the product rule for differences gives
\begin{align*}
\Delta_\varepsilon B_2^{h,k}=&~\PP_M\Delta_\varepsilon[D^2B(X^M)](\eta^h,\eta^k) +\PP_MD^2B(X_\varepsilon^M)(\Delta_\varepsilon\eta^h,\eta^k) \\
&~+ \PP_MD^2B(X_\varepsilon^M)(\eta_\varepsilon^h,\Delta_\varepsilon\eta^k).
\end{align*}
For $j=2,3$, $D^jF$ has polynomial growth on $V_M$ and $D^jG$ is bounded.
Thus \eqref{zeta-mom} and the preceding estimates give uniform $L_\omega^p$ bounds for both forcing terms, locally in $x$. 
Applying \eqref{var-est} yields
\begin{align*}
\sup_{0<|\varepsilon|\le1}\sup_{0\le t\le T}\|\Delta_\varepsilon\zeta^{h,k}(t)\|_{L_\omega^p}<\infty.
\end{align*}

The preceding bounds at order $2p$ ensure uniform integrability of the $p$th powers of the norms of the difference quotients.
Vitali convergence theorem therefore upgrades the convergence in probability to convergence in $L_\omega^p$.
Similarly, joint continuity in probability and \eqref{xnm}, \eqref{eta-mom}, \eqref{zeta-mom}, and \eqref{psi-mom} imply joint continuity of the solution and its variations in $L_\omega^p$.
Since $V_M$ is finite dimensional and the variations are multilinear in their directions, the preceding convergence and continuity results imply that $x\mapsto X^M(t,x)$ is three times continuously Fr\'echet differentiable in $L_\omega^p$.

For $\varphi\in\CC_b^3(V_M)$, these convergence results, the chain rule, and H\"older inequality justify differentiation under the expectation up to order three.
Using \eqref{eta-mom} with $p=3$ and \eqref{zeta-mom} and \eqref{psi-mom} with $p=2$, we obtain
\begin{align*}
\sup_{0\le t\le T}\|P_t^M\varphi\|_{\CC_b^3(V_M)}\le C_M\|\varphi\|_{\CC_b^3(V_M)}.
\end{align*}
Moreover, $D^jU^M$, $j=0,1,2,3$, are jointly continuous on $[0,T]\times V_M$.

We finally establish the time regularity of $DU^M$.
Let $\mathcal A_M$ denote the Kolmogorov operator on the right-hand side of \eqref{kol}.
For fixed $t\ge0$ and $a>0$, the semigroup property and It\^o formula applied to $U^M(t,X^M(r,x))$ give
\begin{align*}
U^M(t+a,x)-U^M(t,x)=&~P_a^M[U^M(t,\cdot)](x)-U^M(t,x)\\
=&~\int_0^aP_r^M[\mathcal A_MU^M(t,\cdot)](x)\dd r.
\end{align*}  
By the preceding spatial regularity, \eqref{f-grow}, and \eqref{G-growth}, $\mathcal A_MU^M$ is jointly continuous and has polynomial growth in $x$, uniformly on bounded time intervals.
Stochastic continuity and \eqref{xnm} therefore yield
\begin{align*}
\partial_t^+U^M(t,x)=&~\lim_{a\downarrow0}\frac1a\int_0^aP_r^M[\mathcal A_MU^M(t,\cdot)](x)\dd r =\mathcal A_MU^M(t,x).
\end{align*}
Since both $U^M$ and $\partial_t^+U^M$ are continuous, $U^M$ is continuously differentiable in time for $t>0$ and satisfies \eqref{kol}.

For any bilinear form $L$ on $V_M$ and $S,T\in\operatorname{HS}(U,V_M)$, Cauchy--Schwarz inequality gives
\begin{align}
\sum_{j\ge1}|L(Sg_j,Tg_j)|\le&~\|L\|\|S\|_{\operatorname{HS}}\|T\|_{\operatorname{HS}}. \label{HS-tri}
\end{align}
Thus $(L,S,T)\mapsto\sum_{j\ge1}L(Sg_j,Tg_j)$ is continuous and trilinear.
By the preceding spatial regularity and Assumption~\ref{ap-G}, the chain rule yields the joint continuity of $D_x(\mathcal A_MU^M)$.
Differentiating the integral form of \eqref{kol} with respect to $x$ gives, for $0<t_0<t$,
\begin{align*}
DU^M(t,x)h=DU^M(t_0,x)h+\int_{t_0}^tD_x(\mathcal A_MU^M)(r,x)h\dd r.
\end{align*}
Hence $\partial_tDU^M=D_x(\mathcal A_MU^M)$ and
$DU^M\in C^{1,2}((0,\infty)\times V_M;V_M^*)$.

\refstepcounter{section}
\subsection*{Appendix~\thesection. Differentiation of the integral identity}
\label{app-C}
Finally, we justify the passage from \eqref{DU-id} to \eqref{D2U-id} in Theorem~\ref{tm-BKE+}.
Fix $M\ge N_*$, $t>0$ and $x,h,k\in V_M$, and set $s=(t\wedge1)/2$.
For $0\le r\le s$, let $J_r(y)$ denote any of the three expressions
\begin{align*}
&DU^M(t-r,y)e^{rA_M}h,\qquad DU^M(t-r,y)\PP_MDF(y)e^{rA_M}h,\\
&\sum_{j\ge1}D^2U^M(t-r,y)(B_j^M(y),DB_j^M(y)e^{rA_M}h).
\end{align*}
By \eqref{HS-tri}, the sum is a continuous trilinear form in $D^2U^M(t-r,y)$, $\PP_MG(y)Q^{1/2}$, and $\PP_M[DG(y)(e^{rA_M}h)]Q^{1/2}$.
By Appendix~\ref{app-B} and Assumption~\ref{ap-G}, all three factors are continuously differentiable in $y$, so the product rule applies.
Since $t-r\ge t/2$ and $\|e^{rA_M}h\|\le\|h\|$, the derivative bounds in Appendix~\ref{app-B}, \eqref{f-grow}, \eqref{G-growth} and equivalence of norms on $V_M$ yield
\begin{align*}
\sup_{0\le r\le s}(|J_r(y)|+\|DJ_r(y)\|)\le C(1+\|y\|^q),\qquad y\in V_M,
\end{align*}
where $C$ may depend on $M,t,h$ and $\varphi$.

Write $X_r=X^M(r,x)$ and let $\Delta_\varepsilon$ denote the difference quotient with respect to $x$ in the direction $k$, as in Appendix~\ref{app-B}.
The mean value theorem and H\"older inequality, together with the $\dot H^1$ estimate in \eqref{xnm} for $p=4q$ and \eqref{DX-quot} for $p=4$, give
\begin{align*}
\sup_{0<|\varepsilon|\le1}\sup_{0\le r\le s}\|\Delta_\varepsilon[J_r(X_r)]\|_{L_\omega^2}<\infty.
\end{align*}
For each $r\in[0,s]$, Appendix~\ref{app-B} gives $\Delta_\varepsilon X_r\to\eta^k(r,x)=D_xX^M(r,x)k$ in $L_\omega^4H$.
Since $J_r$ is continuously differentiable, $\Delta_\varepsilon[J_r(X_r)]\to DJ_r(X_r)\eta^k(r,x)$ in probability and hence, by Vitali theorem, in $L_\omega^1$.
This justifies differentiation of the terminal expectation at $r=s$.
For the two integrals, the uniform bound above also permits dominated convergence with respect to $r$.
The chain and product rules now yield \eqref{D2U-id}.

\section*{Declarations}

\noindent\textbf{Competing interests.} The authors declare no competing interests relevant to the content of this article.

\noindent\textbf{Data availability.} The data are available from the corresponding author upon reasonable request.

\noindent\textbf{AI disclosure.} ChatGPT, a generative AI tool, was used solely for language editing and proofreading.

\bibliographystyle{abbrv} 
\bibliography{references.bib}
\end{document}